\documentclass[11pt,a4paper]{amsart}
\usepackage{amssymb}
\usepackage{amsthm,amsfonts}
\usepackage{amsfonts}
\usepackage{amsmath}
\usepackage[initials]{amsrefs}
\usepackage{enumerate}
\usepackage{color}
\usepackage[colorlinks,linkcolor=blue]{hyperref}
\usepackage[nameinlink]{cleveref}

\usepackage{geometry}
\usepackage{setspace}
\newtheorem{Theorem}{Theorem}[section]

\newtheorem{Lemma}[Theorem]{Lemma}
\newtheorem{Corollary}[Theorem]{Corollary}
\newtheorem{Proposition}[Theorem]{Proposition}
\newtheorem{Definition}[Theorem]{Definition}

\theoremstyle{definition}
\newtheorem{Remark}[Theorem]{Remark}

\newcommand{\N}{\mathbb{N}}

\DeclareMathOperator*{\sign}{sign}
\DeclareMathOperator{\supp}{supp}

\begin{document}
	\title[Comonotonicity, norm-attainment, smoothness in r.i. Banach function spaces]{Comonotonicity, norm-attainment, and smoothness in rearrangement-invariant Banach function spaces}
	\keywords{Orlicz-Lorentz space, smooth points, support functionals, Banach function space, comonotonicity}
	\subjclass[2020]{Primary 46B20; Secondary 46B42, 46E30}

    \author{Anna Kami\'nska}
	\address{Department of Mathematical Sciences, the University of Memphis, Memphis, USA}
	\email{kaminska@memphis.edu}    
	
	\author{Hyung-Joon Tag}
	  \address{Department of Mathematics and Statistics, the University of North Carolina at Greensboro, Greensboro, USA}
	\email{hjtag4@gmail.com}

        \date{\today}
    
	\begin{abstract}
        We study norm-attaining bounded linear functionals and smoothness in rearrangement-invariant Banach function spaces. Norm-attainment of a regular bounded linear functional implies comonotonicity between a function in a rearrangement-invariant Banach function space and an associated function in its K\"othe dual representing the norm-attaining functional. We use this property to find a measure-preserving transformation that simultaneously retrieves these functions from their decreasing rearrangements. Furthermore, we identify the rigidity of Halperin's level functions associated with regular support functionals at smooth points that does not necessarily hold with norm-attainment alone. Applying these results, we provide characterizations of support functionals, smooth points, and smoothness in Orlicz-Lorentz spaces equipped with both the Luxemburg and Orlicz-Amemiya norms. In both norms, the interaction between the constant parts of the decreasing rearrangement and the weight function identifies a geometric obstruction to smooth points. These results yield new characterizations in Lorentz spaces and recover and extend the corresponding characterizations in Orlicz spaces. 
	\end{abstract}

	\maketitle
	
\section{Introduction}

Norm-attaining bounded linear functionals on Banach spaces encode geometric information about the underlying spaces through the supporting hyperplanes of the unit ball. For instance, if an element in the unit sphere has a unique support functional, then the element is a smooth point in the unit ball. Moreover, smooth points characterize the Gateaux-differentiability of the norm at these points, provide bounded linear functionals that characterize Birkhoff-James orthogonality \cite{James}, and allow us to explore problems in metric and norm-one projections (see \cite{Rand1} for a general survey on this topic), best approximation (see \cite{Singer} for more information on the general landscape), and injective isometries in certain function spaces \cite{CHL, Rand2}. Thus, norm-attaining functionals and their uniqueness are closely connected to the geometry of Banach spaces and the study of certain operators on those spaces.

For a Banach function space $X$ on a nonatomic, $\sigma$-finite measure space $\Omega$, every bounded linear functional can be decomposed into a bounded linear functional $H$ on $X$ represented by an element $h$ from its K\"othe dual space $X'$ through the map $H: f \mapsto \int_{\Omega}hf$, called a {\it regular} functional, and a singular bounded linear functional $S$. Hence, investigating norm-attaining bounded linear functionals requires information from both components because a Banach function space may not be order-continuous. Moreover, such information reveals additional structures of the space itself or of the elements in the K\"othe dual space. The fact that the existence of a norm-attaining singular functional characterizes a Banach function space with the semi-Fatou property and $\supp{X} = \supp{X_a}$ containing a lattice-isometric copy of $\ell_\infty$ \cite{KKT} shows how norm-attaining bounded linear functionals can affect the geometry of the underlying space.  

On the other hand, for rearrangement-invariant (r.i.) Banach function spaces, regular norm-attaining functionals reveal a specific measure-theoretic structure between the element of the K\"othe dual representing the functional and the element from the space attaining the norm of the bounded linear functional. To elaborate this further, let us consider the following rearrangement inequality by Hardy and Littlewood that describes the relationship between measurable functions and their decreasing rearrangements:
\[
\int_\Omega |fh| \leq \int_0^{\mu \Omega}f^*h^*. 
\]
While we can always find a function equimeasurable to $h^*$ for which the inequality becomes an equality for a finite measure space, such equality does not necessarily hold in the infinite case. However, if a regular functional is norm-attaining, the equality holds for the pair $(f,h) \in X \times X'$ where an element $h$ in the K\"othe dual space $X'$ represents the regular functional that attains the norm at $f$. Furthermore, this equality is equivalent to $|f|$ and $|h|$ being {\it comonotone} \cite{Denn}, which in turn implies that there exists a measure-preserving transformation that recovers $|f|$ and $|h|$ restricted to $\supp{f} \cap \supp{h}$ simultaneously from their decreasing rearrangements under suitable conditions. This measure-preserving transformation plays an important role in studying the smoothness of Orlicz-Lorentz spaces whose norms involve decreasing rearrangement. This observation turns norm-attainment, a somewhat geometric notion, into a measure-theoretic phenomenon, which is the starting point for characterizing support functionals and smooth points in r.i. Banach function spaces. 

If an r.i. Banach function space is smooth, then the space is order-continuous \cite[pg. 73]{DHP}, and so every point on the unit sphere has a unique regular support functional in this case. Even though r.i. Banach function spaces without order-continuity are not smooth, we can still find smooth points on the unit sphere. However, order-continuity alone does not imply smoothness. For instance, the characterizations of smooth Orlicz spaces suggest that the Orlicz function defining the space not only satisfies the $\Delta_2$-condition, which corresponds to order-continuity, but also has to be smooth \cite{CHK, GH}. A closer observation of their proofs suggests that the modular and dual structures play an important role in characterizing smoothness in Orlicz spaces. This dependence on the modular and dual structures leads to several technical difficulties when we study smoothness in the context of Orlicz-Lorentz spaces. 

Orlicz-Lorentz spaces $\Lambda_{\varphi,w}$ \cite{K}, a natural generalization of both Orlicz and Lorentz spaces, are defined by a modular functional with an Orlicz function, a nonincreasing weight function, and decreasing rearrangement. Here, the decreasing rearrangement and weight function expose three distinct phenomena compared with Orlicz spaces. First, while the K\"othe dual of an Orlicz space is another Orlicz space with a similar modular structure, the K\"othe dual of an Orlicz-Lorentz space $\mathcal{M}_{\varphi,w}$ is defined by a different modular functional $Q_{\varphi,w}$. Second, the modular $Q_{\varphi,w}$ involves level functions with respect to the weight function \cite{Hal}. We refer to \cite{FLM, KLR, KR, KR2, KT, Sinn1, Sinn2} for more details on a systematic development of the space $\mathcal{M}_{\varphi,w}$ and related techniques for level functions. Lastly, to characterize smoothness, a function generated from the subdifferentials of an Orlicz function at each $|f(t)|$ where $t \in \supp{f}$ must be consistent up to rearrangement; in other words, the existence of the measure-preserving transformation $\tau: \supp{f}\cap \supp{h} \rightarrow [0, \mu(\supp{f}\cap \supp{h}))$ from the equality of the Hardy-Littlewood rearrangement inequality allows  
\begin{equation}\label{eq:compatible}
|h(t)| \in \partial\varphi(|f(t)|) = (h^*\circ\tau)(t) \in \partial\varphi((f^*\circ\tau)(t))  \iff h^*(s) \in \partial\varphi(f^*(s)).
\end{equation}
Hence, finding a measure-preserving transformation that maintains this relationship is crucial, and this is one of the motivations to study regular support functionals in the general r.i. Banach function spaces setting.   

\subsection{Our contributions} In Section 3, for general r.i. Banach function spaces, we first show measure-theoretic consequences of regular norm-attaining functionals. In particular, comonotonicity allows us to construct a measure-preserving transformation that retrieves both functions in the integrand from their decreasing rearrangements (Theorem \ref{th:necsuppBFS}). Proposition \ref{prop:smoothsupport} establishes that a smooth point imposes rigidity on Halperin's level function, which plays an important role in Section 5. However, this rigidity does not follow from norm-attainment alone (Remarks \ref{rm:counter_one} and \ref{rm:counter_two}). 

In Section 4, we first investigate singular functionals on Orlicz-Lorentz spaces. We characterize the norm-attainment of singular functionals (Theorems \ref{th:positive} and \ref{th:normattainingdecomp}) and the density of norm-attaining singular functionals in Orlicz-Lorentz spaces (Theorem \ref{th:NAsing}).

We provide characterizations of norm-attaining functionals (Theorems \ref{supplux} and \ref{th:suppfunc}) and support functionals (Corollaries \ref{cor:charreglux} and \ref{cor:charregOrlicz}) in Orlicz-Lorentz spaces equipped with both the Luxemburg and Orlicz-Amemiya norms. To characterize regular support functionals, we must find a measure-preserving transformation that satisfies (\ref{eq:compatible}) and analyze the structure of Halperin's level functions. Theorem \ref{th:necsuppBFS} allows us to establish such a measure-preserving transformation. Consequently, these results recover the characterizations of norm-attaining and support functionals in Orlicz spaces \cite{CHK, GH} and provide a new characterization of those in Lorentz spaces $\Lambda_{p,w}$, where $p \in [1,\infty)$. 

In Section 5, we provide characterizations of smooth points (Theorems \ref{th:charOLsmoothlux} and \ref{th:smoothOrlicz}) and smoothness (Corollaries \ref{cor:charsmoothspacelux} and \ref{cor:charsmoothspaceorlicz}) in Orlicz-Lorentz spaces equipped with both the Luxemburg and Orlicz-Amemiya norms by using the results in Section 4. Here we show that a geometric obstruction arises from the interaction between the constant parts of $f^*$ and the weight function $w$.

Several results are known in the literature, either indirectly or partially. The earliest result in this direction is by Levis and Cuenya in \cite{LC2} using a different method. However, their result targets the order-continuous subspace under the assumption of smooth Orlicz functions and strictly decreasing weights. Another result by Foralewski, Le\'snik, and Maligranda \cite{FLM} shows that Orlicz-Lorentz spaces are never smooth under nonconstant weights through the duality result between rotundity and smoothness. In this article, we provide a direct method to characterize smooth points and smoothness in Orlicz-Lorentz spaces that recovers these results and those characterizations in Orlicz and Lorentz spaces altogether without dividing into subcases depending on the conditions imposed on the Orlicz and weight functions.

Moreover, a recent paper \cite{WL} studies related questions in Orlicz-Lorentz spaces. Some of their arguments proceed with analogous arguments in Orlicz spaces but do not incorporate the consistency of subdifferentials given by the equality in the Hardy-Littlewood rearrangement inequality and the level function structure in the modular of the K\"othe dual spaces. The results obtained in this article incorporate and state these technicalities explicitly and provide valid characterizations and proofs of norm-attaining functionals, support functionals, smooth points, and smoothness in Orlicz-Lorentz spaces (see Remarks \ref{rm:counter_zero}, \ref{rm:counter_one}, \ref{rm:counter_two}, \ref{rm:smoothlux}, \ref{rm:smoothorlicz}).    

\section{Preliminaries}

\subsection{Banach function lattices} Here we recall necessary information from the theory of Banach function lattices. In this article, the term ``decreasing" refers to non-increasing. Let $\Omega: = (\Omega, \Sigma, \mu)$ be a $\sigma$-finite measure space. The set of all real-valued $\mu$-measurable functions over $\Omega$ up to  $\mu$-a.e. equivalence is denoted by $L_0$. A Banach space $X = (X, \|\cdot\|_X) \subset L_0$ is said to be a \textit{Banach function lattice} if for $f,g\in X$ such that $|f| \leq |g|$ $\mu$-a.e. we have $\|f\|_X \leq \|g\|_X$, and whenever $g\in X$, $f\in L_0$ and $|f|\le |g|$ $\mu$-a.e. then $f\in X$.
 A Banach function lattice is said to have the \textit{Fatou property} if every sequence $(f_n)_{n=1}^{\infty} \subset X$ where $|f_n| \uparrow |f|$ $\mu$-a.e. and $\sup_n\|f_n\|_X < \infty$ satisfies $f \in X$ and $\|f_n\|_X \rightarrow \|f\|_X$. If the measure space $\Omega$ is non-atomic, we call the Banach function lattice $X$ a \textit{Banach function space}. 
 
 An element $f \in X$ is said to be \textit{order-continuous} if $\|f_n\|_X \rightarrow 0$ for every sequence $(f_n)_{n=1}^{\infty}$ where $|f_n| \downarrow 0$ $\mu$-a.e. and $|f_n| \leq |f|$ $\mu$-a.e for all $n\in \N$. We denote the set of all order-continuous elements in $X$ by $X_a$. The set $X_a$ is a closed subspace of $X$. The closure of the set of simple functions with any finite values and support of finite measure is denoted by $X_b$. In general, we have $X_a \subset X_b$.
The K\"othe dual space $X'$ is a closed subspace of $L_0$ defined by
\[
X' = \left\{h \in L_0 : \|h\|_{X'}:=\sup_{\|g\|_X \leq 1}\int_\Omega |h(t)g(t)|d\mu < \infty\right\}.   
\]
A bounded linear functional $H \in X^*$ is said to be \textit{regular} if there exists $h \in X'$ such that $H(f) = \int_\Omega h(t)f(t)d\mu$ where $f \in X$. A bounded linear functional $S \in X^*$ is \textit{positively singular} if for every $f \geq 0$, $S(f) \geq 0$ and for any regular functional $H$, $0 \leq H(f) \leq S(f)$ implies $H$ is the zero functional. If there exists a decomposition $S = S_1 - S_2$, where $S_1$ and $S_2$ are positive singular functionals, then we call $S$ a {\it singular} functional. It is well-known that $f \in X_a$ if and only if $S(f) = 0$ for every singular functional $S$ \cite[Theorem 72.4]{Z}. Each bounded linear functional $F \in X^*$ has a unique decomposition (\textit{Yosida-Hewitt decomposition}) given by $F = H + S$ \cite[Theorem 70.2]{Z}. We denote the space of regular functionals on $X$ by $X_r^*$ and the space of singular functionals by $X_s^*$. The support of the space $X$, denoted by $\supp{X}$, is the largest measurable subset of $\Omega$ with positive measure where all $f \in X$ do not vanish. If $\supp{X} = \supp{X_a}$, then $(X_a)^*$ is isometrically isomorphic to $X'$ \cite[Theorem 72.7]{Z}.  

 A bounded linear functional $F$ on $X$ is {\it norm-attaining} if there exists $x \in X$ with $\|x\|_X = 1$ such that $F(x) = \|F\|_{X^*}$. In this case, the functional $\frac{F}{\|F\|_{X^*}}$ is said to be a {\it support functional} on $x$, or to support $x$. The set of all support functionals on $x$ is denoted by $\text{Grad}\,(x)$, and the subsets of regular and singular support functionals are respectively denoted by
\begin{align*}
\text{RGrad}\,(x) &= \text{Grad}(x) \cap X_{r}^*,\\
\text{SGrad}\,(x) &= \text{Grad}(x) \cap X_{s}^*.
\end{align*}
 
For $\lambda > 0$, the {\it distribution function} $d_f(\lambda)$ of $f \in L_0$ 
is defined by $d_f(\lambda) = \mu\{t \in \Omega: |f(t)| > \lambda\}$. If $d_f(\lambda) = d_g(\lambda)$ for all $\lambda > 0$, then we say $f$ and $g$ are {\it equimeasurable}. For $f \in L_0$, the function $f^*(s) = \inf\{\lambda > 0: d_f(\lambda) \leq s\}$  is called the {\it decreasing rearrangement} of $f$, and $f^*$ is a Lebesgue measurable function  on interval $[0,\mu(\Omega))$. 

The functions $f$ and $f^*$ are equimeasurable, and there exists a measure-preserving transformation $\tau: \supp{|f|} \rightarrow \supp{f^*}$ such that $|f| = f^* \circ \tau$ (see \textit{Ryff's theorem} \cite[Proposition 3]{Ryff} and \cite[Corollary 1.7.6]{BS}). Hence, for every $g \in L_0$ we will denote such a measure-preserving transformation by $\tau$. A Banach function lattice $X$ is said to be {\it rearrangement invariant} (r.i.) if $\|f\|_X = \|g\|_X$ for $f,g \in X$ that are equimeasurable. Thus, we see that $\|f\|_X = \|f^*\|_X$ for every r.i. Banach function lattice $X$. Moreover, it is well-known that $L_1 \cap L_\infty \hookrightarrow X \hookrightarrow L_1 + L_\infty$ for every r.i. Banach function lattice $X$, so every function $f$ belonging to a r.i. Banach function lattice $X$ on nonatomic $\sigma$-finite measure space is locally integrable \cite[Theorem 6.4 and Theorem 6.6]{BS}.

Let $f$ and $g$ be non-negative Lebesgue measurable functions on $[0,\gamma)$, $\gamma \le \infty$. We say that $f$ is  {\it submajorized} by $g$ if $\int_0^s f(t)dt \leq \int_0^s g(t)dt$ for every $s \in [0, \gamma)$. By using the Hardy-Littlewood-Pol\'ya relation \cite[Definition 2.3.5]{BS}, we denote this submajorization by $f \prec g$. The following facts will be useful later.

\begin{Lemma} {\bf (Hardy's Lemma)} \cite[Proposition 2.3.6] {BS}\label{lem:hardy}
Let $f_1$ and $f_2$ be non-negative Lebesgue measurable functions on $[0, \gamma)$, $0<\gamma\le \infty$,  and suppose $\int_{0}^{s} f_1(t)dt \leq \int_{0}^{s} f_2(t)dt$ for all $s \in [0, \gamma)$. Let $g$ be any non-negative decreasing function on $[0,\gamma)$. Then
\[
\int_{0}^{\gamma} f_1(t)g(t)dt \leq \int_{0}^{\gamma} f_2(t)g(t)dt.
\]
\end{Lemma}
\noindent We refer to \cites{BS, KPS, Z} for more information on Banach function lattices. 

For Orlicz-Lorentz spaces, we will only consider the measure space $\Omega = I = [0, \gamma)$, $\gamma \leq \infty$ with the Lebesgue measure $\mu = m$. For notational convenience, we will say a.e. instead of $m$-a.e. We denote $\{t \in I: |f(t)| > \lambda\}$ by $\{|f| > \lambda\}$ occasionally and $\int_a^b f(t)dt$ by $\int_a^bf$ where $a, b \in I$. Also, the positive part of a function will be denoted by $f^+$, and the negative part by $f^-$.

\subsection{Orlicz-Lorentz spaces}
A function $\varphi:\mathbb{R} \rightarrow [0, \infty)$ is said to be an \textit{Orlicz function} if $\varphi$ is even, convex, $\varphi(0)= 0$, and $\varphi(u) > 0$ for every $u > 0$. The {\it complementary function} $\varphi_*: \mathbb{R} \rightarrow [0, \infty]$ of an Orlicz function $\varphi$ is defined by $\varphi_*(v) = \sup\{u|v| - \varphi(u) : u \in \mathbb{R}^+\}$,  where $v\in \mathbb{R}$. Even though the function $\varphi_*$ is also convex and $\varphi_*(0) = 0$, we can have $\varphi_*(v) = 0$ for some interval $[-c,c]$ where $c > 0$ and $\varphi_*(v) = \infty$ for some $v \notin[-c,c]$. For instance, the complementary function $\varphi_*$ of $\varphi(u) = |u|$ has value $0$ on the interval $[-1,1]$ and $\infty$ outside of $[-1,1]$. Hence, for the K\"othe duals of Orlicz-Lorentz spaces $\mathcal{M}_{\varphi,w}$, we consider a function $\varphi:\mathbb{R} \rightarrow [0,\infty]$ that is even, convex, left-continuous (resp. right-continuous) on $\text{Dom}\,\varphi^+ = \{v \geq 0 : \varphi(v) < \infty\}$ (resp. $\text{Dom}\,\varphi^-=\{v < 0 : \varphi(v) < \infty\}$), $\varphi$ is not identically $0$ or $\infty$ on $\mathbb{R}$, and $\varphi(0) = 0$. For such a function $\varphi$, let us denote $b_{\varphi} = \sup\{u > 0 : \varphi(u) < \infty\}$.

An Orlicz function $\varphi$ and its complementary function $\varphi_*$ satisfies {\it Young's inequality}, that is, $uv \leq \varphi(u) + \varphi_*(v)$ for all $u,v \in \mathbb{R}$. We will denote the {\it left- and right-derivatives} of $\varphi$ as $\varphi_{-}'$ and $\varphi_{+}'$, respectively. Then the {\it subdifferential} of $\varphi$ at $u \in \mathbb{R}$ is defined by $\partial{\varphi}(u) = [\varphi_{-}'(u), \varphi_{+}'(u)] = \{v \in \mathbb{R}: uv = \varphi(u) + \varphi_*(v)\}$, where the equality of Young's inequality holds. If $\varphi_{-}'(u) = \varphi_{+}'(u)$, then we denote the derivative by $\varphi'(u)$. For $u = 0$, we set $\varphi'_-(0) = -\varphi'_+(0)$ and so $[\varphi_{-}'(0), \varphi_{+}'(0)] = [-\varphi_{+}'(0), \varphi_{+}'(0)] = \{v \in \mathbb{R}: \varphi_*(v) = 0\}$. For more information on Orlicz functions, we refer to \cites{Chen, Kra, RR} and the references therein.

 An Orlicz function $\varphi$ is said to be an {\it $N$-function at infinity} (resp. {\it $N$-function at zero}) if $\lim_{u \rightarrow \infty} \frac{\varphi(u)}{u}= \infty$ (resp. $\lim_{u \rightarrow 0+} \frac{\varphi(u)}{u}= 0$). It is well-known that an Orlicz function $\varphi$ is $N$-function at infinity if and only if its complementary function $\varphi_*$ is finite (see \cite[Lemma 3.4.(a)]{KLT4}). An Orlicz function $\varphi$ satisfies {\it $\Delta_2$-condition} (resp.  {\it $\Delta_2^{\infty}$-condition}) if there exists $K > 2$ (resp. there exist $K > 2$ and $u_0 \geq 0$) such that $\varphi(2u) \leq K \varphi(u)$ for all $u \geq 0$ (resp. $u\geq u_0$). In this article, the ``appropriate" $\Delta_2$-condition means  $\Delta_2^\infty$-condition when $\gamma < \infty$ and $\Delta_2$-condition when $\gamma = \infty$.

A \textit{weight function} $w:I \rightarrow [0, \infty)$ is a decreasing, locally integrable function with $\int_0^{\infty}w = \infty$. 
For a modular functional $\rho_{\varphi,w}: L_0 \rightarrow [0, \infty]$ given by
\[
\rho_{\varphi,w}(f) = \int_I \varphi(f^*)w 
\]
the Orlicz-Lorentz space $\Lambda_{\varphi,w}$ \cite{K} is defined by
\[
\Lambda_{\varphi,w} = \{f \in L_0 : \rho_{\varphi,w}(kf) < \infty \,\,\, \text{for some}\,\,\, k > 0\}.
\]
For every $f \in \Lambda_{\varphi,w}$ with $m\supp{f} = \infty$, we always have $\lim_{t \rightarrow \infty}f^*(t) = 0$. There are two classical norms on Orlicz-Lorentz spaces. The \textit{Luxemburg norm} $\|\cdot\|_{\varphi,w}$ on $\Lambda_{\varphi,w}$ is defined by
\[
\|f\|_{\varphi,w} = \inf\left\{\epsilon > 0 : \rho_{\varphi,w}\left(\frac{f}{\epsilon}\right) \leq 1\right\},
\]
and the \textit{Orlicz-Amemiya norm} $\|\cdot\|_{\varphi,w}^0$ by
\[
\|f\|_{\varphi,w}^0 = \inf_{k > 0} \frac{1}{k}(1 + \rho_{\varphi,w}(kf)). 
\]
From now on, we denote the Orlicz-Lorentz space $\Lambda_{\varphi,w}$ equipped with the Luxemburg norm by $\Lambda_{\varphi,w}$ and $\Lambda_{\varphi,w}^0$ equipped with the Orlicz norm. These norms are equivalent. Notice that the spaces $\Lambda_{\varphi,w}$ and $\Lambda_{\varphi,w}^0$ become Orlicz spaces $L_{\varphi}$ and $L_{\varphi}^0$ respectively if $w \equiv 1$. If $\varphi(u) = |u|^p$ where $1 \leq p < \infty$, then the spaces become the Lorentz spaces $\Lambda_{p,w}$ where the Luxemburg and Orlicz norms are proportional to the usual Lorentz norm. If $\varphi(u) = |u|^p$ and $w \equiv 1$, then we have $L_p$ spaces.

\subsection{The K\"othe duals of Orlicz-Lorentz spaces}

We first recall important concepts related to the definition of the K\"othe dual spaces of Orlicz-Lorentz spaces. For $f\in L_0$, $a, b \in I$, let us denote $F(a, b) = \int_a^b f$ and $W(a, b) = \int_a^b w$. If $a = 0$, we denote $W(b) = W(0,b)$. An interval $(a, b)\ \subset I$ is a {\it level interval} if $\frac{F(a, t)}{W(a, t)} \leq \frac{F(a, b)}{W(a, b)}$ for every $a < t \leq b$. If a level interval $(a, b)$ is not contained in another level interval, we say $(a,b)$ is a {\it maximal} level interval. Note that the level interval can be either open or closed or half-open. The number of maximal level intervals is known to be countable, and maximal level intervals are pairwise disjoint. For every $f \in L_0$ where $f \geq 0$ a.e., a level function of $f$, denoted by $f^0$ is given by
\[
f^0(t) = \begin{cases}
    f(t), \,\,\, \text{if}\,\,\, t \notin (a_i, b_i),\\\\
    \frac{F(a_i, b_i)}{W(a_i, b_i)}w(t)\,\,\, \text{if}\,\,\, t \in (a_i, b_i).\\
\end{cases}
\]
where $(a_i,b_i)$ are maximal level intervals. 
The structure of a weight function also affects the geometry of the unit ball of Orlicz-Lorentz spaces. The {\it inverse level function} of $f \in L_0^+$  \cites{KLR, KR2} is defined by
\[
w^{f}(t) = \begin{cases}
    w(t), \,\,\, \text{if}\,\,\, t \notin (a_i, b_i),\\\\
    \frac{W(a_i, b_i)}{F(a_i, b_i)}f(t)\,\,\, \text{if}\,\,\, t \in (a_i, b_i).\\
\end{cases}
\]
 For a nonnegative, locally integrable function $f$, we have $f = f^0$ if and only if there is a decreasing function $D$ such that $f^0 = Dw$ \cite[Theorem 3.6]{Hal} (see also \cite[Theorem 2.1(iii)]{FLM} with \cite[Definition 2.7]{FLM}). The inverse level function $w^f$ is a decreasing function and $w^{f^*} \prec w$ \cite{KR2}.

The modular functional $Q_{\varphi,w}: L_0 \rightarrow [0, \infty]$ is defined by

\begin{equation*}
Q_{\varphi,w}(f) = \int_{I} \varphi\left(\frac{(f^*)^0}{w}\right)w = \int_I \varphi\left(\frac{f^*}{w^{f^*}}\right)w^{f^*}.
\vspace{.3cm}
\end{equation*}
\noindent Using these modulars, the space $\mathcal{M}_{\varphi,w}$ \cite{KR2} is given by 

\begin{equation*}
\mathcal{M}_{\varphi,w} = \{f \in L_0 : Q_{\varphi,w}(kf) < \infty \,\,\text{for some}\,\, k > 0\}.
\vspace{.3cm}
\end{equation*}
The Luxemburg norm $\|\cdot\|_{\mathcal{M}_{\varphi,w}}$ and the Orlicz-Amemiya norm $\|\cdot\|_{\mathcal{M}_{\varphi,w}}^0$ are defined by

\begin{align*}
    \|f\|_{\mathcal{M}_{\varphi,w}} &= \inf\left\{\epsilon > 0 : Q_{\varphi,w}\left(\frac{f}{\epsilon}\right) \leq 1\right\} 
    \,\,\,\text{and}\\
    \|f\|_{\mathcal{M}_{\varphi,w}}^0 &= \inf_{k > 0} \frac{1}{k}(1 + Q_{\varphi,w}(kf)) = \sup\left\{\int_I fg : \rho_{\varphi_*,w}(g) \leq 1\right\}, 
\end{align*}
\noindent respectively. We denote the space $\mathcal{M}_{\varphi,w}$ equipped with the Luxemburg norm by $\mathcal{M}_{\varphi,w}$ and the space equipped with the Orlicz-Amemiya norm by $\mathcal{M}_{\varphi,w}^0$. These spaces are also rearrangement-invariant Banach function spaces with the Fatou property. We wish to mention that the space $\mathcal{M}_{\varphi,w}$ and the norms $\|\cdot\|_{\mathcal{M}_{\varphi,w}}$ and $\|\cdot\|_{\mathcal{M}_{\varphi,w}}^0$ can be expressed by another modular $P_{\varphi,w}$. However, since our approach relies on the level functions, we will not use this modular here. For more information on the modular $P_{\varphi,w}$, we refer to \cite{KR, KLR}. The spaces $\mathcal{M}_{\varphi,w}$ and $\mathcal{M}_{\varphi,w}^0$ are known to be the K\"othe duals of Orlicz-Lorentz spaces as it is stated below.

\begin{Theorem}\label{th:KLR}\cite[Theorem 8.10]{KR2}
{\rm{(}}see also \cite[Theorem 5.1]{FLM}{\rm{)}} Let $\varphi$ be an Orlicz function and $w$ be a locally integrable, non-negative decreasing weight function on $I = [0, \gamma)$. Then the K\"othe dual spaces of the Orlicz-Lorentz spaces $\Lambda_{\varphi, w}$ and $\Lambda_{\varphi, w}^0$ are given by $\Lambda_{\varphi, w}' = \mathcal{M}_{\varphi_*,w}^0$ and $(\Lambda_{\varphi, w}^0)' = \mathcal{M}_{\varphi_*,w}$. 
\end{Theorem}

Let $\varphi(u) = |u|^p$ for $p \in [1,\infty)$, and for $p = \infty$ let 
\[
\varphi(u) = \begin{cases}
    0,& |u| \leq c\,\,\,\text{for some $c > 0$}\\
    \infty,& |u| > c.
\end{cases}
\]
Then the space $\mathcal{M}_{\varphi,w}$ becomes $\mathcal{M}_{p,w}$ with the norm 
\[
\|h\|_{\mathcal{M}_{p,w}} = \left(\int_I \left(\frac{(h^*)^0}{w}\right)^pw\right)^{\frac{1}{p}}
\]
for $p \in (1,\infty)$.  For $p=1$, the space $\mathcal{M}_{1,w}$ is $L_1$. 
These spaces were introduced in \cite{Hal} as the K\"othe duals of Lorentz spaces $\Lambda_{q,w}$ where $q \in [1,\infty)$ satisfying $\frac{1}{p} + \frac{1}{q} = 1$. For the Lorentz space $\Lambda_{\varphi,w} = \Lambda_{1,w}$, the complementary function $\varphi_*$ to $\varphi(u) = |u|$ is

\[
\varphi_*(v) = \begin{cases}
    0, \,\,\, |v| \leq 1\\
    \infty, \,\,\, |v| > 1.
\end{cases}
\]
In this case, the spaces $\mathcal{M}_{\varphi_*,w} = \mathcal{M}_{\infty,w}$ and $\mathcal{M}_{\varphi_*,w}^0 = \mathcal{M}_{\infty,w}^0$ are identical to the Marcinkiewicz space $M_W$ equipped with the norm $\|f\|_{M_W} = \sup_{t > 0}\frac{\int_0^t f^*}{W(t)}$. Indeed, for both the Luxemburg and Orlicz-Amemiya norm cases, notice that for every $k > 0$ we have $Q_{\varphi_*,w}(kf) = \int_0^{\gamma}\varphi_*\left(\frac{k(f^*)^0}{w}\right)w = 0$ when $k\|f\|_{M_W} \leq 1$. This comes from the fact that for every $t\in I$
\[
\frac{k(f^*)^0(t)}{w(t)} = kg(t) = \frac{kg(t)\frac{1}{t}\int_0^t w(s)ds}{\frac{1}{t}\int_0^t w(s)ds} \leq \frac{k\frac{1}{t}\int_0^t(f^*)^0(s)ds}{\frac{1}{t}\int_0^tw(s)ds}  = \frac{k\int_0^{t}f^*(s)ds}{\int_0^tw(s)ds}\leq k\|f\|_{M_W}\leq 1
\]
where $g$ is a decreasing function such that $(f^*)^0 = gw$ \cite[Theorem 3.6]{Hal}. Hence, we have
\[
\|f\|_{\mathcal{M}_{\varphi_*,w}} = \inf\left\{\epsilon > 0: Q_{\varphi_*,w}\left(\frac{f}{\epsilon}\right) \leq 1\right\} = \inf\left\{\epsilon > 0: \frac{\|f\|_{M_W}}{\epsilon} \leq 1\right\} = \|f\|_{M_W}
\]
and
\[
\|f\|_{\mathcal{M}_{\varphi_*,w}}^0 = \inf_{k > 0}\frac{1}{k}(1 + Q_{\varphi_*,w}(kf)) = \inf_{0< k \leq 1/\|f\|_{M_W}}\frac{1}{k} = \|f\|_{M_W},
\]
which was shown for the Luxemburg norm case in \cite[Example 9.2]{KR2}.

For the space $\mathcal{M}_{\varphi,w}$, we can always find a function $f\in \mathcal{M}_{\varphi,w}$ such that $\lim_{t\rightarrow \infty}f^*(t) > 0$.

\section{Norm-attainment and smooth points in r.i. Banach function spaces}

In this section, we provide necessary conditions for norm-attainment of regular bounded linear functionals and smoothness in r.i. Banach function spaces. For Banach function spaces with the $M$-ideal property, norm-attainment of a bounded linear functional affects the norm-attainment of both regular and singular parts. For more information on $M$-ideals and their application, we refer to \cite{HMM}.

\begin{Proposition}\label{prop:bothNA}
Let $X$ be a Banach function space with the M-ideal property. Then $F \in X^*$ attains the norm at $f \in X$ if and only if both the regular functional $H$ and the singular functional $S$ where $F = H + S$ attain their norms at $f$.    
\end{Proposition}

\begin{proof}
    Let $F \in X^*$ be a bounded linear functional attaining the norm at $f \in X$. Then we have 
    \[
    \|H\| + \|S\| = \|F\| = F(f) = H(f) + S(f).
    \]
    Suppose that $\|S\| \neq S(f)$. Hence, $\|S\| - S(f) > 0$. However, notice that $0 \leq \|H\| - H(f) = S(f) - \|S\| < 0$, which is a contradiction. Therefore, $\|S\| = S(f)$ and $\|H\| = H(f)$. The converse is clear. 
\end{proof}

This leads to the following simple consequence. In particular, we show that every support functional is regular for Orlicz-Lorentz spaces in Section \ref{section:smooth}.
\begin{Corollary}
    Let $X$ be a Banach function space with the $M$-ideal property. If $X$ is smooth, then a support functional $F\in X^*$ at $f \in X$ is either regular or singular.
\end{Corollary}

\subsection{Norm-attaining regular functionals}
Now let us investigate norm-attaining regular functionals on r.i. Banach function spaces. Here the concept of comonotonicity plays an important role. Two measurable functions $f$ and $h$ are said to be {\it comonotone} if $(f(s) - f(t))(h(s) - h(t)) \geq 0$ for every $s,t > 0$. It is well-known that $f$ and $h$ are comonotone if and only if the collection of measurable subsets $\{\{f > t\}, \{h > s\}, \{f \geq t\},  \{h \geq s\}: t,s > 0\}$ forms a chain with respect to the inclusion (see \cite[Proposition 4.5]{Denn}). This concept is the integral analogue of ``similarly ordered" series in \cite[pg 43]{HLP} and equivalent to the situation in which the equality of the Hardy-Littlewood rearrangement inequality holds. For the modern treatment of comonotonicity and its applications to Choquet integrals, we refer to \cite{Denn}. 

\begin{Theorem}\label{th:necsuppBFS}
    Let $X$ be an r.i. Banach function space on a nonatomic, $\sigma$-finite measure space $\Omega$ and $H \in X^*$ be a regular functional represented by $h \in X'$ that attains the norm at $f \in S_X$. For $\mu\Omega = \infty$ we additionally assume that $\lim_{t \rightarrow \infty} f^*(t) = 0$. Then the following statements hold:
    \begin{enumerate}[\rm(i)]
        \item We have
        \[
        \int_{\Omega}hf = \int_{\Omega} |hf| = \int_0^{\mu \Omega} h^*f^* \leq \int_0^{\mu \Omega} (h^*)^0f^*.
        \]
        Moreover, if $\|h^*\|_{X'} = \|(h^*)^0\|_{X'}$, then the last inequality becomes equality.  
        \item $|f + h| = |f| + |h|$ $\mu$-a.e. and $\supp{f} \subset \supp{h}$ or $\supp{h} \subset \supp{f}$.
        \item The collection of measurable subsets $\{\{|f| > t\}, \{|h| > s\}, \{|f| \geq t\},  \{|h| \geq s\}: t,s > 0\}$ forms a chain with respect to the inclusion, i.e. $|f|$ and $|h|$ are comonotone. Moreover, $\supp f^* \subset \supp h^*$ if and only if $\supp f \subset \supp h$ $\mu$-a.e.
        {\rm{(}}resp. $\supp h^* \subset \supp f^*$ if and only if $\supp h \subset \supp f$ $\mu$-a.e.{\rm{)}}
        \item $(f + h)^* = f^* + h^*$.
        \item There exists a measure-preserving transformation $\tau: E:= \supp{f} \cap \supp{h} \rightarrow [0, \mu E)$ such that 
        \[
       |f| = f^*\chi_{[0, \mu E)}\circ\tau \,\,\, \text{and}\,\,\,\ |h| = h^*\chi_{[0, \mu E)} \circ \tau\,\,\, \text{$\mu$-a.e. on $E$}.
        \]
    \end{enumerate}
\end{Theorem}

\begin{proof}
    (i): let $H$ be a regular functional represented by $h \in X'$ that attains the norm at $f\in S_X$. Then
    \[
    \|H\| = H(f) = \int_{\Omega} hf \leq  \int_{\Omega} |hf| \leq \int_0^{\mu \Omega} h^*f^* \leq \|h^*\|_{X'} = \|h\|_{X'} = \|H\|.
    \]
    Hence, the equality holds. Moreover, since
    \[
    \int_{\Omega} (hf)^+ - \int_{\Omega} (hf)^- = \int_{\Omega} hf =  \int_{\Omega} |hf| = \int_{\Omega} (hf)^+ + \int_{\Omega} (hf)^-,
    \]
    we have $\int_\Omega(hf)^- = 0$ and so $(hf)^- = 0$ $\mu$-a.e. This shows that $hf = |hf| \geq 0$ $\mu$-a.e., in other words, $\sign h = \sign f$ $\mu$-a.e. 

    Since $h^* \prec (h^*)^0$, we have $\int_0^{\mu \Omega} h^*f^* \leq \int_0^{\mu \Omega} (h^*)^0f^*$ by Lemma \ref{lem:hardy}. If we additionally have $\|h^*\|_{X'} = \|(h^*)^0\|_{X'}$, then 
    \[
    \|H\| = \int_{\Omega} hf \leq \int_0^{\mu \Omega} (h^*)^0f^* \leq \|(h^*)^0\|_{X'} = \|h^*\|_{X'} = \|h\|_{X'} = \|H\|. 
    \]
    Therefore, we obtain $
        \int_{\Omega}hf = \int_{\Omega} |hf| = \int_0^{\mu \Omega} h^*f^* = \int_0^{\mu \Omega} (h^*)^0f^*$.

    (ii): These are immediate consequences of (i). Indeed, the first part holds because $\sign{f} = \sign{g}$. For the second part, assume to the contrary that neither $\supp{f} \subset \supp{h}$ nor $\supp{h} \subset \supp{f}$. Then, $E:=\supp{f} \cap \supp{h} \subsetneq \supp{f} \cup \supp{h}$. So $\supp{f^*}\setminus [0, \mu E)$ and $\supp{h^*}\setminus [0, \mu E)$ have positive measure. Then by the Hardy-Littlewood rearrangement inequality, we get
    \[
    \int_0^{\mu\Omega}h^*f^*=\int_{\Omega}|hf| =\int_E |hf| \leq \int_0^{\mu E}h^*f^* = \int_0^{\gamma}h^*\chi_{[0,\mu E)}f^*_{[0,\mu E)} < \int_0^{\mu\Omega}h^*f^*,
    \]
    which leads to a contradiction.
    
    (iii): With Fubini's theorem and (i), we observe that
    \begin{eqnarray*}
        \int_0^{\mu \Omega}f^*h^* &=& \int_0^\infty\int_0^\infty \min\{m\{f^* > t\}, m\{h^* > s\}\}\,dsdt\\ &=& \int_0^\infty\int_0^\infty \mu(\{|f| > t\} \cap \{|h| > s\})\,dsdt\\
        &=& \int_\Omega |fh|.
    \end{eqnarray*}
    Thus, we get $\min\{\mu\{|f| > t\}, \mu\{|h| > s\}\} = \mu(\{|f| > t\} \cap \{|h| > s\})$ for all $t, s > 0$ and so $\{|f| > t\} \subset \{|h| > s\}$ or $\{|h| > s\} \subset \{|f| > t\}$ for all $t, s > 0$. 

    Next, we claim that $\{|f| \geq t\} \subset \{|h| > s\}$ or $\{|h| > s\} \subset \{|f| \geq t\}$ for every $t, s > 0$. From the fact that $\{|f| \geq t\} = \cap_{n \in \mathbb{N}} \{|f| > t - \frac{1}{n}\}$, we consider two cases. If $\{|h| > s\} \subset \{|f| > t - \frac{1}{n}\}$ for every $n\in \mathbb{N}$, then $\{|h| > s\} \subset \{|f| \geq t\} $ immediately. Otherwise, there exists $n_0 \in \mathbb{N}$ such that $\{|f| > t - \frac{1}{n_0}\}\subset \{|h| > s\}$. In this case, we obtain $\{|f| \geq t\} \subset \{|f| > t - \frac{1}{n_0}\}\subset \{|h| > s\}$. 

    To show $\{|f| \geq t\} \subset \{|h| \geq s\}$ or $\{|h| \geq s\} \subset \{|f| \geq t\}$ for every $t, s > 0$, we repeat the argument using the previous case and the fact that $\{|h| \geq s\} = \cap_{n \in \mathbb{N}} \{|h| > s - \frac{1}{n}\}$. Therefore, the collection of measurable subsets $\{\{|f| > t\}, \{|h| > s\}, \{|f| \geq t\},  \{|h| \geq s\}: t,s > 0\}$ form a chain.

    To prove the second part, we only consider the infinite measure because the statement always holds true for the finite measure. Now, suppose that $\supp{f^*} \subset \supp{h^*}$. Assume to the contrary that there exists a measurable subset $E \subset \supp{f}$ with $mE > 0$ such that $h(x) = 0$ $\mu$-a.e. on $E$. Since $\supp{f} = \cup_{n\in \mathbb{N}} \{|f| > \frac{1}{n}\}$, there exists $n_0 \in \mathbb{N}$ such that $E_0 := E \cap \{|f| > \frac{1}{n_0}\}$ has $\mu(E_0)>0$. 
    
    From the first part, we know that the collection of measurable subsets $\{\{|f| > t\}, \{|h| > s\}, \{|f| \geq t\},  \{|h| \geq s\}: t,s > 0\}$ forms a chain with respect to inclusion. Hence, for each $s > 0$, we have either $\{|f| > \frac{1}{n_0}\} \subset \{|h| > s\}$ or $\{|h| > s\} \subset \{|f| > \frac{1}{n_0}\}$. So from the fact that $E_0 \not\subset \supp{h}$ $\mu$-a.e., we obtain $\{|h| > s\} \subset \{|f| > \frac{1}{n_0}\}$ for every $s > 0$. Thus $\supp h = \cup_{n\in \mathbb{N}}\{|h| > \frac{1}{n}\} \subset \{|f| > \frac{1}{n_0}\} \subset \supp f$. We claim that $\mu(\supp f \setminus \{|f| > \frac{1}{n_0}\}) > 0$. Indeed, assume to the contrary that $\supp f = \{|f| > \frac{1}{n_0}\}$ $\mu$-a.e. Since the sets $\{|f| > \frac{1}{n_0}\}$ and $\{f^* > \frac{1}{n_0}\}$ are equimeasurable, we see that $\lim_{t \rightarrow \infty}f^*(t) = \frac{1}{n_0}$. However, this cannot happen because $f \in X$. Therefore, $\supp h^*$ is strictly contained in $\supp f^*$. However, this is a contradiction because $\supp f^* \subset \supp h^*$ from our assumption. Therefore, $\supp{f} \subset \supp{h}$. The converse statement is clear, so we omit the proof.

   (iv): Now consider the following four measurable subsets $\{|f|\geq f^*(\lambda)\}$, $\{|f|> f^*(\lambda)\}$, $\{|h|\geq h^*(\lambda)\}$ and $\{|h| > h^*(\lambda)\}$ where $\lambda > 0$. By (ii) and the fact that $\mu\{|f| > f^*(\lambda)\} \leq \lambda \leq \mu \{|h|\geq h^*(\lambda)\}$ and $\mu\{|h| > h^*(\lambda)\} \leq \lambda \leq \mu \{|f|\geq f^*(\lambda)\}$, we obtain $\{|f| > f^*(\lambda)\}\subset \{|h|\geq h^*(\lambda)\}$ and $\{|h| > h^*(\lambda)\}\subset \{|f|\geq f^*(\lambda)\}$. Then, 
    \[
    \mu (\{|f| > f^*(\lambda)\}\cup\{|h|> h^*(\lambda)\}) \leq \lambda \leq \mu(\{|f| \geq f^*(\lambda)\}\cap \{|h|\geq h^*(\lambda)\}).
    \]
    So by (ii), there exists $A \subset (\{|f| \geq f^*(\lambda)\}\cap \{|h|\geq h^*(\lambda)\}) \setminus (\{|f| > f^*(\lambda)\}\cup\{|h|> h^*(\lambda)\})$ with $mA \geq 0$ such that $\mu E_{\lambda} = \lambda$ where $E_{\lambda} = \{|f| > f^*(\lambda)\}\,\cup\,\{|h|> h^*(\lambda)\}\, \cup\, A$. Then we obtain $\int_{E_{\lambda}}|f| = \int_0^{\lambda} f^*$ and $\int_{E_{\lambda}}|h| = \int_0^{\lambda} h^*$. It is well-known that $(f + h)^* = f^* + h^*$ if and only if $f$ and $h$ have the same sign a.e. and there is a family of measurable subsets $\{E_\lambda\}_{\lambda > 0}$ with $\mu E_{\lambda} = \lambda$ such that $\int_0^\lambda f^* = \int_{E_\lambda} |f|$ and $\int_0^\lambda h^* = \int_{E_\lambda} |h| $ for all $\lambda > 0$ \cite[Chapter 2, $9^{\circ}$]{KPS}. Therefore, the family of measurable subsets $\{E_{\lambda}\}_{\lambda > 0}$ generated by this procedure gives us the desired result.

    (v): If $H$ attains the norm at $f$, then by (i) we have $\int_{\Omega}hf = \int_0^{\mu\Omega}h^*f^*$ where $h \in X'$ represents the functional $H$. In addition, from (ii) we can see that $\supp{f} \subset \supp{h}$ or $\supp{h} \subset \supp{f}$. Without loss of generality, let us assume $\supp{f} \subset \supp{h}$ for the rest of the proof and denote $E:= \supp{f} \cap \supp{h} = \supp{f}$.

    From the Hardy-Littlewood rearrangement inequality, notice that
    \[
    \int_0^{\mu\Omega}h^*f^*=\int_{\Omega}|hf| =\int_E |hf| \leq \int_0^{\mu E}h^*f^* = \int_0^{\mu\Omega}h^*f^*.
    \]
    So we have
    \[
    \int_0^{\mu E} h^*(s)f^*(s)ds = \int_E|h(t)|\cdot|f(t)|d\mu(t)  = \int_E |h|_{|E}(t)\cdot |f|_{|E}(t)d\mu_{|E}(t)
    \]
   where $\mu_{|E}$ is the measure $\mu$ restricted to $E$. Since $d_{f_{|E}}(\lambda) = \mu\{t \in E: |f(t)| > \lambda\} = \mu\{t \in \Omega: |f|\chi_E(t) > \lambda\} = d_{f\chi_E}(\lambda)$. Hence, $(f_{|E})^* = (f\chi_E)^*$ on $[0, \mu E)$. Also, we have $d_{h_{|E}}(\lambda) = \mu\{t \in E: |h(t)| > \lambda\} = \mu\{t \in \Omega: |h|\chi_E(t) > \lambda\} = d_{h\chi_E}(\lambda)$, and so $(h_{|E})^* = (h\chi_E)^*$ on $[0, \mu E)$. Since $(f\chi_E)^* \leq f^*\chi_{[0, \mu E)}$ and $(h\chi_E)^* \leq h^*\chi_{[0, \mu E)}$ on $[0, \mu E)$, applying the Hardy-Littlewood rearrangement inequality, we obtain
    \begin{eqnarray*}
    \int_0^{\mu E} h^*(s)f^*(s)ds = \int_E |h|_{|E}(t)|f|_{|E}(t)d\mu_{|E}(t) &\leq& \int_0^{\mu\Omega} (h_{|E})^*(s)(f_{|E})^*(s)ds\\
    &=& \int_0^{\mu\Omega} (h\chi_E)^*(s)(f\chi_E)^*(s)ds\\
    &\leq& \int_0^{\mu E} h^*(s)f^*(s)ds.      
    \end{eqnarray*}

    This shows that $(f_{|E})^* = {f^*}_{|[0, \mu E)}$ and $(h_{|E})^* = {h^*}_{|[0, \mu E)}$. Moreover, notice that $|f|_{|E}$ and $|h|_{|E}$ also satisfy (ii), (iii), and (iv). So if we define $g:= f_{|E} + h_{|E}$, then 
    \[
    g^*(s) \overset{{\rm(iv)}}= (f_{|E})^*(s)+(h_{|E})^*(s) = {f^*}_{|[0,\mu E)}(s)+{h^*}_{|[0,\mu E)}(s)\,\,\, \text{for all $s \in [0, \mu E)$}.
    \]
    Now we consider two cases. If $\mu E =\mu \supp{f}< \infty$, in view of Ryff's Theorem \cite[Corollary 1.7.6]{BS}, there exists $\tau: E \rightarrow [0, \mu E)$ such that $|g| = g^* \circ \tau$. Then we have
    \[
    |f|_{|E}(t) + |h|_{|E}(t) = |g(t)| =  (g^*\circ \tau)(t) = ({f^*}_{|[0,\mu E)}\circ\tau)(t)+({h^*}_{|[0,\mu E)}\circ \tau)(t)\,\,\, \text{$\mu$-a.e. on $E$}. 
    \]
    Furthermore,
    \begin{eqnarray*}
    \int_E(|f_{|E}(t)|+|h_{|E}(t)|)d\mu_{|E}(t) &=&  \int_E(({f^*}_{|[0,\mu E)}\circ\tau)(t)+({h^*}_{|[0,\mu E)}\circ \tau)(t))d\mu_{|E}(t)\\
    &=& \int_0^{\mu E} ({f^*}_{|[0,\mu E)}(s) + {h^*}_{|[0,\mu E)}(s))dm_{|[0,\mu E)}(s).
    \end{eqnarray*}
    Since both $\int_E|f|_{|E}\leq \int_0^{\mu E}{f^*}_{|[0,\mu E)}$ and $\int_E|h|_{|E}\leq \int_0^{\mu E}{h^*}_{|[0,\mu E)}$, we obtain 
    \begin{align*}
    \int_{E} |f|_{|E} =  \int_{E} ({f^*}_{|[0,\mu E)} \circ \tau)\,\,\, \text{ and}\,\,\, \int_{E} |h|_{|E} = \int_{E} ({h^*}_{|[0,\mu E)} \circ \tau).
    \end{align*}
    Thus, $|f| = f^* \circ \tau$ and $|h| = h^* \circ \tau$ $\mu$-a.e. on $E$. 
       
    On the other hand, if $\mu E = \mu \supp{f} = \infty$, then $\supp{f^*} =  \supp{h^*} = [0, \infty)$. So we may have  $\lim_{s\rightarrow\infty}g^*(s) > 0$ when $\lim_{s\rightarrow \infty}h^*(s) > 0$. In this case,  we consider $g_0(t) := g(t) - c$ where $c:= \lim_{s\rightarrow\infty}g^*(s)> 0$. Since $g$ and $g^*$ are equimeasurable, we have $|g| > c$ $\mu$-a.e. and so $(|g|-c)^*(s) = g^*(s) - c$ for all $s \in [0, \infty)$. Then $\lim_{t\rightarrow \infty}g_0^*(s) = 0$. By the modification of Ryff's Theorem \cite[Corollary 1.7.6]{BS}, there exists a measure preserving transformation $\tau: E \rightarrow [0, \infty)$ such that $|g_0| = g_0^*\circ \tau$. So $|f|= f^* \circ \tau$ $\mu$-a.e. on $E$ and $|g_0|= g^* \circ \tau$ $\mu$-a.e. on $E$. Therefore, $|h|=h^*\circ\tau$ $\mu$-a.e. on $E$.     
\end{proof}
  
    \begin{Remark}\label{rm:counter_zero}
    In view of Theorem \ref{th:necsuppBFS}.(v), the fact that $\int_{\Omega} hf = \int_0^{\mu\Omega} h^*f^*$ does not uniquely determine $h$. To demonstrate this, consider $f = f^* = \chi_{[0,1]}$, $h_1 = \chi_{[0,1] \cup[2,3]}$ and $h_2 = \chi_{[0,1] \cup[3,4]}$. Then $h_1^* = h_2^* = \chi_{[0,2]}$. Here $\int_\Omega h_if = 1 = \int_0^{\mu \Omega} h_i^*f^*$ for $i = 1,2$, but $h_1 \neq h_2$. This invalidates the proof of \cite[Theorem 3.1]{WL}. Moreover, this example further supports the need for a measure-preserving transformation from $E:= \supp{f} \cap \supp{h}$ to $[0, \mu E)$ rather than from $\supp f$ to $[0, \supp{f})$.    
    \end{Remark}
    
\subsection{Smooth points and smoothness in Banach function spaces}

In Theorem \ref{th:necsuppBFS}, we showed that norm-attaining regular functionals on r.i. Banach function spaces $X$ exhibit comonotonicity between a measurable function $f \in S_X$ and a function $h \in X'$ representing the regular functional. Using this result, we obtain additional necessary conditions for smooth points when the unique support functional at $f$ is regular. The second statement of the next theorem provides the rigidity in level functions.
\begin{Proposition}\label{prop:smoothsupport}
    Let $X$ be a r.i. Banach function space on nonatomic, $\sigma$-finite measure space $\Omega$ and $f \in S_X$ be a smooth point such that $\text{Grad}(f) = \text{RGrad}(f)$. Then the following statements hold.
    \begin{enumerate}[\rm(i)]
        \item $\supp{f} = \supp{h}$, where $h \in X'$ represents $F \in \text{Grad}(f)$.
        \item If $\|h\|_{X'} = \|(h^*)^0\|_{X'}$, then $h^* = (h^*)^0$.
    \end{enumerate}
\end{Proposition}

\begin{proof}
    (i): Let $f \in S_X$ be a smooth point and $\text{Grad}(f) = \text{RGrad}(f)$. Then $F$ is the only regular support functional at $f$. So, there exists $h \in S_{X'}$ such that $\|h\|_{X'} = \|F\|_{X^*} = F(x) = \int_\Omega hf = 1$. 
          
    Now, assume to the contrary that $\supp{f} \neq \supp{h}$ and without loss of generality, $\supp{f} \subsetneq \supp{h}$. Let us define $\tilde{h}$ such that 
    \[
    \tilde{h} = h \chi_{\supp{f}} - h\chi_{\supp{h} \setminus \supp{f}}.  
    \]
    Notice that $\tilde{h} \neq h$ a.e. However, 
    \[
   1 = \|\tilde{h}\|_{X'} = \|h\|_{X'} = \|F\|_{X^*} = F(f) = \int_\Omega hf =  \int_\Omega \tilde{h}f.
   \]
    Thus, $\tilde{h}$ represents a regular support functional $\tilde{F}$ different from $F$ at $f$. However, this is a contradiction because $f$ is a smooth point. Therefore, $\supp{f} = \supp{h}$.

    (ii): Suppose that $\|h\|_{X'} = \|(h^*)^0\|_{X'}$. In view of Theorem \ref{th:necsuppBFS}.(i), for a regular support functional $F$ represented by $h \in S_{X'}$ we have
    \[
    1 = \|(h^*)^0\|_{X'} =\|h\|_{X'} = \int_{\Omega}hf = \int_0^{\mu\Omega}h^*f^* = \int_0^{\mu\Omega}(h^*)^0f^*.  
    \]
    Assume to the contrary that $h^* \neq (h^*)^0$. From (i) we have $\supp{f} = \supp{h}$. Then in view of Theorem \ref{th:necsuppBFS}.(v), there exists a regular support functional $\tilde{F}$ at $f$ different from $F$ represented by $\sign{f} \cdot ((h^*)^0 \circ \tau)$ where $\tau:\supp{f} \rightarrow [0, \mu \supp{f})$ such that $|f| = f^* \circ \tau$ and $|f| = f^* \circ \tau$ $\mu$-a.e. on $\supp{f}$. But this is a contradiction because $f$ is a smooth point in $X$.  
\end{proof}

\section{Support functionals on Orlicz-Lorentz spaces}

In this section, we provide characterizations of support functionals on $\Lambda_{\varphi,w}$ and $\Lambda_{\varphi,w}^0$. First, we study norm-attaining singular functionals in Orlicz-Lorentz spaces. Even though the proofs of the following results are similar to those for Orlicz spaces \cite{Chen}, the methods cannot be transferred directly to Orlicz-Lorentz spaces for certain results. Hence, we include them for completeness and as a reference for our future work. After that, we provide characterizations of norm-attaining functionals and support functionals in both Luxemburg and Orlicz-Amemiya norms. 

\subsection{Auxiliary lemmata for singular functionals on Orlicz-Lorentz spaces} 

Let us recall an alternative definition of the norm of a singular functional on Orlicz-Lorentz spaces. In view of the next lemma, the results in this subsection hold for both Luxemburg and Orlicz-Amemiya norms. 

\begin{Lemma}\cite[Theorem 2.2]{KLT2}\label{lem:normsingular}
    For any singular functional $S$ of $\Lambda_{\varphi,w}$ equipped with the Luxemburg norm or the Orlicz-Amemiya norm, 
    \[
    \|S\| = \|S\|_{(\Lambda_{\varphi,w})^*} = \|S\|_{(\Lambda_{\varphi,w}^0)^*} = \sup\{S(f): \rho_{\varphi,w}(f) < \infty\}.
    \]
\end{Lemma}

Let us denote by $(\Lambda_{\varphi,w})^{*+}_{s}$ the set of all positive singular functionals on $\Lambda_{\varphi,w}$ and by $\Lambda_{\varphi,w}^+$  the set of $f \in \Lambda_{\varphi,w}$ such that $f \geq 0$ a.e. For $S \in (\Lambda_{\varphi,w})_s^*$ and $f \in \Lambda_{\varphi,w}^+$, we define 
\begin{align*}
S^+(f) &:= \sup\{S(g): 0\leq g(t) \leq f(t) \, \text{a.e.} \},\\
S^-(f) &:= -\inf\{S(g): 0\leq g(t) \leq f(t) \, \text{a.e.} \}.
\end{align*}
From their definitions it is clear  that $S^+, S^- \in (\Lambda_{\varphi,w})_s^{*+}$.

\begin{Theorem}
	If $S_1, S_2 \in (\Lambda_{\varphi,w})^{*+}_{s}$, then $\|S_1 + S_2\| = \|S_1\| + \|S_2\|$.
\end{Theorem}

\begin{proof}
	For any $f, g \in \Lambda_{\varphi,w}$ where $\rho_{\varphi,w}(f) < \infty$ and $\rho_{\varphi,w}(g) < \infty$, define $h(t) := \max\{|f(t)|, |g(t)|\}$. By the orthogonal subadditivity and monotonicity of $\rho_{\varphi,w}$, we obtain
	\[
	\rho_{\varphi,w}(h) \leq \rho_{\varphi,w}(h\chi_{|f(t)| > |g(t)|}) + \rho_{\varphi,w}(h\chi_{|f(t)| \leq |g(t)|}) \leq \rho_{\varphi,w}(f) + \rho_{\varphi,w}(g) < \infty.
	\]
	This implies that $\|S_1 + S_2\| \geq S_1(h) + S_2(h) \geq S_1(f) + S_1(g)$ and so $\|S_1 + S_2\| \geq \|S_1\| + \|S_2\|$ by Lemma \ref{lem:normsingular}. Therefore, $\|S_1 + S_2\| = \|S_1\| + \|S_2\|$.
\end{proof}

\begin{Theorem}\label{th:singulardecomp}
	For every $S \in (\Lambda_{\varphi,w})^{*}_{s}$, the equation $\|S\| = \|S^+\| + \|S^-\|$ holds.
\end{Theorem}

\begin{proof} 
	From Lemma \ref{lem:normsingular}, for every $\epsilon > 0$, there exist $f, g \in \Lambda_{\varphi,w}^+$ with $\rho_{\varphi,w}(f) < \infty$ and $\rho_{\varphi,w}(g) < \infty$ satisfying
	\[
	\|S^+\| - \epsilon < S(f) \,\,\, \text{and} \,\,\, \|S^{-}\| - \epsilon < S(-g).
	\]
	From orthogonal subadditivity and monotonocity of $\rho_{\varphi,w}$, we have
    \begin{eqnarray*}
    \rho_{\varphi,w}(f -g) &=& \rho_{\varphi,w}((f-g)\chi_{\{f > g\}} + (g-f)\chi_{\{g \geq f\}})\\
    &\leq& \rho_{\varphi,w}((f-g)\chi_{\{f > g\}}) + \rho_{\varphi,w}((g-f)\chi_{\{g \geq f\}})\\
    &\leq& \rho_{\varphi,w}(f) + \rho_{\varphi,w}(g) < \infty,    
    \end{eqnarray*}
    and so $\|S^+\| + \|S^-\| - 2\epsilon < S(f-g) \leq \|S\|$. Therefore, $\|S^+\| + \|S^-\| = \|S\|$.
\end{proof}

For the convenience, let us denote $S_{|A}(f) = S(f\chi_A)$ and $\|S_{|A}\| = \sup\{S(f\chi_A): \rho_{\varphi,w}(f) < \infty\}$ in view of Lemma \ref{lem:normsingular}. Moreover, using this notation we denote
\begin{align*}
    (S^+)_{|A}(f) &= S^+(f\chi_A),\\
    (S^-)_{|A}(f) &= S^-(f\chi_A),\\
    \|(S^+)_{|A}\| &= \sup\{S^+(f\chi_A): \rho_{\varphi,w}(f) < \infty\},\,\,\,\text{and}\\
    \|(S^-)_{|A}\| &= \sup\{S^-(f\chi_A): \rho_{\varphi,w}(f) < \infty\}.   
\end{align*}

\begin{Corollary}\label{cor:singulardisjoint}
	If $S \in (\Lambda_{\varphi,w})^{*}_{s}$ and $A, B \in \Sigma$ with $A \cap B = \emptyset$, the equation $\|S_{|A\cup B}\| =\|S_{|A}\| + \|S_{|B}\|$ holds. 
\end{Corollary}

\begin{proof}
	Notice that $(S^+)_{|A\cup B} = (S^+)_{|A} + (S^+)_{|B}$ and $(S^-)_{|A\cup B} = (S^-)_{|A} + (S^-)_{|B}$ . Hence by Theorem \ref{th:singulardecomp}, 
	\begin{eqnarray*}
	\|S_{|A \cup B}\| = \|(S^+)_{|A \cup B}\| + \|(S^-)_{|A \cup B}\| &=& \|(S^+)_{|A}\| + \|(S^+)_{|B}\| + \|(S^-)_{|A}\| + \|(S^-)_{|B}\|\\
	&=&\|S_{|A}\| + \|S_{|B}\|.
	\end{eqnarray*}
\end{proof}

\begin{Theorem}\label{th:smallpiecesingular}
	If $S \in (\Lambda_{\varphi,w})^{*}_{s}$ and $\epsilon > 0$, there exists a measurable subset $E\subset I$ such that $\|(S^+)_{|I \setminus E}\| < \epsilon$ and $\|(S^-)_{|E}\| < \epsilon$.
\end{Theorem}

\begin{proof}
	Let $f \in S_{\Lambda_{\varphi,w}}$ be such that $\|S\| - \epsilon < S(f)$. Define $E = \{t \in I : f(t) \geq 0\}$. Notice that
    \[
    S^+(f) = S^+(f \chi_E) + S^+(f\chi_{I \setminus E}) = S^+(f \chi_E) - S^+(-f\chi_{I \setminus E}) \leq S^+(f \chi_E) 
    \]
    and
    \[
    S^-(f) = S^-(f \chi_E) + S^-(f\chi_{I \setminus E}) = S^-(f \chi_E) - S^-(-f\chi_{I \setminus E}) \geq -S^-(-f \chi_E).
    \]

    So by Theorem \ref{th:singulardecomp}, we have
	\begin{eqnarray*}
	\|S^+\| + \|S^-\| - \epsilon = \|S\| - \epsilon < S(f) = S^+(f) - S^-(f) &\leq& S^+(f\chi_E) + S^-(-f\chi_{I\setminus E})\\
	&\leq& \|(S^+)_{|E}\| + \|(S^-)_{|I \setminus E}\|.
	\end{eqnarray*}
	Since $(\|S^+\| - \|(S^+)_{|E}\|) +(\|S^-\| - \|(S^-)_{|I \setminus E}\|) < \epsilon$, we obtain 
	\[
	\|(S^+)_{|I \setminus E}\| = \|S^+\| - \|(S^+)_{|E}\| < \epsilon \,\,\, \text{and} \,\,\, \|(S^-)_{|E}\| = \|S^-\| - \|(S^-)_{|I \setminus E}\| < \epsilon
	\] 
    by Corollary \ref{cor:singulardisjoint}.
\end{proof}

\begin{Theorem}\label{th:uniquedecompsingular}
	For every singular functional $S$ on $\Lambda_{\varphi,w}$, there exists a unique decomposition of $S$ given by $S = S^+ - S^- \in (\Lambda_{\varphi,w})^{*}_{s}$. 
\end{Theorem}

\begin{proof}
	Suppose that $S = S_1 -S_2$ where $S_1, S_2 \in (\Lambda_{\varphi,w})^{*}_{s}$ and $\|S_1\| + \|S_2\| = \|S\|$. For every $f \in \Lambda_{\varphi,w}$ where $f \geq 0$ a.e., we see that
	\begin{eqnarray*}
	S^+(f) = \sup\{S(g): 0\leq g(t) \leq f(t) \,\,\, \text{a.e.}\} &=& \sup\{S_1(g) - S_2(g): 0\leq g(t) \leq f(t) \,\,\, \text{a.e.}\}\\ 
	&\leq& \sup\{S_1(g): 0\leq g(t) \leq f(t) \,\,\, \text{a.e.}\}.
	\end{eqnarray*}
	Hence, $\|S^+\| \leq \|S_1\|$. On the other hand, we also have
	\begin{eqnarray*}
		S^-(f) = -\inf\{S(g): 0\leq g(t) \leq f(t) \,\,\, \text{a.e.}\} &=& -\inf\{S_1(g) - S_2(g): 0\leq g(t) \leq f(t) \,\,\, \text{a.e.}\}\\ 
		&\leq& -\inf\{-S_2(g): 0\leq g(t) \leq f(t)\,\,\, \text{a.e.}\}\\
		&=& \sup\{S_2(g): 0\leq g(t) \leq f(t) \,\,\, \text{a.e.}\}
	\end{eqnarray*}
	and so $\|S^-\| \leq \|S_2\|$. Since $\|S_1\| + \|S_2\| = \|S\|$, by Theorem \ref{th:singulardecomp} we obtain $\|S_1\| = \|S^+\|$ and $\|S_2\| = \|S^-\|$.  
	
	Now, for a given $\epsilon > 0$ take $f \in \Lambda_{\varphi,w}^+$ with $\|f\|_{\varphi,w} = 1$ such that $S^+(f) > \|S^+\| - \epsilon$. Take $E = \{t \in I : f(t) \geq 0\}$. In view of Theorem \ref{th:smallpiecesingular}, we have 
	\[
	\|(S^+)_{|E}\| = \|S^+\| - \|(S^+)_{|I \setminus E}\| > \|S^+\| - \epsilon = \|S_1\| - \epsilon.
	\]
	Hence, $\|(S_1)_{|I\setminus E}\| = \|S_1\| - \|(S_1)_{|E}\| \leq \|S_1\| - \|(S^+)_{|E}\| < \epsilon$. By a similar argument, we also obtain
	\[
	\|(S^-)_{|I\setminus E}\| = \|S^-\| - \|(S^-)_{|E}\| >\|S^-\| - \epsilon = \|S_2\| - \epsilon
	\]
	and so $\|(S_2)_{|E}\| = \|S_2\| - \|(S_2)_{|I \setminus E}\| \leq \|S_2\| - \|(S^-)_{|I \setminus E}\| < \epsilon$.

For every $f \in \Lambda_{\varphi,w}^+$ with $\rho_{\varphi,w}(f) < \infty$, we have
	\begin{eqnarray*}
		S^+(f) = (S^+)_{|E}(f) + (S^+)_{|I \setminus E}(f) &>& (S^+)_{|E}(f) - \epsilon\\
        &=& \sup\{S_1(g\chi_E)-S_2(g\chi_E): 0 \leq g(t) \leq f(t) \,\,\, \text{a.e.}\} - \epsilon\\
		&\geq& \sup\{S_1(g\chi_E)-\epsilon: 0 \leq g(t) \leq f(t) \,\,\, \text{a.e.}\} - \epsilon\\
		&=& \sup\{S_1(g\chi_E): 0 \leq g(t) \leq f(t)\,\,\, \text{a.e.}\} - 2\epsilon\\
		&=& (S_1)_{|E}(f) - 2\epsilon > S_1(f) - 3\epsilon.
	\end{eqnarray*}
	This shows that $0 \leq (S_1 - S^+)(f) < 3 \epsilon$ and so $\|S_1 - S^+\| = 0$. Therefore, $S_1 = S^+$ and $S_2 = S - S_1 = S - S^+ = S^-$.
\end{proof}

\begin{Theorem}\label{th:positive}
	$S \in (\Lambda_{\varphi,w})^{*+}_{s}$ always attains its norm.
\end{Theorem}

\begin{proof}
	Take a sequence of $(\epsilon_n) \downarrow 0$. For each $\epsilon_n$, there exists $f_n \in S_{\Lambda_{\varphi,w}}$ such that $\|S\| - \epsilon_n < S(f_n)$. Hence we see that $\|S\| = \sup_{n \in \mathbb{N}} S(f_n)$. Since $S(g) = 0$ for every $g \in (\Lambda_{\varphi,w})_a$, using the Lebesgue dominated convergence theorem, we consider $\rho_{\varphi,w}(f_n') \leq \frac{1}{2^n}$ where $f_n' = f_n - f_n\chi_{\{\frac{1}{k_n}\leq |f| \leq k_n\}}$ for some $k_n \in \mathbb{N}$. Now, define $f(t) = \sup_{n \in \mathbb{N}}|f_n'(t)|$. We claim that $\rho_{\varphi,w}(f)\leq 1$. Indeed, define $\tilde{f}_N:= \max_{1 \leq n \leq N}|f'_n|$ and $A_{N,n}$ be a measurable subset where $n$ is the smallest natural number such that $\tilde{f}_N(t) = f'_n(t)$ for almost all $t \in A_{N,n}$. Notice that $A_{N,n}$'s are pairwise disjoint. Then, by orthogonal subadditivity and monotonicity of $\rho_{\varphi,w}$,
    \[
    \rho_{\varphi,w}(\tilde{f}_N) \leq \sum_{1 \leq n \leq N}\rho_{\varphi,w}(f'_n \chi_{A_{N,n}})\leq\sum_{1 \leq n \leq N} \frac{1}{2^n}.
    \]
    Now by monotone convergence theorem, since $\tilde{f}_N\uparrow
    f$ a.e., we obtain
    \[
    \rho_{\varphi,w}(f) = \lim_{N \rightarrow\infty}\rho_{\varphi,w}(\tilde{f}_{N}) \leq \lim_{N \rightarrow\infty} \sum_{1 \leq n \leq N} \frac{1}{2^n}\leq 1.
    \]
    So $S(f) \le \|S\|$. Moreover, by positivity of $S$, we have $S(f) \geq \sup_{n \in \mathbb{N}}S(f_n) = \|S\|$ and so $S$ attains its norm.  
\end{proof}

\begin{Theorem}\label{th:normattainingdecomp}
	$S \in (\Lambda_{\varphi,w})^{*}_{s}\setminus\{0\}$ is norm-attaining if and only if there exists $E \in \Sigma$ such that $S^+ = S_{|E}$ and $S^- = S_{|I \setminus E}$. 
\end{Theorem}

\begin{proof}
	Suppose $S \in (\Lambda_{\varphi,w})^{*}_{s}\setminus \{0\}$ is norm-attaining at $f \in S_{\Lambda_{\varphi,w}}$. Let $E = \{t \in I : f(t) \geq 0\}$. We claim that $S_{|E} \in (\Lambda_{\varphi,w})^{*+}_{s}$ and $-S_{|I\setminus E} \in (\Lambda_{\varphi,w})^{*+}_{s}$. First, assume that $S_{|E} \notin (\Lambda_{\varphi,w})^{*+}_{s}$. Then there exists $g \in \Lambda_{\varphi,w}^+$ such that $S(g\chi_E) < 0$. Since $S(f) = 0$ for every $f \in (\Lambda_{\varphi,w})_a$, without loss of generality, assume that $\rho_{\varphi,w}(g) \leq \frac{1}{2}$ and $\rho_{\varphi,w}(f) \leq \frac{1}{2}$. 
    Define $h:= f\chi_{I \setminus E} - g\chi_{E}$. By the orthogonal subadditivity and monotonicity of $\rho_{\varphi,w}$, we see that 
    \begin{eqnarray*}
    \rho_{\varphi,w}(h) = \rho_{\varphi,w}(|f\chi_{I \setminus E} - g\chi_E|) \leq \rho_{\varphi,w}(|f|\chi_{I \setminus E} + |g|\chi_E) &\leq& \rho_{\varphi,w}(|f|\chi_{I \setminus E}) + \rho_{\varphi,w}(|g|\chi_E)\\
    &\leq& \rho_{\varphi,w}(f) + \rho_{\varphi,w}(g) \leq 1,      
    \end{eqnarray*}
    and so $h \in B_{\Lambda_{\varphi,w}}$. Notice that
	\begin{eqnarray*}
	\|S^-\| \geq S^-(-h) = S^+(-h) - S(-h) &=& \sup\{S(l): 0 \leq l(t) \leq - h(t)\,\,\, \text{a.e.}\} + S(h)\\
	&\geq& S(h) = S(f\chi_{I \setminus E}) - S(g\chi_E) > S(f\chi_{I \setminus E}).
	\end{eqnarray*}
	However, from Theorem \ref{th:singulardecomp} we have  
	\begin{equation}\label{eq:Snorm}
	\|S\| = \|S^+\| + \|S^-\| > S(f\chi_E) + S(f\chi_{I \setminus E}) = S(f) = \|S\|.
	\end{equation}
	This is a contradiction. Hence, $S_{|E} \in (\Lambda_{\varphi,w})^{*+}_{s}$.
	
	  On the other hand, if $-S_{|I \setminus E} \notin (\Lambda_{\varphi,w})^{*+}_{s}$, there exists $g \in \Lambda_{\varphi,w}^+$ such that $-S(g\chi_{I \setminus E}) < 0$. Without loss of generality, assume that $\rho_{\varphi,w}(g) \leq \frac{1}{2}$ and $\rho_{\varphi,w}(f) \leq \frac{1}{2}$. This time, define a function $h :=  f\chi_E + g\chi_{I \setminus E}$. Notice that 
    
	\[
		\|S^+\| \geq S^+(h) = S(h) + S^-(h) \geq S(h) = S(f\chi_{E}) - S(g\chi_{I \setminus E}) > S(f\chi_{E}).
	\]
	Now, similarly to (\ref{eq:Snorm}), we can show that $-S_{|I\setminus E} \in (\Lambda_{\varphi,w})^{*+}_{s}$.
    
	Conversely, by Theorem \ref{th:positive}, there exist $f, g \in \Lambda_{\varphi,w}$ such that $S_{|E}(f) = S^+(f) = \|S^+\|$ and $S_{|{I \setminus E}}(g) = S^-(g) = \|S^-\|$. Without loss of generality, assume that $\rho_{\varphi,w}(f\chi_E) \leq \frac{1}{2}$ and $\rho_{\varphi,w}(g\chi_{I \setminus E}) \leq \frac{1}{2}$. By the orthogonal subadditivity and monotonicity of $\rho_{\varphi,w}$, $\rho_{\varphi,w}(f\chi_{E} - g\chi_{I \setminus E}) \leq 1$. Therefore, by Theorem \ref{th:singulardecomp} we obtain 
	\[
	S(f\chi_{E} - g\chi_{I \setminus E}) =  S^+(f) + S^-(g) = \|S^+\| + \|S^-\| = \|S\|.
	\] 
	\end{proof}

\begin{Theorem}
	If $S \in (\Lambda_{\varphi,w})^{*}_{s} \setminus \{0\}$ attains its norm at $f \in S_{\Lambda_{\varphi,w}}$, then $S(f\chi_{E}) = \|S_{|E}\|$ for all $E \in \Sigma$.
\end{Theorem}
\begin{proof}
    This is an immediate consequence of Corollary \ref{cor:singulardisjoint}.
\end{proof}

\begin{Theorem}\label{th:NAsing}
	The set of all norm-attaining singular functionals is dense in $(\Lambda_{\varphi,w})^{*}_{s}$.
\end{Theorem}

\begin{proof}
    Let $S \in (\Lambda_{\varphi,w})^{*}_{s}$. By Theorem \ref{th:smallpiecesingular}, there exists a measurable subset $E$ such that $\|(S^+)_{I\setminus E}\| < \epsilon$ and $\|(S^-)_{|E}\| < \epsilon$. Define $S_1 = (S^{+})_{|E} - (S^{-})_{|I \setminus E}$. We see that $\|S_1\| = \|(S^+)_{|E}\| + \|(S^-)_{|I\setminus E}\|$ by Corollary \ref{cor:singulardisjoint}, and $S_1$ is norm-attaining by Theorem \ref{th:uniquedecompsingular} and \ref{th:normattainingdecomp}. Furthermore, we obtain
    \[
\|S - S_1\| = \|S^+ - (S_1)^+\| + \|S^- - (S_1)^-\| \leq 2 \epsilon, 
    \]
    and so the set of all norm-attaining singular functionals is dense in $(\Lambda_{\varphi,w})_s^*$.
\end{proof}

\subsection{Orlicz-Lorentz spaces equipped with the Luxemburg norm}
First we start with characterizing support functionals on $\Lambda_{\varphi,w}$. To this end, let us start with an explicit formula to compute the norm of a bounded linear functional on $\Lambda_{\varphi,w}$.

\begin{Theorem}\cite{KLT3} \label{th:lux}
 Let $\varphi$ be an Orlicz function and $w$ be a weight function. If $F$ is a bounded linear functional on $\Lambda_{\varphi,w}$, then $F= H + S$, where $H(f) = \int_I fh$ for some
$h\in \mathcal{M}^0_{\varphi_*,w}$,
$\|H\|= \|h\|^0_{\mathcal{M}_{\varphi_*,w}}$, $S(f)=0$
 for all $f\in (\Lambda_{\varphi,w})_a$, and     $\|F\|_{(\Lambda_{\varphi,w})^*} = \|h\|_{\mathcal{M}_{\varphi_*, w}}^0 + \|S\|$.
\end{Theorem}

Since the regular part $H$ of a bounded linear functional on $\Lambda_{\varphi, w}$ can be represented by an element $h \in \Lambda_{\varphi, w}' = \mathcal{M}_{\varphi_*,w}^0$, it is important to know when the infimum of 
\begin{equation}\label{eq:MOrlicz}
\|h\|_{\mathcal{M}_{\varphi_*,w}^0} = \inf_{k > 0}\frac{1}{k}(1 + Q_{\varphi_*,w}(kh))
\end{equation}
can be obtained. In certain cases, depending on the function $\varphi_*$, we can find an interval or a singleton set of positive real numbers that attains the infimum \cite{KT}.

\begin{Definition}\label{def: MintervalK}
Let $\varphi$ be an Orlicz function. For $f \in \mathcal{M}_{\varphi,w}$, the interval $\bar{K}(f) = [\bar{k}^*(f), \bar{k}^{**}(f)]$ is given by 
\begin{align*}
    \bar{k}^*(f) &= \inf\left\{k > 0 : \rho_{\varphi_*,w}\left(\varphi'_{+}\left(\frac{k(f^*)^0}{w}\right)\right) \geq 1\right\}\\
    \bar{k}^{**}(f) &= \sup\left\{k > 0 : \rho_{\varphi_*,w}\left(\varphi'_{+}\left(\frac{k(f^*)^0}{w}\right)\right) \leq 1\right\}.
\end{align*}
The constant $\bar{\theta}(f)$ is defined by 
\[
\bar{\theta}(f) = \inf\left\{\lambda > 0: Q_{\varphi,w}\left(\frac{f}{\lambda}\right) < \infty\right\}.
\]
\end{Definition}
\noindent For $f \in \mathcal{M}_{\varphi,w}$, we can see that $0 \leq \bar{k}^*(f) \leq \bar{k}^{**}(f) \leq 1/ \bar{\theta}$. Indeed, the second inequality is immediate from their definitions. To show the third inequality, assume to the contrary that $\bar{k}^{**} > 1/ \bar{\theta}$. Then there exists $k \in (1/\bar{\theta}, \bar{k}^{**})$ such that $\rho_{\varphi_*,w}\left(\varphi'_{+}\left(\frac{k(f^*)^0}{w}\right)\right) \leq 1$. Then by the definition of the Orlicz-Amemiya norm and Young's equality, we see that
\begin{eqnarray*}
\|f\|_{\mathcal{M}_{\varphi,w}}^0 \geq \int_I (f^*)^0\cdot \varphi'_{+}\left(\frac{k(f^*)^0}{w}\right) &=&  \frac{1}{k}\int_I \frac{k(f^*)^0}{w}\cdot \varphi'_{+}\left(\frac{k(f^*)^0}{w}\right)w \\ 
&=& \frac{1}{k}(Q_{\varphi,w}(kf) + \rho_{\varphi_*,w}\left(\varphi'_{+}\left(\frac{k(f^*)^0}{w}\right)\right) \\
&=& \infty,
\end{eqnarray*}
which is a contradiction.

In the case of $\varphi$ being an $N$-function (i.e.  $\lim_{u \rightarrow 0}\frac{\varphi(u)}{u} = 0$ and $\lim_{u \rightarrow \infty}\frac{\varphi(u)}{u} = \infty$), it was shown in \cite[Theorem 5.4.(iii)]{KT} that the infimum for (\ref{eq:MOrlicz}) can be obtained from any $k \in \bar{K}(f)$ because $k^{**}(f) < \infty$. However, the proof relied on the fact that $\varphi$ is an $N$-function if and only if $\varphi_*$ is an $N$-function.

Hence, we extend this fact to any $N$-functions at infinity with a different approach. The same observation for Orlicz-Lorentz spaces equipped with the Orlicz norm is shown in \cite[Remark 3.4]{FK}. Inspired by this result, we make an analogous observation on $\mathcal{M}_{\varphi,w}^0$.

\begin{Lemma}\label{lem:Ninf}
Let $\varphi:\mathbb{R}^+ \rightarrow [0, \infty]$ be a left-continuous, convex function where $\varphi(0) = 0$ and $\varphi$ is not identical to $0$ or $\infty$ on $\mathbb{R}^+$. 
\begin{enumerate}
    \item Assume $b_{\varphi} < \infty$. Then $\bar{k}^{**}(f) < \infty$ for every $f \in \mathcal{M}_{\varphi,w}$.
    \item Assume $b_{\varphi} = \infty$, i.e. $\varphi$ is an Orlicz function. If $\varphi$ is an $N$-function at infinity, then  $\bar{k}^{**}(f) < \infty$ for every $f \in \mathcal{M}_{\varphi,w}$.
\end{enumerate}

\end{Lemma}

\begin{proof}
    From the fact that a level function can be expressed as a product of a decreasing function and the weight $w$ \cite{Hal}, we denote $g = g^* = \frac{(f^*)^0}{w}$ for simplicity. 
    
    (1): If $b_{\varphi} < \infty$  and $f \in \mathcal{M}_{\varphi,w}$, we have for every $k \leq \frac{1}{\bar{\theta}(f)}$ 
    \[
    Q_{\varphi,w}(kf) = \int_I \varphi(kg)w = \int_{\{kg > b_{\varphi}\}} \varphi(kg)w + \int_{\{kg \leq b_{\varphi}\}} \varphi(kg)w < \infty.
    \]
    This shows that $kg(t) \leq b_{\varphi}$ a.e., in particular, $k\leq \frac{b_{\varphi}}{g(0)}< \infty$. Since this holds for all $k \leq \frac{1}{\bar{\theta}(f)}$, we have $\frac{1}{\bar{\theta}(f)} \leq \frac{b_{\varphi}}{g(0)}$. Therefore, from the fact that $\bar{k}^{**}(f) \leq \frac{1}{\bar{\theta}(f)}$,  we obtain $\bar{k}^{**}(f) < \infty$.   
 
    (2): Assume that $\varphi$ is a $N$-function at infinity. Denote $a_{\varphi_*} = \sup\{u \geq 0: \varphi_*(u) =0\} < \infty$. Since $\varphi$ is a $N$-function at infinity, $\varphi_*$ is finite. Hence, there exists $u_f>0$ such that $\varphi_*^{-1}(u_f) > a_{\varphi_*}$. Moreover, $W(t)$ is continuous and $W(\infty) = \infty$. So there exists $a_0 \in I$ such that $\frac{1}{W(a_0)} = u_f$. Now by the fact that $\lim_{u\rightarrow\infty}\varphi_+'(u) =  \lim_{u\rightarrow\infty}\frac{\varphi(u)}{u} = \infty$, we can find $\tilde{u_f} < \infty$ such that $\varphi_+'(\tilde{u_f}) \geq \varphi_*^{-1}\left(\frac{1}{W(a_0)}\right)$. Since $g$ is decreasing and $\varphi_+'$ is increasing, we have for every $k \in [\frac{\tilde{u_f}}{g(a_0)}, \infty)$ 
    \begin{eqnarray*}
    \rho_{\varphi_*,w}(\varphi_+'(kg)) = \int_I\varphi_*(\varphi_+'(kg))w &>& \int_{0}^{a_0}\varphi_*(\varphi_+'(kg))w \geq
    \varphi_*(\varphi_+'(kg(a_0)))W(a_0)\\
    &\geq& \varphi_*(\varphi_+'(\tilde{u_f}))W(a_0) \geq W(a_0)\cdot \frac{1}{W(a_0)}=1.
    \end{eqnarray*}
    Therefore, $\bar{k}^{**} < \infty$ by the definition.
    
\end{proof}

By Lemma \ref{lem:Ninf}, we have a broader class of the space $\mathcal{M}_{\varphi,w}^0$ attaining the infimum value for the Orlicz norm on these intervals. Since $\varphi$ being $N$-function at infinity guarantees $\bar{k}^{**} < \infty$, the same proof as in \cite[Theorem 6.4.(iii)]{KT} holds.
\begin{Theorem}\label{th:MOrlicz}\cite[Theorem 6.4.(iii)]{KT} Let $\varphi$ be an $N$-function at infinity. Then for a function $f \in \mathcal{M}_{\varphi,w}$, there exists an interval $\bar{K}(f) = [\bar{k}^{*}(f),\bar{k}^{**}(f)]$ on which the Orlicz norm $\|f\|_{\mathcal{M}_{\varphi,w}}^0$ is attained. In other words,
 \[
 \|f\|_{\mathcal{M}_{\varphi,w}}^0 = \frac{1}{k}(1 + Q_{\varphi,w}(kf)) \,\,\, \text{for every}\,\,\, k \in \bar{K}(f).
 \]
\end{Theorem}
\begin{Theorem}\label{supplux}
 Let $\varphi$ be an Orlicz function and $w$ be a weight function. Let $F = H + S$ be a bounded linear functional on $\Lambda_{\varphi,w}$, where $H(f) = \int_I fh$ for some $h \in \mathcal{M}_{\varphi_*,w}^0$ for all $f \in \Lambda_{\varphi,w}$ and $S(f) = 0$ for every $f \in (\Lambda_{\varphi,w})_a$. Then $F$ is norm-attaining at $f \in S_{\Lambda_{\varphi,w}}$ if and only if for some $k \in \bar{K}(h)$,
\begin{enumerate}[\rm(i)]
\item $\rho_{\varphi,w}(f) =1$,
\item $\|S\| = S(f)$, and
\item $\int_I khf= \int_I kh^*f^* = \int_I k(h^*)^0f^* = \rho_{\varphi,w}(f) + Q_{\varphi_*,w}(kh)$.
\end{enumerate} 
\end{Theorem}

\begin{proof}
    Let $F = H +S \in X^*$ be a norm-attaining at $f \in S_{\Lambda_{\varphi,w}}$, $h \in \mathcal{M}_{\varphi_*,w}^0$ that represents the regular functional $H$, and $k \in \bar{K}(h)$. Then by Proposition \ref{prop:bothNA}, both the regular functional $H$ and the singular functional $S$ attain the norm at $f$. Hence, we have condition (ii) immediately. Moreover, we also have $\|h\|_{\mathcal{M}_{\varphi,w}}^0 = \|(h^*)^0\|_{\mathcal{M}_{\varphi,w}}^0$. So the first two equalities in condition (iii) hold by Theorem \ref{th:necsuppBFS}.(i).

    Now by Young's inequality, we see that
    \begin{eqnarray*}
        \int_I khf = \int_Ik(h^*)^0f^* \leq \int_I \varphi_*\left(\frac{k(h^*)^0}{w}\right)w +  \int_I \varphi(f^*)w = \rho_{\varphi,w}(f) + Q_{\varphi_*, w}(kh).
    \end{eqnarray*}
    Since $\rho_{\varphi,w}(f) \leq \|f\|_{\varphi,w}\leq 1$ and $k \in \bar{K}(h)$, we obtain
    \begin{eqnarray*}
        \|H\| = H(f) = \frac{1}{k}\int_I khf \leq \frac{1}{k}\left( \rho_{\varphi,w}(f) + Q_{\varphi_*, w}(kh)\right) \leq \frac{1}{k}(1 + Q_{\varphi_*, w}(kh)) = \|h\|_{\mathcal{M}_{\varphi_*, w}}^0 = \|H\|.  
    \end{eqnarray*}
    This shows condition (i) and the last equality in condition (iii).

To show the converse, let $F = H + S$ be a bounded linear functional on $\Lambda_{\varphi,w}$ satisfying (i),(ii) and (iii). For $k \in \bar{K}(h)$, $\|h\|^0_{\mathcal{M}_{\varphi_*,w}} = \frac{1}{k}(1 + Q_{\varphi_*,w}(kh))$ by Theorem \ref{th:MOrlicz}. From Theorem \ref{th:lux}, $\|F\| = \|h\|_{\mathcal{M}_{\varphi_*,w}^0} + \|S\|$. Hence
\small
\begin{eqnarray*}
\|F\| =  \|h\|^0_{\mathcal{M}_{\varphi_*,w}} + \|S\| \overset{(2)}{=} \frac{1}{k}(1 + Q_{\varphi_*,w}(kh)) + S(f) &\overset{(1)}{=}&  \frac{1}{k}(\rho_{\varphi,w}(f) + Q_{\varphi_*,w}(kh)) + S(f)\\
&\overset{(3)}{=}& \frac{1}{k} \int_I khf + S(f)\\
&=& H(f) + S(f) = F(f).  
\end{eqnarray*}
\normalsize
Therefore, $F\in (\Lambda_{\varphi,w})^*$ is norm-attaining at $f\in S_{\Lambda_{\varphi,w}}$.    
\end{proof}

\begin{Remark}\label{rm:counter_one}
 We mention that condition (iii) in Theorem \ref{supplux} does not imply that $h^* = (h^*)^0$ a.e. To show this, suppose that $I = [0,1]$, $\varphi(u) = u^2$, and $w(t) = \frac{1}{\sqrt{1 + t}}$. Then $\varphi_*(v) = \frac{v^2}{4}$. Define a function $f:= \frac{1}{c}$ for  where $c^2 = 2\sqrt{2} - 2 = W(1) = \int_0^1w$. Since $\rho_{\varphi,w}(f) = \frac{1}{c^2}\int_0^1w = 1$, we have $\|f\|_{\varphi,w} = 1$. Now, define another function
\[
h(t):= \frac{1}{7c}\left(\frac{-t^2 + 2t + 8}{\sqrt{1 + t}} + (2\sqrt{1 + t} - 2)(-2t +2)\right)\chi_{[0,1]}(t) = h^*(t),
\]
which is the derivative of $H(t)= \int_0^t h^*(s)ds =  \frac{1}{7c}(2\sqrt{1+t} -2)(7 - (t-1)^2) = \frac{W(t)}{7c}\cdot (7 - (t-1)^2)$ defined on $[0,1]$. Then  $\frac{H(t)}{W(t)}$ is strictly increasing on $[0,1]$. Hence, $[0,1]$ is the only maximal level interval of $h^*$. This shows that $\frac{(h^*)^0(t)}{w(t)} = \frac{H(1)}{W(1)} = \frac{1}{7c}$ for $t\in [0,1]$. Furthermore, 
\[
Q_{\varphi_*,w}(kh) = \int_0^1\varphi_*\left(\frac{k(h^*)^0}{w}\right)w = \frac{k^2}{4c^2}W(1) = \frac{k^2}{4}.
\]
So we obtain 
\[
\|h\|_{\mathcal{M}_{\varphi,w}}^0 = \inf_{k> 0} \frac{1}{k}(1 + Q_{\varphi_*,w}(kh)) = \inf_{k > 0}\frac{4+k^3}{4k} = 1.
\]
This shows that
\[
\int hf = \int h^*f^* =\frac{1}{c}\int_0^1h^* = \frac{1}{c} \int_0^1(h^*)^0 = \frac{1}{c}H(1) = 1 = \|f\|_{\varphi,w}\|h\|_{\mathcal{M}_{\varphi_*,w}}^0.  
\]
However, $h^* \neq (h^*)^0$. This invalidates the proof of \cite[Theorem 3.1]{WL}. On the other hand, if $f$ is a smooth point, then $h^* = (h^*)^0$ in view of Proposition \ref{prop:smoothsupport}.(ii). 
\end{Remark}

Since $\Lambda_{\varphi, w}$ is not necessarily separable, we may have singular functionals. However, some points on the unit sphere do not have singular support functionals. The following lemma will be useful.

\begin{Lemma}\label{lem:theta}
    Let $f \in \Lambda_{\varphi,w}$. Then $\theta(f) = \inf\{\|f - g\|_{\varphi,w} : g \in (\Lambda_{\varphi,w})_a\} = \inf\{\|f - g\|_{\varphi,w}^0 : g \in (\Lambda_{\varphi,w}^0)_a\}$.
\end{Lemma}

\begin{proof}
    In view of \cite[Theorem 2.1]{KLT2}, we have 
    \begin{eqnarray*}
    \theta := \theta(f) &=& \lim_{n \rightarrow \infty}\{\|f - f_n\|_{\varphi,w} : f_n = f\chi_{\{\frac{1}{n}\leq |f| \leq n\}}\}\\
    &=&\lim_{n \rightarrow \infty}\{\|f - f_n\|_{\varphi,w} ^0: f_n = f\chi_{\{\frac{1}{n}\leq |f| \leq n\}}\}\\
    &\geq& \inf\{\|f - g\|_{\varphi,w} ^0: g \in (\Lambda_{\varphi,w}^0)_a\}\\
    &\geq&\inf\{\|f - g\|_{\varphi,w} : g \in (\Lambda_{\varphi,w})_a\}. 
    \end{eqnarray*}
    We claim that $\inf\{\|f - g\|_{\varphi,w} : g \in (\Lambda_{\varphi,w})_a\} \geq \theta$. To show this, let $0< \epsilon < \frac{\theta}{3}$ be arbitrary and $0< \alpha < 1$ such that $\frac{1-\alpha}{\theta- 2\epsilon} > \frac{1}{\theta - \epsilon}$. Since the set of simple functions with support of finite measure is dense in $(\Lambda_{\varphi,w})_a$, let $h \in (\Lambda_{\varphi,w})_a$ be a simple function which support is finite and let $h_0 = \sup\{|h(t)|: t \in I\}$. For every $n \in \mathbb{N}$, define $E_n:= \{t \in I: |f(t)| \geq n\} \cup \{ |f(t)| < \frac{1}{n}\}$. Then there exists $N_1 \in \mathbb{N}$ with $N_1 \geq \frac{g_0}{\alpha}$ such that for every $n \geq N_1$,
    \begin{eqnarray*}
        |f(t)- h(t)| \geq |f(t)| - |h(t)| \geq  |f(t)| - n\alpha &\geq&|f(t)| - \alpha|f(t)|\\
        &\geq& (1- \alpha) |f(t)|\,\,\,\text{a.e. on } t \in \left\{|f| \geq n\right\}.
    \end{eqnarray*}
    Similarly, there exists $N_2 \in \mathbb{N}$ with $N_2 \geq \frac{\alpha}{g_0}$ such that for every $n \geq N_2$,
    \begin{eqnarray*}
        |f(t)- h(t)| \geq |f(t)| - |h(t)| \geq  |f(t)| - \frac{1}{n}\alpha &\geq&|f(t)| - \alpha|f(t)|\\
        &\geq& (1- \alpha) |f(t)|\,\,\,\text{a.e. on } t \in \left\{|f| \leq \frac{1}{n}\right\}.
    \end{eqnarray*}

    Hence, for any $n \geq N = \max\{N_1, N_2\}$, we always have $ |f(t)- h(t)| \geq (1 - \alpha)|f(t)|$ for almost all $t \in E_n$. Then, by the monotonicity and orthogonal subadditivity of $\rho_{\varphi,w}$ we obtain
    \begin{eqnarray*}
        \rho_{\varphi,w}\left(\frac{f - h}{\theta - 2\epsilon}\right) \geq \rho_{\varphi,w}\left(\frac{(f - h)\chi_{E_n}}{\theta - 2\epsilon}\right) &\geq& \rho_{\varphi,w}\left(\frac{1 - \alpha}{\theta - 2\epsilon}f\chi_{E_n}\right)\\ 
        &\geq& \rho_{\varphi,w}\left(\frac{f\chi_{E_n}}{\theta - \epsilon}\right)\\
        &\geq& \rho_{\varphi,w}\left(\frac{f}{\theta - \epsilon}\right) - \rho_{\varphi,w}\left(\frac{f\chi_{F_m^c}}{\theta - \epsilon}\right)\\
        &\geq& \infty - M  = \infty,
    \end{eqnarray*}
    where $M = \varphi(n)\cdot W(mE_n^c)< \infty$ because $mE_n^c < \infty$. This shows that $\|f - g\|_{\varphi,w}  \geq \theta - 2\epsilon$ by the definition of the Luxemburg norm. For $g \in (\Lambda_{\varphi,w})_a$ and $0< \epsilon< \frac{\theta}{3}
    $, we can always find a simple function $h$ with support of finite measure such that $\|h - g\| < \epsilon$. Thus, we obtain 
    \[
    \|f - h\|_{\varphi,w} \geq \|f - g\|_{\varphi,w} - \|g - h\|_{\varphi,w} \geq \theta - 3\epsilon
    \]
    for every $0< \epsilon < \frac{\theta}{3}$. This shows that $\|f - g\|_{\varphi,w} \geq \theta$ for every $g \in (\Lambda_{\varphi,w})_a$. Consequently, we obtain $\inf\{\|f - g\|_{\varphi,w} : g \in (\Lambda_{\varphi,w})_a\} \geq \theta$.
\end{proof}

\begin{Theorem}\label{th:onlyreg}
	   Let $\varphi$ be an Orlicz function and $w$ be a weight function. Let $f \in S_{\Lambda_{\varphi, w}}$. Then $\text{Grad}\,(f) = \text{RGrad}\,(f)$ if and only if $\theta(f) < 1$.
\end{Theorem}

\begin{proof}
	Let $F \in \text{Grad}(f)$. Assume $\theta(f) = \inf\{\|f - g\|_{\varphi,w}: g \in (\Lambda_{\varphi,w})_a\} < 1$ in view of Lemma \ref{lem:theta}. Then there exists $g \in (\Lambda_{\varphi,w})_a$ such that $\|f -g\|_{\varphi,w} < 1$. Now we show that $S = 0$. Indeed, for $F = H + S$ where $S \neq 0$, we have
	\begin{eqnarray*}
	1 = \|f\|_{\varphi,w} = F(f) = H(f) + S(f) \leq \|H\| + S(f - g) &\leq& \|H\| + \|S\|\|f - g\|_{\varphi,w}\\ &<& \|H\| + \|S\| = \|F\| = 1,
	\end{eqnarray*}
	which leads to a contradiction. Hence we see that $F \in \text{RGrad}(f)$.
	
	Conversely, assume $\text{Grad}\,(f) = \text{RGrad}\,(f)$.  From the fact that $\rho_{\varphi,w}(f) \leq 1$, we always have $\theta(f) \leq 1$. If $\theta(f) = 1$, there exists a singular support functional $S \neq 0$ by the Hahn-Banach Theorem. Therefore, we must have $\theta(f) < 1$ so that no support functional on $f$ is singular.  
\end{proof}

\begin{Theorem}\label{th:noreg}
     Let $\varphi$ be an Orlicz function and $w$ be a weight function. If $f \in \Lambda_{\varphi, w}\setminus\{0\}$ and $\rho_{\varphi,w}(f) < 1$, then $\text{RGrad}\,(f) = \emptyset$.
\end{Theorem}

\begin{proof}
    The statement is a direct consequence of Theorem \ref{supplux}.
\end{proof}

When $\rho_{\varphi,w}(f) = 1$, the characterization of a support functional at $f$ requires more attention because the modulars $\rho_{\varphi,w}$ and $Q_{\varphi_*,w}$ involve decreasing rearrangements and level functions. First, we present the necessary conditions for a regular support functional. 

\begin{Theorem}\label{th:suffsupp}
     Let $\varphi$ be an Orlicz function and $w$ be a weight function. Assume $\rho_{\varphi,w}(f) = 1$. If a regular functional $H$ represented by $h \in \mathcal{M}_{\varphi_*,w}^0$ supports $f$, then the following conditions hold:
    \begin{enumerate}[\rm(i)]
        \item There exists $g = \|g\|_{\mathcal{M}_{\varphi_*,w}}^0\cdot h \in \mathcal{M}_{\varphi_*,w}^0$ such that $\sign{f} = \sign{g}$ a.e. on $\supp{f}$ and $\supp{f} \subset \supp{g}$ a.e. 
        \item There exists a measure-preserving transformation $\tau: \supp{f} \rightarrow \supp{f^*}$ satisfying $|g(t)| = (g^* \circ \tau)(t)$ a.e. on $\supp{f}$ and $|f(t)|  = (f^*\circ \tau)(t)$ a.e. on $\supp{f}$ such that $\frac{|g(t)|}{(w^{g^*}\circ\tau)(t)} \in \partial\varphi(|f(t)|)$ a.e. on $\supp{f}$.
        \item $\rho_{\varphi,w}(f)  = \rho_{\varphi,w^{g^*}}(f)$.
    \end{enumerate}
\end{Theorem}

\begin{proof}
    Suppose that $H \in (\Lambda_{\varphi,w})^*$ supports $f \in S_{\Lambda_{\varphi,w}}$. Let $k \in \bar{K}(h)$. From the fact that $\rho_{\varphi,w}(f) = 1$ and the condition (iii) in Theorem \ref{supplux}, we obtain
	\begin{equation}\label{eq:integralmodularequal}
	\int_I khf = \int_I kh^*f^* =  \int_I k(h^*)^0f^* = \int_I\varphi(f^*)w + \int_I\varphi_*\left(\frac{k(h^*)^0}{w}\right)w = 1 + Q_{\varphi,w}(kh).
	\end{equation}
    Furthermore, notice that  $k(h^*)^0(s)f^*(s) \leq  \varphi_*\left(\frac{k(h^*)^0(s)}{w(s)}\right)w(s) + \varphi(f^*(s))w(s)$ a.e. by Young's inequality. Hence, the equation (\ref{eq:integralmodularequal}) shows that $k(h^*)^0(s)f^*(s) = \varphi_*\left(\frac{k(h^*)^0(s)}{w(s)}\right)w(s) + \varphi(f^*(s))w(s)$ a.e. and so  $\frac{k(h^*)^0(s)}{w(s)} \in \partial\varphi(f^*(s))$ a.e. 

    Now let $g(t) = k\cdot h(t)$. Then from (\ref{eq:integralmodularequal}) we obtain
    \[
	1 = \|H\| = H(f) = \int_I hf = \frac{1}{k}\int_I khf = \frac{1}{k}(1 + Q_{\varphi_*,w}(kh)) = \|h\|_{\mathcal{M}_{\varphi_*,w}}^0
	= \frac{1}{k}\|g\|_{\mathcal{M}_{\varphi_*,w}}^0.
	\]
    Hence, $h(t) = \frac{g(t)}{\|g\|_{\mathcal{M}_{\varphi_*, w}}^0}$ a.e. This shows that  
    \begin{equation}\label{eq:subdiff}
    \frac{(g^*)^0(s)}{w(s)} \in \partial\varphi(f^*(s))\,\,\, a.e.
    \end{equation}
    Moreover, we claim that $\supp f \subset \supp g$. Indeed, let $s \in \supp{f^*}$, then $\frac{(g^*)^0(s)}{w(s)} \neq 0$ because $\varphi_-'(f^*(s)) > 0$ for every $s \in \supp{f^*}$. Hence $(g^*)^0(s) \neq 0$ and so our claim holds from the fact that $\supp{(g^*)^0} = \supp{g^*}$ and Theorem \ref{th:necsuppBFS}.(ii). By Theorem \ref{th:necsuppBFS}.(i), we have $\sign f = \sign h$ a.e.  on $\supp{f} \cap \supp{h} = \supp{f}$ and so (i) holds. 

    In view of Theorem \ref{th:necsuppBFS}.(v), let $\tau: \supp f \rightarrow \supp f^*$ such that $|f| = f^* \circ \tau$ a.e. on $\supp f$ and $|g| = g^* \circ \tau$ a.e. on $\supp f$. Since $w^{g^*} \prec w$, we see from the Young's inequality that

    \begin{eqnarray*}
        \int_I |gf| \overset{(\ref{eq:integralmodularequal})}{=} \,\,\int_I (g^*)^0f^*
        &\overset{(\ref{eq:subdiff})}=& \int_I \varphi(f^*)w + \int_I \varphi_*\left(\frac{(g^*)^0}{w}\right)w\\
        &=& \int_I\varphi(f^*)w + \int_{\supp{g^*}} \varphi_*\left(\frac{g^*}{ w^{g^*}}\right)w^{g^*}\\
        &\geq& \int_I\varphi(f^*)w^{g^*} + \int_{\supp{f}} \varphi_*\left(\frac{g^*\circ\tau}{ w^{g^*}\circ\tau}\right)(w^{g^*}\circ\tau)\\
        &=&\int_{\supp{f}}\varphi(|f|)(w^{g^*}\circ\tau) + \int_{\supp{f}} \varphi_*\left(\frac{|g|}{w^{g^*}\circ\tau}\right)(w^{g^*}\circ\tau)\\
        &\geq&  \int_I |gf|.
    \end{eqnarray*}
    Hence, we get the condition (iii) and 
    \begin{equation} \label{eq:equality_one}
        \int_{\supp{f}}\varphi(|f|)(w^{g^*}\circ\tau) + \int_{\supp{f}} \varphi_*\left(\frac{|g|}{w^{g^*}\circ\tau}\right)(w^{g^*}\circ\tau) = \int_I |gf|.
    \end{equation} 
    From the fact that
    \[
    |g(t)f(t)| \leq \varphi(|f(t)|)(w^{g^*}\circ\tau)(t) + \varphi_*\left(\frac{|g(t)|}{(w^{g^*}\circ\tau)(t)}\right)(w^{g^*}\circ\tau)(t)\,\,\, \text{a.e. on } \supp{f}
    \]
    by Young's inequality, the equation (\ref{eq:equality_one}) shows that 
    \[
    |g(t)f(t)| = \varphi(|f(t)|)(w^{g^*}\circ\tau)(t) + \varphi_*\left(\frac{|g(t)|}{(w^{g^*}\circ\tau)(t)}\right)(w^{g^*}\circ\tau)(t)\,\,\, \text{a.e. on } \supp{f}.
    \] 
    Therefore, we obtain condition (ii).
\end{proof}

\begin{Remark}\label{rm:atzero}
If $\varphi_+'(0) = 0$, then $\partial\varphi(0) = [\varphi_-'(0), \varphi_+'(0)] = [-\varphi_+'(0), \varphi_+'(0)] = \{0\}$. Then we can deduce that $\supp{f} = \supp{g}$ in Theorem \ref{th:suffsupp} from the subdifferential condition. Indeed, from condition (i) in Theorem \ref{th:suffsupp}, we have $\supp f \subset \supp g$. For $t \in \supp{g}$ we see that $\frac{|g(t)|}{(w^{g^*}\circ\tau)(t)} > 0$. Then we have $\frac{|g(t)|}{(w^{g^*}\circ\tau)(t)}  \in \partial\varphi(|f(t)|)$ and so $|f(t)| > 0$ by the assumption $\varphi_+'(0) = 0$. This shows that $t \in \supp{f}$ and so $\supp{f} = \supp{g}$. 

However, if $c:=\varphi_+'(0) > 0$, we have $\frac{|g(t)|}{(w^{g^*}\circ\tau)(t)} \in \partial\varphi(0) = [-c,c]$ for every $t \in \supp{g} \setminus \supp{f}$. 
\end{Remark}

Now, we show that the converse statement of the previous theorem holds.

\begin{Theorem}\label{th:necsupp}
     Let $\varphi$ be an Orlicz function and $w$ be a weight function. Let $\rho_{\varphi,w}(f) = 1$ and let $H$ be a regular functional represented by $h\in \mathcal{M}_{\varphi_*, w}^0$ satisfying the following conditions:
    \begin{enumerate}[\rm(i)]
        \item There exists $g = \|g\|_{\mathcal{M}_{\varphi_*,w}}^0\cdot h\in \mathcal{M}_{\varphi_*,w}^0$ such that $\sign{f} = \sign g$ a.e. on $\supp{f}$ and $\supp{f} \subset \supp{g}$ a.e.
        \item There exists a measure-preserving transformation $\tau: \supp{f} \rightarrow \supp{f^*}$ satisfying $|g(t)| = (g^* \circ \tau)(t)$ a.e. on $\supp{f}$ and $|f(t)| = (f^*\circ \tau)(t)$ a.e. on $\supp{f}$ such that $\frac{|g(t)|}{(w^{g^*}\circ\tau)(t)} \in \partial\varphi(|f(t)|)$ a.e. on $\supp{f}$.\label{cond:gtaug}
        \item $\rho_{\varphi,w}(f) = \rho_{\varphi,w^{g^*}}(f)$\label{cond:modularequal}.
    \end{enumerate}
     Then the regular functional $H$ is a support functional at $f$. 
\end{Theorem}

\begin{proof}
    Without loss of generality, assume $\|H\| = \|h\|_{\mathcal{M}_{\varphi_*,w}}^0= 1$. Let $h \in \mathcal{M}_{\varphi_*,w}^0$ represent the regular functional $H$ satisfying the conditions (i), (ii), and (iii). Let $\tau: \supp f \rightarrow \supp f^*$ be a measure-preserving transformation satisfying (ii). Then we have
    \begin{equation}\label{eq:subdiff-1}
    |g(t)| = (g^* \circ \tau) (t) \in [\varphi'_{-}(|f(t)|)(w^{g^*} \circ \tau)(t), \varphi'_{+}(|f(t)|)(w^{g^*} \circ \tau)(t)] \,\,\, \text{a.e. on }\supp{f}. 
    \end{equation}
   Hence by letting $\tau(t) = s$, we have 
    \[
    g^*(s) \in [\varphi'_{-}(f^*(s))w^{g^*}(s), \varphi'_{+}(f^*(s))w^{g^*}(s)] \,\,\, \text{a.e. on} \supp{f^*},
    \]
    and so 
    \begin{equation}\label{eq:subdiff_one}
        \frac{g^*(s)}{w^{g^*}(s)} = \frac{(g^*)^0(s)}{w(s)} \in \partial\varphi(f^*(s)) \,\,\, \text{a.e. on } \supp{f^*}.
    \end{equation} 
    Furthermore, 
    \begin{eqnarray*}
    \int_I |gf| &\overset{\rm{(\ref{cond:gtaug})}}=&  \int_{\supp{f}} (g^*\circ\tau)(f^*\circ\tau)\\
    &=& \int_{\supp{f}} \frac{(g^*\circ \tau)(f^*\circ \tau)}{(w^{g^*}\circ \tau)}(w^{g^*}\circ \tau)\\
    &=& \int_{\supp{f^*}} \frac{g^*f^*}{w^{g^*}}w^{g^*} = \int_{I} \frac{g^*f^*}{w^{g^*}}w^{g^*} \\
    &\overset{(\ref{eq:subdiff_one})}=& \int_I \varphi_*\left(\frac{(g^*)^0}{w}\right)w + \int_I\varphi(f^*)w^{g^*}\\
    &\overset{(\rm{\ref{cond:modularequal}})}=& Q_{\varphi_*,w}(g) + \rho_{\varphi,w}(f).
    \end{eqnarray*}
    
    Now, by the fact that $\rho_{\varphi,w}(f) = 1$ and H\"older's inequality, we obtain
	\begin{eqnarray*}
	1 = \|h\|_{\mathcal{M}_{\varphi_*, w}}^0\|f\|_{\varphi,w} \geq \int_I hf = \frac{1}{\|g\|_{\mathcal{M}_{\varphi_*, w}}^0} \int_I |gf| &=& \frac{1}{\|g\|_{\mathcal{M}_{\varphi_*, w}}^0}(\rho_{\varphi,w}(f) + Q_{\varphi_*,w}(g))\\
	&=& \frac{1}{\|g\|_{\mathcal{M}_{\varphi_*, w}}^0}(1 + Q_{\varphi_*,w}(g))\\
	&\geq&  \frac{1}{\|g\|_{\mathcal{M}_{\varphi_*, w}}^0}\inf_{k > 0}\frac{1}{k}(1 + Q_{\varphi_*,w}(kg)) = 1.
	\end{eqnarray*}
	Therefore, $H(f) = \int_I hf = 1 = \|H\|$, and so the regular functional $H$ associated with an element $h \in \mathcal{M}_{\varphi_*,w}^0$ is an element in $\text{RGrad}\,(f)$.	
\end{proof}

Thus, we obtain a characterization of a regular support functional in $\Lambda_{\varphi,w}$. 

\begin{Corollary}\label{cor:charreglux}
     Let $\varphi$ be an Orlicz function and $w$ be a weight function. If $\rho_{\varphi,w}(f) = 1$, the following statements are equivalent:
    \begin{enumerate}[\rm(i)]
        \item A regular functional $H$ represented by $h \in \mathcal{M}_{\varphi_*,w}^0$ supports $f\in \Lambda_{\varphi, w}\setminus\{0\}$.
        \item A regular functional $H$ represented by $h \in \mathcal{M}_{\varphi_*, w}^0$ satisfies the following conditions:
         \begin{enumerate}
             \item There exists $g = \|g\|_{\mathcal{M}_{\varphi_*,w}}^0\cdot h \in \mathcal{M}_{\varphi_*,w}^0$ such that $\sign f = \sign g$ a.e. on $\supp{f}$ and $\supp{f} \subset \supp{g}$ a.e.
             \item There exists a measure-preserving transformation $\tau: \supp{f} \rightarrow \supp{f^*}$ satisfying $|g(t)| = (g^* \circ \tau)(t)$ a.e. on $\supp{f}$ and $|f(t)|  = (f^*\circ \tau)(t)$ a.e. on $\supp{f}$ such that $\frac{|g(t)|}{(w^{g^*}\circ\tau)(t)} \in \partial\varphi(|f(t)|)$ a.e. on $\supp{f}$.
             \item $\rho_{\varphi,w}(f) = \rho_{\varphi,w^{g^*}}(f)$.
         \end{enumerate}
   \end{enumerate}
\end{Corollary} 

\begin{proof}
    (i) $\implies$ (ii) is a direction consequence of Theorem \ref{th:suffsupp}, and (ii) $\implies$ (i) by Theorem \ref{th:necsupp}.
\end{proof}

To show how this characterization encompasses the analogous statement for Orlicz spaces $L_{\varphi}$, let us assume that the weight function $w = 1$ a.e. Then $\mathcal{M}_{\varphi_*,w}^0 = L_{\varphi_*}^0$. Let $g \in L_{\varphi_*}^0$ and recall that the inverse level function $w^{g^*}$ is given by
\[
w^{g^*}(t) = \begin{cases}
    1,\,\,\, t \not\in (a_i, b_i)\\
    \frac{b_i-a_i}{G(a_i, b_i)}\cdot g^*(t),\,\,\, t \in (a_i, b_i)
\end{cases}
\]
where $G(a_i, b_i) = \int_{a_i}^{b_i}g^*$ and $(a_i, b_i)$'s are maximal level intervals of $g^*$. However, since $\frac{G(a_i, x)}{x - a_i} \geq \frac{G(a_i, b_i)}{b_i - a_i}$ for every $x \in (a_i, b_i)$, so $g^* = (g^*)^0$ and $w^{g^*} = w = 1$ a.e. This makes the condition (ii)(b) redundant. Moreover, $w^{g^*} \circ \tau= \chi_{\supp{g}}$ a.e. on $\supp{g}$. Thus, we have the following characterization of regular support functionals at $f \in S_{L_{\varphi}}$. We refer to \cite{GH} for a similar characterization for the Orlicz space $L_{\varphi}(\Omega)$ where $\varphi$ is an $N$-function at infinity and $\Omega$ is a non-atomic, $\sigma$-finite measure space. Let us denote the modular for $L_{\varphi}$ by $\rho_{\varphi}(f) := \rho_{\varphi,1}(f)$.
 
\begin{Corollary}{\rm{(See}} \cite[Lemma 3]{GH}{\rm{)}} \label{cor:charregluxorlicz}
    Let $\varphi$ be an Orlicz function. If $\rho_{\varphi}(f) = 1$, the following statements are equivalent:
    \begin{enumerate}[\rm(i)]
        \item A regular functional $H$ represented by $h \in L_{\varphi_*}^0$ supports $f$.
        \item A regular functional $H$ represented by $h \in L_{\varphi_*}^0$ satisfies the following property: there exists $g = \|g\|_{\varphi_*,w}^0 \cdot h \in L_{\varphi_*}^0$ such that $\sign f = \sign g$ a.e. on $\supp{f}$, $\supp{f} \subset \supp{g}$ a.e., and $|g(t)| \in \partial\varphi(|f(t)|)$ a.e. on $\supp{f}$.
    \end{enumerate}
\end{Corollary} 

We also obtain a characterization of support functionals in Lorentz spaces $\Lambda_{p,w}$, $1 \leq p < \infty$, given by $\varphi(u) = |u|^p$ where $\frac{1}{p} + \frac{1}{q} = 1$. For $p = 1$, we set $q = \infty$. Then we have the Marcinkiewicz space $M_W$.

\begin{Corollary}\label{cor:charregluxlorentz}
    If $\|f\|_{p,w} = 1$, the following statements are equivalent:
    \begin{enumerate}[\rm(i)]
        \item A regular functional $H$ represented by $h \in \mathcal{M}_{q,w}$ supports $f$.
        \item A regular functional $H$ represented by $h \in \mathcal{M}_{q, w}$ satisfies the following conditions:
         \begin{enumerate}
             \item there exist $g = \|g\|_{\mathcal{M}_{q,w}}\cdot h$ such that $\sign f = \sign g$ a.e. on $\supp{f}$ and $\supp{f} \subset \supp{g}$ a.e.
             \item there exists a measure-preserving transformation $\tau: \supp{f} \rightarrow \supp{f^*}$ satisfying $|g(t)| = (g^* \circ \tau)(t)$ a.e. on $\supp{f}$ and $|f(t)|  = (f^*\circ \tau)(t)$ a.e. on $\supp{f}$  such that $\frac{|g(t)|}{
             (w^{g^*}\circ \tau)(t)} = p\cdot |f(t)|^{p-1}$ a.e. on $\supp{f}$. 
             \item $\int_I(f^*)^p w = \int_I(f^*)^p w^{g^*}$.
         \end{enumerate}
   \end{enumerate}
\end{Corollary}

\subsection{Orlicz-Lorentz spaces equipped with the Orlicz-Amemiya norm}

In this section, we characterize support functionals on Orlicz-Lorentz spaces  $\Lambda_{\varphi,w}^0$ equipped with the Orlicz-Amemiya norm. 
Using the modular $Q_{\varphi,w}$, we can define an interval such that the infimum value of the Orlicz norm on Orlicz-Lorentz spaces is attained. As a matter of fact, this interval was already defined in terms of the modular $\rho_{\varphi,w}$ \cite{FK, WC, WN}. However, we will describe this interval by using the modular $Q_{\varphi,w}$. Indeed, from the fact that $(fw)^0 = fw$ for every decreasing measurable function $f$ \cite[Theorem 3.6]{Hal} and that $\varphi_+'(kf^*)w$ is a decreasing function, we obtain 

\[
Q_{\varphi_*,w}(\varphi'_{+}(kf^*)w) = \int_I\varphi_*\left(\frac{(\varphi_+'(kf^*)w)^0}{w}\right)w = \int_I\varphi_*\left(\frac{\varphi_+'(kf^*)w}{w}\right)w  = \rho_{\varphi_*,w}(\varphi'_{+}(k|f|)).
\]

In view of this observation, we can also define the interval $K(f)$ that attains the Orlicz-Amemiya norm in \cite{FK, WC, WN} by using the modular $Q_{\varphi,w}$.

\begin{Definition}
    Let $\varphi$ be an Orlicz function and let $f \in \Lambda_{\varphi,w}^0$. Then the interval $K(f) = [k^{*}(f), k^{**}(f)]$ is given by
    \begin{align*}
        k^*(f) &= \inf\{k > 0 : Q_{\varphi_*,w}(\varphi'_{+}(kf^*)w) \geq 1 \}\\
        k^{**}(f) &= \sup\{ k >0 : Q_{\varphi_*,w}(\varphi'_{+}(kf^*)w) \leq 1\}.
    \end{align*}
    The constant $\theta(f)$ is defined by $\theta(f) = \inf\left\{ \lambda > 0 : \rho_{\varphi,w}\left(\frac{f}{\lambda}\right) < \infty\right\}$. 
\end{Definition}

Using the constant $\theta(f)$ for $f \in \Lambda_{\varphi,w}^0$, the norm of a singular functional $S$ on $\Lambda_{\varphi,w}^0$ \cite[Theorem 2.2]{KLT2} can be computed by

\begin{equation}\label{eq:normS}
\|S\| =  \sup\{S(f): \rho_{\varphi,w}(f) < \infty\} = \sup\left\{\frac{S(f)}{\theta(f)}: f \in \Lambda_{\varphi,w}^0\setminus(\Lambda_{\varphi,w}^0)_a\right\}.
\end{equation}

The next result is originally shown in \cite{KLT2} under the assumption that $\varphi$ is an $N$-function. However, a careful inspection of its proof shows that we can weaken the assumption to $\varphi$ being an $N$-function at infinity, equivalently, $\varphi_*$ being finite \cite[Lemma 3.4.(a)]{KLT4}. In this case, we always have $K(f) \neq \emptyset$ for every $f \in \Lambda_{\varphi,w}^0$ \cite[Remark 3.4]{FK}, which is important for our analysis. There are examples of Orlicz functions $\varphi$ where $K(f) = \emptyset$ for $f \in \Lambda_{\varphi,w}^0$. For an extreme example, if $\varphi(u) = u$, which is not an $N$-function at infinity, then $K(f) = \emptyset$ for every $f \in \Lambda_{\varphi,w}^0$ \cite[Example 3.2.(i)]{FK}.

\begin{Theorem}\cite{KLT2}\label{Orlicz}
	Let $\varphi$ be an $N$-function at infinity and $F$ be a bounded linear functional on $\Lambda^0_{\varphi,w}$. Then $F= H + S$, where $H(f) = \int_I fh$ for some
	$h\in \mathcal{M}_{\varphi_*,w}$,
	$\|H\|= \|h\|_{\mathcal{M}_{\varphi_*,w}}$, $S(f)=0$
	for all $f\in (\Lambda_{\varphi,w}^0)_a$, and   $\|F\| = \inf\{\lambda>0 : Q_{\varphi_*,w}(\frac{h}{\lambda}) + \frac{1}{\lambda}\|S\| \leq 1\}$.
\end{Theorem}

Now we proceed to characterize the support functionals on Orlicz-Lorentz spaces equipped with the Orlicz-Amemiya norm. The analogous statements of Theorem \ref{th:MOrlicz} for Orlicz-Lorentz spaces are well-known.

\begin{Theorem}\label{WC}
Let $\varphi$ be an Orlicz function and let $w$ be a weight function.
	\begin{enumerate}[\rm(i)]
		\item \cite[Lemma 3.3]{FK} If there exists $k>0$ such that $\rho_{\varphi_*,w} (\varphi_+'(kf)) = 1$, then $\|f\|_{\varphi,w}^0 = \int_0^{\gamma} f^*\varphi_+'(kf^*) = \frac{1}{k}(1 + \rho_{\varphi,w} (kf))$.
		\item \cite[Lemma 3.1]{FK} For any $f \in \Lambda_{\varphi,w}^0$, $\|f\|_{\varphi,w}^0 = \inf_{k>0} \frac{1}{k} (1 + \rho_{\varphi,w}(kf))$.
		\item\cite[Theorem 3.2]{FK} $k \in K(f)$ if and only if $\|f\|_{\varphi,w}^0 = \frac{1}{k}(1 + \rho_{\varphi,w}(kf))$.
	\end{enumerate}
\end{Theorem}

The following result was proved in \cite{KT} under the assumption that $\varphi$ is an $N$-function. However, we obtain an analogous statement under the weaker assumption that $\varphi$ is an $N$-function at infinity because the proof only depends on $k \in K(f)$.

\begin{Theorem}\label{th:suppfunc}\cite[Theorem 7.8]{KT}
 Let $\varphi$ be an $N$-function at infinity. Let $F = H + S$ be a bounded linear functional on $\Lambda_{\varphi,w}^0$, where $H(f) = \int_I fh$ for some $h \in \mathcal{M}_{\varphi_*,w}$ and $S(f) = 0$ at $f \in (\Lambda_{\varphi,w}^0)_a$. Then $F$ is norm-attaining at $f \in S_{\Lambda_{\varphi,w}^0}$ if and only if for $k \in K(f)$, 
	\begin{enumerate}[\rm(i)]
		\item $Q_{\varphi_*,w}(\frac{h}{\|F\|}) + \frac{\|S\|}{\|F\|} = 1$,
		\item $\|S\| = S(kf)$, and
		\item $\int_I \frac{khf}{\|F\|}= \int_I \frac{kh^*f^*}{\|F\|} = \int_I \frac{k(h^*)^0f^*}{\|F\|} = \rho_{\varphi,w}(kf) + Q_{\varphi_*,w}(\frac{h}{\|F\|}).$
	\end{enumerate} 
	\noindent are satisfied.
\end{Theorem}

\begin{Remark}\label{rm:counter_two}
    Similarly, $\int_I h^*f^* = \int_I (h^*)^0f^*$ does not imply that $h^* = (h^*)^0$. Indeed, consider $\varphi_*(v) = v^2$ and $w = \frac{1}{\sqrt{1+t}}$. Then $\varphi(u) = (\varphi_*)_* = \frac{u^2}{4}$. Take $c  > 0$ such that $c^2 = (2\sqrt{2} - 2) = \int_0^1w = W(1)$. Define $h = h^*: = c \chi_{[0,1]}$. Since $\frac{t}{W(t)}= \frac{t}{2\sqrt{1 + t} - 2}$ is increasing on $[0,1]$, we have $\frac{(h^*)^0}{w} = \frac{H(1)}{W(1)} = \frac{1}{c}\chi_{[0,1]}$. This shows that
    \[
    Q_{\varphi_*,w}(h) = \int_0^1\varphi_*\left(\frac{1}{c}\right)w = \frac{1}{c^2}\cdot c^2 = 1.
    \]
    Hence, $\|h\|_{\mathcal{M}_{\varphi_*,w}}=1$. Now, define $f = \frac{1}{c}\chi_{[0,1]}$. Then for $k>0$ we have 
    \[
    \rho_{\varphi,w}(kf) = \int_0^1\varphi\left(\frac{k}{c}\right)w = \frac{k^2}{4c^2}\cdot W(1) = \frac{k^2}{4}
    \]
    and so
    \[
    \|f\|_{\varphi,w}^0 = \inf_{k>0}\frac{1}{k}\left(1 + \frac{k^2}{4}\right) = \inf_{k>0}\frac{4+k^3}{4k} = 1
    \]
    when $k = 2$. Therefore, we have
    \[
    \int_I2h^*f^* = \int_I2(h^*)^0f^* = 2 = \rho_{\varphi,w}(2f) + Q_{\varphi_*,w}(h)
    \]
    but $h^* \neq (h^*)^0$. This invalidates the proof of \cite[Theorem 3.5]{WL}. On the other hand, if $f$ is a smooth point, then $h^* = (h^*)^0$ in view of Proposition \ref{prop:smoothsupport}.(ii).
\end{Remark}

Now, we provide necessary conditions for a regular support functional on $\Lambda_{\varphi,w}^0$.

\begin{Theorem}\label{th:regissupp}
    Let $\varphi$ be an $N$-function at infinity. If a regular functional $H$ represented by $h \in \mathcal{M}_{\varphi_*,w}$ is a support functional at $f\in S_{\Lambda_{\varphi,w}^0}$, then the following conditions hold:
	\begin{enumerate}[\rm(i)]
        \item $\supp{f} \subset \supp{h}$ a.e. and $\sign f = \sign h$ a.e. on $\supp{f}$.
		\item $Q_{\varphi_*,w}(h) = 1$.
		\item There exists a measure-preserving transformation $\tau: \supp {f} \rightarrow \supp {f^*}$ satisfying $|f(t)| = (f^* \circ \tau)(t)$ a.e. on $\supp f$ and $|h(t)| = (h^* \circ \tau)(t)$ a.e. on $\supp f$ such that $\frac{|h(t)|}{(w^{h^*}\circ \tau)(t)} \in \partial\varphi(k|f(t)|)$ a.e. on $\supp{f}$ for $k \in K(f)$.
        \item $\rho_{\varphi,w}(kf) = \rho_{\varphi,w^{h^*}}(kf)$ for $k \in K(f)$.
	\end{enumerate}
\end{Theorem}

\begin{proof}
    Suppose that $H$ supports $f \in S_{\Lambda_{\varphi,w}^0}$. Then by Theorem \ref{th:necsuppBFS}, we have $\sign f = \sign h$ a.e. Moreover, by the condition (iii) in Theorem \ref{th:suppfunc}, for $k \in K(f)$ we have
    \begin{equation}\label{eq:integralmodularequaltwo}
    \int_I khf = \int_I k(h^*)^0f^* = \int_I \varphi_*\left(\frac{(h^*)^0}{w}\right)w + \int_I \varphi(kf^*)w.    
    \end{equation}
    Moreover, $(h^*)^0(s)f^*(s) \leq \varphi_*\left(\frac{(h^*)^0(s)}{w(s)}\right)w(s)+ \varphi(kf^*(s))w(s)$ a.e. by Young's inequality. Hence, the equation (\ref{eq:integralmodularequaltwo}) shows that 
    \begin{equation}\label{eq:subdifftwo}
        \frac{(h^*)^0(s)}{w(s)} \in \partial\varphi(kf^*(s))\,\,\,a.e.
    \end{equation}
    Notice that we also have $\supp f \subset \supp h$. Now in view of Theorem \ref{th:necsuppBFS}.(v), let $\tau: \supp{f}  \rightarrow \supp f^*$ such that $|f| = f^* \circ \tau$ a.e. on $\supp f$ and $|h| = h^* \circ \tau$ a.e. on $\supp f$. Since $w^{h^*} \prec w$, we see from the Young's inequality that

    \begin{eqnarray*}
        \int_Ik|hf| \overset{(\ref{eq:integralmodularequaltwo})}= \int_I k(h^*)^0f^* &\overset{(\ref{eq:subdifftwo})}=&  \int_I \varphi(kf^*)w + \int_I \varphi_*\left(\frac{(h^*)^0}{w}\right)w\\
        &=&\int_I \varphi(kf^*)w + \int_{\supp{h^*}} \varphi_*\left(\frac{h^*}{w^{h^*}}\right)w^{h^*}\\
                &\geq& \int_I \varphi(kf^*)w^{h^*} + \int_{\supp{f}} \varphi_*\left(\frac{h^* \circ \tau}{w^{h^*} \circ \tau}\right)(w^{h^*} \circ\tau)\\
        &=& \int_{\supp{f}}\varphi(k|f|)(w^{h^*} \circ\tau) + \int_{\supp{f}} \varphi_*\left(\frac{|h|}{w^{h^*} \circ \tau}\right)(w^{h^*}\circ\tau)\\
        &\geq& \int_I k|hf|.
    \end{eqnarray*}
    Hence, since $k \in K(f)$ and $Q_{\varphi_*,w}(h) \leq \|h\|_{\mathcal{M}_{\varphi_*,w}}=  1$, we get
    \[
    1 = \|H\| = \int_I |hf|  = \frac{1}{k}(\rho_{\varphi,w}(kf) + Q_{\varphi_*,w}(h)) \leq \frac{1}{k}(\rho_{\varphi,w}(kf) + 1) = \|f\|_{\varphi,w}^0 = 1,
    \]
    and so $Q_{\varphi_*,w}(h) = 1$. Moreover, we also obtain (iv) and $\int_I k|hf| = \int_I \varphi(k|f|)(w^{h^*} \circ\tau) + \int_I \varphi_*\left(\frac{|h|}{w^{h^*} \circ \tau}\right)(w^{h^*} \circ\tau)$. Once again, by Young's inequality, we see that
     \[
     k|h(t)f(t)| \leq  \varphi(k|f(t)|)(w^{h^*} \circ\tau)(t) + \varphi_*\left(\frac{|h(t)|}{(w^{h^*} \circ \tau)(t)}\right)(w^{h^*} \circ\tau)(t)\,\,\, \text{a.e.}.
     \]
    Hence,
    $k|h(t)f(t)|= \varphi(k|f(t)|)(w^{h^*} \circ\tau)(t) + \varphi_*\left(\frac{|h(t)|}{(w^{h^*} \circ \tau)(t)}\right)(w^{h^*} \circ\tau)(t)$ on $\supp{h}$ a.e., and so we have condition (iii).
\end{proof}

Now we show the converse statement of the previous theorem. 
\begin{Theorem}\label{th:regissuppconv}
Let $\varphi$ be an $N$-function at infinity, $f \in S_{\Lambda_{\varphi,w}^0}$, and $H$ be a a regular functional represented by $h \in \mathcal{M}_{\varphi_*,w}$ satisfying the following properties:
\begin{enumerate}[\rm(i)]
        \item $\supp{f} \subset \supp{h}$ a.e. and $\sign h = \sign f$ a.e. on $\supp{f}$.
		\item $Q_{\varphi_*,w}(h) = 1$.
		\item there exists a measure-preserving transformation $\tau: \supp {f} \rightarrow \supp {f^*}$ satisfying $|f(t)| = (f^* \circ \tau)(t)$ a.e. on $\supp f$ and $|h(t)| = (h^* \circ \tau)(t)$ a.e. on $\supp f$ such that $\frac{|h(t)|}{(w^{h^*}\circ \tau)(t)} \in \partial\varphi(k|f(t)|)$ a.e. on $\supp{f}$ for $k \in K(f)$.
        \item $\rho_{\varphi,w}(kf) = \rho_{\varphi,w^{h^*}}(kf)$ for $k \in K(f)$.
	\end{enumerate}
    Then the regular functional $H$ supports $f$.
\end{Theorem}

\begin{proof}
     Let $H$ be a regular functional represented by $h \in \mathcal{M}_{\varphi_*,w}$ and suppose that conditions (i), (ii), (iii), and (iv) hold. Without loss of generality, assume that $\|H\| = \|h\|_{\mathcal{M}_{\varphi_*,w}} = 1$. Let $\tau: \supp f \rightarrow \supp f^*$ such that $|f(t)| = (f^* \circ \tau)(t)$ a.e. on $\supp f$ and $|h(t)| = (h^* \circ \tau)(t)$ a.e. on $\supp f$. Then for $k \in K(f)$, we can see that
    \[
    |h(t)| = h^* \circ \tau (t) \in [\varphi'_{-}(k|f(t)|)(w^{h^*}\circ \tau)(t), \varphi'_{+}(k|f(t)|)(w^{h^*}\circ \tau)(t)] \,\,\, \text{a.e. on } \supp{f}. 
    \]
    Hence, by letting $\tau(t) = s$ for all $s \in \supp h$, we obtain
    \[
    h^*(s) \in [\varphi'_{-}(kf^*(s))w^{h^*}(s), \varphi'_{+}(kf^*(s))w^{h^*}(s)] \,\,\, \text{a.e. on } \supp f^*. 
    \]
    Since $\supp{f} \subset \supp{h}$ a.e. and $\sign h = \sign f$ a.e., 
    \begin{eqnarray*}
    \int_I khf  = \int_I k|hf| &=& \int_{\supp f} (h^*\circ\tau)(kf^*\circ\tau) \\
    &=& \int_{\supp{f}} \frac{(h^*\circ \tau)(kf^*\circ \tau)}{(w^{h^*}\circ \tau)}(w^{h^*}\circ \tau)\\
    &=& \int_{\supp{f^*}} \frac{kh^*f^*}{w^{h^*}}w^{h^*} = \int_{I} \frac{kh^*f^*}{w^{h^*}}w^{h^*}\\
    &=& \int_I \varphi_*\left(\frac{(h^*)^0}{w}\right)w + \int_I\varphi(kf^*)w^{h^*}\\
    &=& Q_{\varphi_*,w}(h) + \rho_{\varphi,w}(kf)
    \end{eqnarray*}
 
    From the fact that $k \in K(f)$ and $Q_{\varphi_*,w}(h) = 1$, we have
    \[
	1 = \|f\|_{\varphi,w}^0 = \frac{1}{k}(1 + \rho_{\varphi,w}(kf)) = \frac{1}{k}(\rho_{\varphi,w}(kf) + Q_{\varphi_*, w}(h)) = \frac{1}{k}\int_I kfh = \int_I fh \leq \|h\|_{\mathcal{M}_{\varphi_*,w}} = 1
 	\]
 	and so  $\|h\|_{\mathcal{M}_{\varphi_*,w}} = \|H\|=H(f) = \int_I hf = 1$. Therefore, the regular functional $H$ is a support functional at $f \in S_{\Lambda_{\varphi,w}}$.
\end{proof}

\begin{Corollary}\label{cor:charregOrlicz}
     Let $\varphi$ be an $N$-function at infinity. For $f \in S_{\Lambda_{\varphi,w}^0}$, the following statements are equivalent:
    \begin{enumerate}[\rm(i)]
        \item A regular functional $H$ represented by $h \in \mathcal{M}_{\varphi_*,w}$ supports $f$.
       	\item A regular functional $H$ represented by $h \in \mathcal{M}_{\varphi_*,w}$ satisfies the following conditions:
	    \begin{enumerate}
        \item $\supp{f} \subset \supp{h}$ a.e. and $\sign h = \sign f$ a.e. on $\supp{f}$.
		\item $Q_{\varphi_*,w}(h) = 1$.
		\item there exists a measure-preserving transformation $\tau: \supp {f} \rightarrow \supp {f^*}$ satisfying $|f(t)| = (f^* \circ \tau)(t)$ a.e. on $\supp f$ and $|h(t)| = (h^* \circ \tau)(t)$ a.e. on $\supp f$ such that $\frac{|h(t)|}{(w^{h^*}\circ \tau)(t)} \in \partial\varphi(k|f(t)|)$ a.e. on $\supp{f}$ for $k \in K(f)$.
        \item $\rho_{\varphi,w}(kf) = \rho_{\varphi,w^{h^*}}(kf)$.
	\end{enumerate}
    \end{enumerate}
\end{Corollary} 

\begin{proof}
    (i) $\implies$ (ii) is an immediate consequence of Theorem \ref{th:regissupp}. (ii) $\implies$ (i) is from Theorem \ref{th:regissuppconv}.  
\end{proof}

By using the same argument in the previous section, we can also deduce the characterization of support functionals on Orlicz spaces equipped with the Orlicz norm. This result was known in \cite{CHK} under an additional assumption on $\varphi$.

\begin{Corollary}\label{cor:regsuppcharOrlicz}
     Let $\varphi$ be an $N$-function at infinity and let $f \in S_{L_{\varphi}^0}$. The following statements are equivalent:
    \begin{enumerate}[\rm(i)]
        \item A regular functional $H$ represented by $h \in L_{\varphi_*}$ supports $f$.
        \item A regular functional $H$ represented by $h \in L_{\varphi_*}$ satisfies the following conditions: 
        \begin{enumerate}
            \item $\supp{f} \subset \supp{h}$ a.e. and $\sign h = \sign f$ a.e. on $\supp{f}$.
            \item $\rho_{\varphi_*}(h) = 1$.
            \item $|h(t)| \in \partial\varphi(k|f(t)|)$ a.e. on $\supp{f}$ for $k \in K(f)$.
        \end{enumerate}
    \end{enumerate}
\end{Corollary}

Before characterizing the points on $S_{\Lambda_{\varphi,w}^0}$ with only regular support functionals, we have the following useful lemma.

\begin{Lemma}\label{lem:koutfromtheta}
	Let $\varphi$ be an $N$-function at infinity, $f \in \Lambda_{\varphi,w}^0$ and $k \in K(f)$. Then $\theta(kf) = k\theta(f)$. 
\end{Lemma} 

\begin{proof}
	By the definition of $\theta(f)$, we know that $\rho_{\varphi,w}\left(\frac{f}{\theta(f) + \epsilon}\right) < \infty$ for every $\epsilon > 0$. Then we see that $\rho_{\varphi,w}\left(\frac{kf}{k\theta(f) + k\epsilon}\right) < \infty$, and so $\theta(kf) \leq k\theta(f) + k\epsilon$. Since $\epsilon > 0$ is arbitrarily chosen, we have $\theta(kf) \leq k\theta(f)$. Conversely, for every $\epsilon > 0$ we know that $\rho_{\varphi,w}\left(\frac{kf}{\theta(kf) + \epsilon}\right) < \infty$. Then we have 
	\[
	\rho_{\varphi,w}\left(\frac{kf}{\theta(kf) + \epsilon}\right) = \rho_{\varphi,w}\left(\frac{f}{\frac{1}{k}\theta(kf) + \frac{\epsilon}{k}}\right) < \infty. 
	\] 
	This shows that $\theta(f) \leq \frac{1}{k}\theta(kf) + \frac{\epsilon}{k}$. Since $\epsilon >0$ is also chosen arbitrarily, we have $k\theta(f) = \theta(kf)$.
\end{proof}

\begin{Corollary}\label{cor:onlyregular}
	Let $\varphi$ be an $N$-function at infinity. $f \in S_{\Lambda_{\varphi,w}^0}$. Then $\text{Grad}\,(f) = \text{RGrad}\, (f)$ if and only if one of the following conditions holds:
	\begin{enumerate}[\rm(i)]
		\item $\theta(k f) < 1$ for $k \in K(f)$.
		\item $Q_{\varphi_*,w}(\varphi'_{-}(kf^*)w) = \rho_{\varphi_*,w}(\varphi'_{-}(k|f|)) = 1$ for $k \in K(f)$.
	\end{enumerate}
\end{Corollary}

\begin{proof}
    Let $F = H + S  \in S_{(\Lambda_{\varphi,w}^0)^*}$ where $H \in (\Lambda_{\varphi,w}^0)^*$ is represented by $h \in \mathcal{M}_{\varphi_*, w}$ and $S \in (\Lambda_{\varphi,w}^0)^*$ where $S(f) = 0$ for every $f \in (\Lambda_{\varphi,w}^0)_a$. Let $k \in K(f)$. 
    Then $S(kf) \leq \|S\|$ in view of Lemma \ref{lem:koutfromtheta}. First we claim that $\text{Grad}(f) = \text{Rgrad}(f)$ if and only if one of the following situations happens: 
    \begin{enumerate}[\rm(I)]
     \item $S(kf) < \|S\|$ when $S \neq 0$ 
     \item $Q_{\varphi_*,w}(h) = 1$ and $\int_I \frac{khf}{\|F\|}= \int_I \frac{kh^*f^*}{\|F\|} = \int_I \frac{k(h^*)^0f^*}{\|F\|} = \rho_{\varphi,w}(kf) + Q_{\varphi_*,w}(\frac{h}{\|F\|})$.
     \end{enumerate}
     Indeed, if $\text{Grad}(f) = \text{Rgrad}(f)$, then we immediately obtain (I) or (II) in view of Theorem \ref{th:suppfunc}. To show the converse, first suppose that (I) holds for $S \neq 0$. We see that any bounded linear functional of the form $F = H+S \in S_{(\Lambda_{\varphi,w}^0)^*}$ cannot be a support functional at $f$ in view of Theorem \ref{th:suppfunc}. Hence, $S=0$ and so $F$ must be regular. Now, let us assume that (II) holds and $F \in \text{Grad}\,(f)$. Once again by Theorem \ref{th:suppfunc}, we have $S = 0$ and so $F \in \text{RGrad}\,(f)$.

    Next, we claim that (I) and (II) are equivalent to conditions (i) and (ii), respectively. First, let us assume (i). Then by Lemma \ref{lem:koutfromtheta}, $\theta(kf)=k\theta(f)< 1$. Hence by (\ref{eq:normS}), we obtain $S(kf)\leq \|S\|\cdot \theta(kf) < \|S\|$. Conversely, let us assume (I). By the definition of $\theta(f)$ and Theorem \ref{WC}.(iii), $\theta(kf) \leq 1$ for every $k \in K(f)$. From (\ref{eq:normS}), we obtain
	\[
	\|S\| \geq \frac{S(kf)}{\theta(kf)} \geq S(kf).
	\]
	Now we show that $\theta(kf)$ cannot be equal to 1. Assume to the contrary that $\theta(kf) = 1$. Then by the Hahn-Banach theorem, there exists a singular functional $S \in (\Lambda_{\varphi, w}^0)^*_s$ such that $S(kf) = \theta(kf) = 1 = \|S\|$. Therefore, we must have $k\theta(f) = \theta(kf) < 1$. 
	
    We can verify the equivalence between (II) and (ii) by using Theorem \ref{th:regissupp}. 
\end{proof} 

\section{Smooth points in Orlicz-Lorentz spaces}\label{section:smooth}
In this section, we characterize smooth points and smoothness in Orlicz-Lorentz spaces. 

\subsection{Orlicz-Lorentz spaces equipped with the Luxemburg norm}

Before presenting the main result, we start with a lemma that will be useful later. This phenomenon always happens when an Orlicz function $\varphi$ does not satisfy the appropriate $\Delta_2$-condition \cite{K}.

\begin{Lemma}\label{th:disjoint}
	Let $f \in S_{\Lambda_{\varphi,w}}$ and $\rho_{\varphi, w}(kf) = \infty$ for all $k > 1$. Then there exist two disjoint Lebesgue measurable sets $A, B \in \Sigma$ such that $\|f\chi_A\|_{\varphi,w} = \|f\chi_B\|_{\varphi,w} = 1$. 
\end{Lemma}

\begin{proof}
	First we define the following measurable subsets:
	\begin{align*}
		A_n &= \{n < |f| \leq n+1\},\\
		B_m &= \left\{\frac{1}{m+1} < |f| \leq \frac{1}{m}\right\}.
	\end{align*}
	For all $n,m = 1, 2, \dots$ the sets $A_n$ and $B_m$ are pairwise disjoint and $(\cup_{n=1}^{\infty}A_n) \cup (\cup_{m=1}^{\infty}B_m) = \supp{f}$. Since $f$ and $f^*$ are equimeasurable, there exist sequences of real numbers $\{t_{n-1}\}_{n=1}^{\infty}\downarrow 0$ and $\{s_{m-1}\}_{m=1}^{\infty}\uparrow\infty$ with $t_0 = s_0$ such that both sets $A_n$ and $B_m$ correspond to $[t_n, t_{n-1}) = \{n < f^* \leq n+1\} $ and $[s_{m-1}, s_m) = \left\{\frac{1}{m+1} < f^* \leq \frac{1}{m}\right\}$, respectively. 
	
	Then for each interval $[t_{n}, t_{n-1})$ and $[s_{m-1}, s_{m})$, we can find $t_n'$ and $s_m'$ such that 
	\begin{align*}
		W(t_{n}, t_n') &= W(t_n', t_{n-1}) = \frac{1}{2}W(t_{n}, t_{n-1}),\\
		W(s_{m-1}, s_m') &= W(s_m',  s_m) = \frac{1}{2}W(s_{m-1}, s_m). 
	\end{align*}
    Notice that the intervals $[t_n, t_n')$ and $[t_n', t_{n-1})$ correspond to measurable subsets $C_n:= \{f^*(t_n') < |f| \leq n+1\}$ and $D_n:= \{n < |f| \leq f^*(t_n')\}$, respectively. Similarly, the intervals $[s_{m-1}, s_m')$ and $[s_m', s_{m})$ correspond to measurable subsets $E_n:= \{f^*(s_m') < |f| \leq \frac{1}{m}\}$ and $F_m:= \{\frac{1}{m+1} <  |f| \leq f^*(s_m')\}$, respectively. From our construction, we see that $C_n, D_n \subset A_n$ and $E_m, F_m \subset B_m$ for every $n,m \in \mathbb{N}$. 
    
    Now, let 
	\begin{align*}
		A  &= \left(\cup_{n=1}^{\infty} C_n\right)\cup\left(\cup_{m = 1}^{\infty} F_m\right),\\
		B  &= \left(\cup_{n=1}^{\infty} D_n\right)\cup\left(\cup_{m = 1}^{\infty} E_m\right).
	\end{align*}
	Clearly, the sets $A$ and $B$ are disjoint and $A\cup B = \supp{f}$. Then by the monotonicity of the modular $\rho_{\varphi,w}$, we have $\rho_{\varphi,w}(f \chi_A) \leq \rho_{\varphi,w}(f) \leq 1$ and	$\rho_{\varphi,w}(f\chi_B) \leq \rho_{\varphi,w}(f) \leq 1$. We claim that for every $\lambda \in (0,1)$, $\rho_{\varphi,w}(\frac{f\chi_A}{\lambda}) = \rho_{\varphi,w}(\frac{f\chi_B}{\lambda}) = \infty$. Indeed, for $\lambda \in (0, 1)$ choose $n_0 \in \mathbb{N}$ such that $\lambda < \frac{n_0}{n_0+1}$. For $n, m \in \mathbb{N} \cup\{0\}$, denote 
    
   \[
   t_n'' = \sum_{k=n}^{\infty} (t_{k}' - t_k),\,\,\, t'' = \sum_{k=1}^{\infty} (t_{k}' - t_k),\,\,\, s_m'' = \sum_{l=1}^{m} (s_{l} - s_l')\,\,\,\text{where}\,\,\, s_0''=0, \,\,\, \text{and}\,\,\,\,
    s'' = \sum_{l=1}^{\infty} (s_{l} - s_l')
    \]
    Then we have
    \[
    (f\chi_A)^*(t) = \sum_{n=1}^{\infty} f^*(t - t_{n+1}'' + t_n) \chi_{[t_{n+1}'', t_n'')}(t) + \sum_{m=1}^{\infty}f^*(t + s_m'-  t'' - s_{m-1}'' )\chi_{[t'' + s_{m-1}'', t'' + s_m'')}(t).
    \]
    Since $t_{n+1}''< t_n$ and $t''+s_{m-1}'' < s_m'$, we obtain
    \small
    \begin{align*}
\rho_{\varphi,w}\left(\frac{f\chi_A}{\lambda}\right) &= \sum_{n=1}^{\infty} \int_{t_{n+1}''}^{t_n''} \varphi\left(\frac{f^*(t - t_{n+1}'' + t_n)}{\lambda}\right)w(t)dt + \sum_{m=1}^{\infty} \int_{t'' + s_{m-1}''}^{t'' + s_{m}''} \varphi\left(\frac{f^*(t + s_m'-  t'' - s_{m-1}'' )}{\lambda}\right)w(t)dt\\
&= \sum_{n=1}^{\infty} \int_{t_{n}}^{t_n'} \varphi\left(\frac{f^*(s)}{\lambda}\right)w(s+t_{n+1}'' - t_n)ds + \sum_{m=1}^{\infty} \int_{s_{m}'}^{s_{m}} \varphi\left(\frac{f^*(s)}{\lambda}\right)w(s-s_m' + t'' + s_{m-1}'')ds\\
&= \sum_{n=1}^{\infty}\int_{t_n}^{t_n'}\varphi\left(\frac{f^*(s)}{\lambda}\right)w(s)ds +  \sum_{m=1}^{\infty}\int_{s_m'}^{s_m}\varphi\left(\frac{f^*(s)}{\lambda}\right)w(s)ds\\
&\geq \sum_{n=n_0}^{\infty}\int_{t_n}^{t_n'}\varphi\left(\frac{f^*(s)}{\lambda}\right)w(s)ds +  \sum_{m=n_0}^{\infty}\int_{s_m'}^{s_m}\varphi\left(\frac{f^*(s)}{\lambda}\right)w(s)ds\\
&\geq \sum_{n=n_0}^{\infty} \int_{t_n}^{t_{n}'}\varphi\left(\frac{n(n+1)}{\lambda(n+1)}\right)w(s)ds + \sum_{m=n_0}^{\infty} \int_{s_m'}^{s_{m}}\varphi\left(\frac{m}{\lambda(m+1)m}\right)w(s)ds\\
&\geq \frac{1}{2}\sum_{n=n_0}^{\infty} \int_{t_{n}}^{t_{n-1}}\varphi\left(\frac{n(n+1)}{\lambda(n+1)}\right)w(s)ds + \frac{1}{2}\sum_{m=n_0}^{\infty} \int_{s_{m-1}}^{s_{m}}\varphi\left(\frac{m}{\lambda(m+1)m}\right)w(s)ds.
\end{align*}
\normalsize
Moreover, from the fact that $\frac{n}{n+1} \uparrow 1$ as $n \rightarrow \infty$, we get
\begin{multline*}
	 \frac{1}{2}\sum_{n=n_0}^{\infty} \int_{t_{n}}^{t_{n-1}}\varphi\left(\frac{n(n+1)}{\lambda(n+1)}\right)w(s)ds + \frac{1}{2}\sum_{m=n_0}^{\infty} \int_{s_{m-1}}^{s_{m}}\varphi\left(\frac{m}{\lambda(m+1)m}\right)w(s)ds \\
     \geq\frac{1}{2}\sum_{n=n_0}^{\infty} \int_{t_{n}}^{t_{n-1}}\varphi\left(\frac{n}{\lambda(n+1)}f^*(s)\right)w(s)ds + \frac{1}{2}\sum_{m=n_0}^{\infty} \int_{s_{m-1}}^{s_{m}}\varphi\left(\frac{m}{\lambda(m+1)}f^*(s)\right)w(s)ds \\
     \geq \frac{1}{2}\sum_{n=n_0}^{\infty} \int_{t_{n}}^{t_{n-1}}\varphi\left(\frac{n_0}{\lambda(n_0+1)}f^*(s)\right)w(s)ds + \frac{1}{2}\sum_{m=n_0}^{\infty} \int_{s_{m-1}}^{s_{m}}\varphi\left(\frac{n_0}{\lambda(n_0+1)}f^*(s)\right)w(s)ds \\
     \geq \rho_{\varphi,w}\left(\frac{n_0}{(n_0 + 1)\lambda}\cdot f\right) - \frac{1}{2}\sum_{n=1}^{n_0-1} \int_{t_{n}}^{t_{n-1}} \varphi\left(\frac{n_0}{(n_0+1)\lambda}\cdot f^*(s)\right)w(s)ds \\- \frac{1}{2}\sum_{m=1}^{n_0-1} \int_{s_{m-1}}^{s_m} \varphi\left(\frac{n_0}{(n_0+1)\lambda}\cdot f^*(s)\right)w(s)ds
\end{multline*}
Since the function $f^*$ is bounded on the finite intervals $[t_{n}, t_{n-1})$ and $[s_{m-1}, s_m)$, the last two terms on the right-hand side of the inequality are finite. However, $\rho_{\varphi,w}\left(\frac{n_0}{(n_0 + 1)\lambda}\cdot f\right) = \infty$ by our choice of $n_0$. Thus, $\rho_{\varphi, w}(\frac{f\chi_A}{\lambda}) = \infty$ for every $\lambda \in (0, 1)$ and so $\|f\chi_A\|_{\varphi,w} = 1$. By the same argument, we can also show that $\|f\chi_B\|_{\varphi,w} = 1$. 
\end{proof}

Now, we show that the lack of smoothness in an Orlicz function is an obstruction for smooth points in Orlicz-Lorentz spaces. 
\begin{Lemma}\label{lem:additionalsupp}
Let $\varphi$ be an Orlicz function, $w$ be a weight function, and $f \in S_{\Lambda_{\varphi,w}}$ be a smooth point where $h\in\mathcal{M}_{\varphi_*,w}^0$ represents a regular support functional at $f$. Then $\varphi$ is smooth at $|f(t)|$ a.e.
\end{Lemma}
 
\begin{proof}
Let $f \in S_{\Lambda_{\varphi,w}}$ be a smooth point and $H$ be a regular support functional at $f$ represented by $h \in \mathcal{M}_{\varphi_*,w}^0$ satisfying condition (ii).(a)-(c) in Corollary \ref{cor:charreglux}. Then by Proposition \ref{prop:smoothsupport}, we see that $\frac{g^*}{\|g\|_{\mathcal{M}_{\varphi_*,w}}}= h^* = (h^*)^0 = \frac{(g^*)^0}{\|g\|_{\mathcal{M}_{\varphi_*,w}}}$ and $\supp{f} = \supp{h}$. This shows that $\varphi$ must be smooth at $|f(t)|= 0$ for almost all $t \notin \supp{f}$, otherwise, $\supp{f} \subsetneq \supp{h}$, which is a contradiction by Proposition \ref{prop:smoothsupport}.(i). Moreover, $w^{g^*} = w$ a.e. and so $\frac{g^*}{w}$ is a decreasing function. 

Now, suppose that $\varphi$ is not smooth at $|f(t)|$ a.e. Denote $A := \{t \in \supp{f}: \varphi'_-(|f(t)|) < \varphi'_+(|f(t)|)\}$. Then for almost all $t \in A$ we have
\small
\[
  \frac{(g^* \circ \tau)(t)}{(w\circ\tau)(t)}= \frac{|g(t)|}{(w\circ\tau)(t)} = \frac{|g(t)|}{(w^{g^*}\circ\tau)(t)} \in [\varphi_-'(|f(t)|), \varphi_+'(|f(t)|)] = [\varphi_-'((f^*\circ \tau)(t)), \varphi_+'((f^*\circ \tau)(t))]
\]
\normalsize
and so 
\[
\frac{g^*(s)}{w(s)} \in [\varphi_-'(f^*(s)), \varphi_+'(f^*(s))].
\]
for all $s \in B:= \tau(A) =\{s \in \supp{f^*}: \varphi_-'(f^*(s)) < \varphi_+'(f^*(s))\}$. Since $\varphi$ is convex, there are at most countably many subdifferentials $\partial\varphi(u)$, $u \in \mathbb{R}$ that are intervals of positive length \cite[Theorem 18]{RoyFitz}. Enumerate every $u>0$ such $\varphi_-'(u) < \varphi_+'(u)$ by $u_n$ where $n \in J \subset \mathbb{N}$. Then we see that $B = \cup_{n \in {\mathbb{N}}}\{f^* = u_n\}$. 

Now we show that if $m\{f^* = u_n\} > 0$ for some $n \in \mathbb{N}$, then there exists a regular functional different from $H$ that supports $f$.
Denote the interval $(a, b): = \{f^* = u_n\}\setminus \{a_n\}$, $K_1= \varphi_-'(f^*(s)) = \varphi_-'(u_n)$, and $K_2= \varphi_+'(f^*(s)) = \varphi_+'(u_n)$ for $s \in (a,b)$. Then $\frac{g^*(s)}{w(s)} \in \partial\varphi(f^*(s))= [K_1,K_2]$ for every $s \in (a,b)$. Let $\tilde{a}: = \inf\{s \leq a: \varphi'(f^*(s)) = K_2w(s)\}$ and $\tilde{b}: = \sup\{s \geq b: \varphi'(f^*(s)) = K_1w(s)\}$. So we have $(a,b) \subset (\tilde{a}, \tilde{b})$. Define 
\[
 g_1^* = g_1: = \begin{cases}
     g^*, & s \in \supp{f^*} \setminus (a,b)\\
     K_2w, & s \in (a,c),\\
     K_1w, & s \in (c,b)
 \end{cases}
 \]
 where $c \in (a,b)$ can be chosen so that $g_1 \neq g^*$ a.e. Using the measure-preserving transformation $\tau:\supp{f} \rightarrow\supp {f^*}$, define our target function 
 \[
 \tilde{g}:= \begin{cases}
     \sign{f}(t) \cdot (g_1 \circ \tau)(t),& t \in \supp{f}\\
     0,& t \notin \supp{f}.
 \end{cases}
 \]
 Clearly, $\tilde{g}^* = g_1^*$. we have $\frac{\tilde{g}^*(s)}{w(s)}  = \frac{g^*(s)}{w(s)} = \varphi'(f^*(s)) >  K_2$ for every $s < \tilde{a}$ and $\frac{\tilde{g}^*(s)}{w(s)}  = \frac{g^*(s)}{w(s)} = \varphi'(f^*(s)) <  K_1$ for every $s > \tilde{b}$. Together with the fact that $\frac{g^*}{w}$ is a decreasing function, we see that $\frac{\tilde{g}^*}{w}$ is also decreasing. Since $(Dw)^0 = Dw$ for every decerasing function $D$, we obtain $\tilde{g}^* = (\tilde{g}^*)^0$ and so $w^{\tilde{g}^*} = w$ a.e. This shows that $\rho_{\varphi,w}(f) = \rho_{\varphi,w^{\tilde{g}^*}}(f)$. Moreover, $\frac{|\tilde{g}(t)|}{(w\circ \tau)(t)} \in \partial\varphi(|f(t)|)$ for almost all $t \in \supp{f}$ and $\sign{f} = \sign{g}$ a.e. on $\supp{f}$. Therefore, in view of Corollary \ref{cor:charreglux}, we have two regular support functionals $H_1, H_2 \in (\Lambda_{\varphi,w})^*$ represented by $h:= \frac{g}{\|g\|_{\mathcal{M}_{\varphi_*,w}}^0}$ and $\tilde{h}:= \frac{\tilde{g}}{\|\tilde{g}\|_{\mathcal{M}_{\varphi_*,w}}^0}$.
\end{proof}

We are ready to present another obstruction to smooth points and characterize these points on Orlicz-Lorentz spaces endowed with the Luxemburg norm. This extends the results in \cite[Theorem 3.2]{LC2} to general Orlicz-Lorentz spaces. 

\begin{Theorem}\label{th:charOLsmoothlux}
    Let $\varphi$ be an Orlicz function and $w$ be a weight function. A function $f \in S_{\Lambda_{\varphi,w}}$ is a smooth point if and only if the following conditions are satisfied: 
   \begin{enumerate}[\rm(i)]
        \item $\theta(f) < 1$, that is, $\text{Grad}\,(f) = \text{RGrad}\,(f)$.
        \item $\varphi$ is smooth at $|f(t)|$ a.e.
        \item One of the following conditions is satisfied:
        \begin{enumerate}
            \item If $w$ contains a constant part, then for every $\lambda > 0$ with $b_\lambda- a_\lambda > 0$, where $a_{\lambda} = m\{|f| > \lambda\}$ and $b_{\lambda} = m\{|f| \geq \lambda\}$, $w(t)$ is constant for every $t \in (a_\lambda,b_\lambda)$. In other words, any constant part of $f$ is included in a constant part of $w$. 
            \item If $w$ is strictly decreasing, then $(a_\lambda, b_\lambda) = \emptyset$ for every $\lambda > 0$. In other words, $m\{|f| = \lambda\}=0$ for every $\lambda > 0$, i.e. the constant parts of $f$ do not exist.
        \end{enumerate}
    \end{enumerate}
    
    Consequently, the unique support functional $H$ on $f$ is represented by $h = \frac{g}{\|g\|_{\mathcal{M}_{\varphi_*,w}^0}}$ where $g = \sign{f} \cdot \varphi'(|f|)\cdot (w \circ \tau) \in \mathcal{M}_{\varphi_*,w}^0$, where $\tau$ is the measure-preserving transformation from Corollary \ref{cor:charreglux}.
\end{Theorem}

\begin{proof}
    (Necessity) Assume that $f \in S_{\Lambda_{\varphi,w}}$ is a smooth point. Suppose that (i) does not hold, i.e., $\theta(f) = 1$. Then by Theorem \ref{th:disjoint} we can choose disjoint measurable subsets $A, B \subset I$ such that $A \cup B = \supp{f}$ and $\|f\chi_A\|_{\varphi,w} = \|f\chi_B\|_{\varphi,w} = 1$. For convenience let $f_1: = f \chi_A$ and $f_2: = f\chi_B$. By the Hahn-Banach theorem, there exist $F_1 \in \text{Grad}\,(f_1)$ and $F_2 \in \text{Grad}\,(f_2)$ such that $1 = \|f_1\|_{\varphi,w} = F_1(f_1)$ and $1 = \|f_2\|_{\varphi,w} = F_2(f_2)$. From the fact that $\|f_1 \pm f_2\|_{\varphi,w} = \|f\|_{\varphi,w}= 1$, we see that

    \[
    F_1(f_1) \pm F_1(f_2) = F_1(f_1 \pm f_2) \leq \|F_1\|\|f\|_{\varphi,w} = 1,
    \]
    and so $F_1(f_2) = 0$. By the same argument, we can also obtain $F_2(f_1) = 0$. This implies that
    $F_1(f) = F_1(f_1) + F_1(f_2) = 1 = \|F_1\|$ and $F_2(f) = F_2(f_1) + F_2(f_2) = 1 = \|F_2\|$. Therefore, $F_1$ and $F_2$ are two different support functionals on $f$, which is a contradiction to the fact that $f$ is a smooth point. So (i) must hold. Assuming $f$ is a smooth point with condition (i), there exists a unique regular support functional, and so $\supp{f} = \supp{h}$ a.e. and $h^* = (h^*)^0$ by Proposition \ref{prop:smoothsupport}. Assuming that (i) holds, condition (ii) must hold by Lemma \ref{lem:additionalsupp}. 
    
    To prove (iii).(a) and (iii).(b), let us denote $a_\lambda = m \{|f| > \lambda\}$ and $b_{\lambda} = m\{|f| \geq \lambda\} $ for $\lambda > 0$. Then $[a_{\lambda}, b_{\lambda}) = \{f^* = \lambda\}$.
    By condition (i), the support functional at $f$ must be regular, so every support functional at $f$ represented by $h \in \mathcal{M}_{\varphi_*,w}^0$ satisfies the conditions (ii).(a)-(c) in Corollary \ref{cor:charreglux}. Then using conditions (ii)-(iv), we can find a measure-preserving transformation $\tau:\supp{f} \rightarrow \supp{f^*}$ such that $|f(t)| = (f^* \circ \tau)(t)$, $|g(t)| = (g^* \circ \tau)(t)$, and $\frac{|g(t)|}{(w \circ \tau)(t)} = \frac{|g(t)|}{(w^{g^*} \circ \tau)(t)}=\varphi'(|f(t)|)$ for almost all $t \in \supp{f} = \supp{g}$. Hence, $\frac{g^*(s)}{w(s)} = \varphi'(f^*(s))$ for almost all $s \in \supp{f^*} = \supp{g^*}$. 
    
    Now, suppose that the weight function $w$ has constant parts, but none of them contains the interval $(a_\lambda, b_{\lambda})$ of positive length. Let us consider a measure-preserving transformation $\sigma:I \rightarrow I$ such that $\sigma(t) = t$ for all $t \in I\setminus (a_\lambda, b_{\lambda})$ and neither $\sigma(t) \neq t$ nor $\sigma(t) = \tau(t)$ a.e. on $(a_{\lambda}, b_{\lambda})$. Define $\tilde{g}: = \sign{f} \cdot (g^* \circ\sigma \circ \tau)$ on $\supp{f}$. Notice that $\sigma \circ \tau:\supp{g} \rightarrow \supp{g^*}$ is a measure-preserving transformation.
    Hence, $g \neq \tilde{g}$ a.e. but $g^* = \tilde{g}^*$. This shows that $(g^*)^0 = (\tilde{g}^*)^0$ and so $\tilde{g}$ satisfies the conditions (ii).(a)-(c) in Corollary \ref{cor:charreglux}. Hence, there exists a different regular support functional $\tilde{H}$ represented by $\tilde{h} = \frac{\tilde{g}}{\|\tilde{g}\|_{\mathcal{M}_{\varphi_*,w}^0}}$, but this is a contradiction because $f$ is a smooth point. Thus, the interval $(a_\lambda, b_{\lambda})$ belongs to the constant parts of $w$, which shows (iii).(a). 
    
    To show (iii).(b), for strictly decreasing $w$, suppose that $(a_{\lambda}, b_\lambda)$ has positive length for some $\lambda > 0$. The same function $\tilde{g}$ defines a different regular support functional $\tilde{H}$ at $f$ from $H$. Hence, the interval $(a_{\lambda}, b_\lambda)$ must be in the constant parts of $w$. However, this is a contradiction because there is no constant part of $w$. Therefore, $(a_\lambda, b_\lambda) = \emptyset$ for every $\lambda > 0$, and this shows (iii).(b). 
     
    (Sufficiency) Assume first that $f \in S_{\Lambda_{\varphi,w}}$ satisfies the conditions (i)-(iii).(a). Since $\theta(f) < 1$, every support functional at $f$ must be regular and $\rho_{\varphi,w}(f) = 1$ by Theorem \ref{th:onlyreg} and \ref{th:noreg}. Then by Corollary \ref{cor:charreglux} and (ii), there exist $g \in \mathcal{M}_{\varphi_*,w}^0$ and $\tau: \supp{f} \rightarrow \supp{f^*}$ satisfying $|f(t)| = (f^* \circ \tau)(t)$ a.e. on $\supp{f}$ and $|g(t)| = (g^* \circ \tau)(t)$ on $\supp{g} = \supp{f}$ such that $\frac{|g(t)|}{(w\circ \tau)(t)} = \varphi'(|f(t)|)$ a.e. on $\supp{g} =\supp{f}$. 
    
    Now, for $\alpha \in (0, \infty)$, let us consider $I_\alpha:=\{w = \alpha\}$. The set $I_{\alpha}$ is either a singleton or an interval. In particular, there are only countably many pairwise disjoint $I_{\alpha}$'s where $mI_{\alpha}> 0$. Denote the set of such $\alpha$'s by $\Gamma$. Moreover, in view of (v).(a), each $(a_\lambda, b_\lambda)$, where $m\{|f| > \lambda\} = a_{\lambda} <  b_{\lambda} = m\{|f| \geq \lambda\}$, is contained in $I_\alpha$ for some $\alpha \in \Gamma$, and so we label those $\lambda$'s by $\lambda_{\alpha}$ to indicate the precise containment of $(a_\lambda, b_\lambda)$ in $I_{\alpha}$. For almost all $t \in \tau^{-1}(\cup_{\alpha \in \Gamma}I_\alpha)$, notice that $(w \circ \tau)(t) = \alpha$ for some $\alpha \in \Gamma$. So $\frac{|g(t)|}{(w\circ\tau)(t)} = \frac{|g(t)|}{\alpha} =  \varphi'(|f(t)|)$. This shows that $|g(t)| = \alpha \cdot \varphi'(\lambda_{\alpha})$ if $t \in \tau^{-1
    }(a_{\lambda_{\alpha}}, b_{\lambda_{\alpha}})$ and $|g(t)| = \alpha \cdot \varphi'(|f(t)|)$ if $t \in \tau^{-1}(I_\alpha \setminus (a_{\lambda_{\alpha}}, b_{\lambda_{\alpha}}))$. In both cases, $|g(t)|$ is uniquely determined by $\varphi'(|f(t)|)$. On the other hand, for all $\alpha \notin \Gamma$, we see that $I_{\alpha}$ is a singleton. Hence, $\tau:\supp{f} \rightarrow \supp{f^*}$ maps a singleton set $E_{\alpha}:=\tau^{-1}(I_{\alpha})$ to $I_{\lambda}$ uniquely because $w$ is strictly decreasing on $I \setminus \cup_{\alpha \in \Gamma}I_\alpha$. Therefore, $|g(t)|$ is uniquely determined by both $\tau$ and $\varphi(|f(t)|)$ for almost all $t \in I$, and this shows that $f$ is a smooth point.
    
    If $f \in S_{\Lambda_{\varphi,w}}$ satisfies (i)-(iii).(b), then every $I_\alpha$ is a singleton. So $|g(t)|$ is uniquely defined on $\supp{f}$ by using the second part of the previous argument. Therefore, $f$ is also a smooth point in this case.
\end{proof}
\begin{Remark}\label{rm:smoothlux}
\begin{enumerate}[\rm(i)]
    \item In \cite{LC2}, smooth points in Orlicz-Lorentz spaces were characterized under the assumption that the spaces are order-continuous (or order-continuous subspaces of the Orlicz-Lorentz spaces) with a differentiable $\varphi$ and a strictly decreasing $w$. Hence, (i) and (ii) in Theorem \ref{th:charOLsmoothlux} were already assumed in their work. However, our result only assumes that $\varphi$ is finite and $w$ is nonincreasing. Furthermore, our characterization concerns the whole Orlicz-Lorentz spaces rather than the order-continuous subspaces.
    
    \item In view of Proposition \ref{th:charOLsmoothlux}.(ii), $m\supp{f} = \gamma$ when $\varphi_+'(0) > 0$, which is one of the necessary and sufficient conditions for smooth points of Orlicz-Lorentz spaces in \cite{LC2}.
   
    \item The necessity and sufficiency of condition (iii) have also been observed in \cite{LC2} under certain assumptions on the underlying Orlicz function and weight function. Condition (iii) encompasses this result as well as the results in Orlicz spaces. The characterization in \cite[Theorem 3.9]{WL} did not completely resolve the problem.
\end{enumerate}
\end{Remark}

When the weight function is constant, in view of the discussion after Corollary \ref{cor:charreglux}, the condition (iii).(a) in Theorem \ref{th:charOLsmoothlux} holds. Hence, we also obtain a characterization of smooth points in Orlicz spaces $L_{\varphi}$ (see \cite[Theorem 8]{GH}). 
\begin{Corollary} \label{cor:smoothpointOrlicz}
    Let $\varphi$ be an Orlicz function. A function $f \in S_{L_{\varphi}}$ is a smooth point if and only if the following conditions are satisfied:
    \begin{enumerate}[\rm(i)]
        \item $\theta(f) < 1$, that is, $\text{Grad}\,(f) = \text{RGrad}\,(f)$. 
        \item $\varphi$ is smooth at $|f(t)|$ a.e. on $\supp{f}$. 
    \end{enumerate}
    Consequently, the unique support functional $H$ on $f$ is represented by $h = \frac{g}{\|g\|_{\varphi_*}^0}$ where $g = \sign{f} \cdot \varphi'(|f|) \in L_{\varphi_*}^0$.
\end{Corollary}

We also obtain the characterization of smooth points in Lorentz spaces $\Lambda_{p,w}$ where $p \in[1,\infty)$ from Theorem \ref{th:charOLsmoothlux}. This characterization does not require $w$ to be strictly decreasing (see \cite[Corollary 3]{CHL}) and provides a characterization of smooth points in $\Lambda_{1,w}$.  

\begin{Corollary}\label{cor:SmoothpointLorentz}
     Let $w$ be a weight function and let $1 \leq p < \infty$. A function $f \in S_{\Lambda_{p,w}}$ is a smooth point if and only if the following conditions hold
     \begin{enumerate}[\rm(i)]
            \item If $w$ contains a constant part, then for every $\lambda > 0$ any interval $(a_\lambda, b_\lambda)$, where $a_{\lambda} = m\{|f| > \lambda\}$ and $b_{\lambda} = m\{|f| \geq \lambda\}$, of positive length is contained in constant part of $w$. 
            \item If $w$ is strictly decreasing, then $(a_\lambda, b_\lambda) = \emptyset$ for every $\lambda > 0$, i.e. $m\{|f| = \lambda\}=0$ for every $\lambda > 0$.
    \end{enumerate}
    Consequently, the unique support functional $H$ on $f$ is represented by $h = \frac{g}{\|g\|_{\mathcal{M}_{q,w}}}$ where $g = \sign{f} \cdot p|f|^{p-1}\cdot (w \circ \tau) \in \mathcal{M}_{q,w}$ where $\frac{1}{p} + \frac{1}{q} = 1$.
\end{Corollary}

The conditions (iii).(a) and (iii).(b) in Theorem \ref{th:charOLsmoothlux} tell us that we will always find a non-smooth point on $S_{\Lambda_{\varphi,w}}$ unless the weight function $w$ is constant. Hence, we obtain a characterization of the smoothness of $\Lambda_{\varphi,w}$ without assuming additional conditions on the space $\mathcal{M}_{\varphi_*,w}^0$ (see \cite[Corollary 6.8]{FLM}) and using the duality argument.

\begin{Corollary}\label{cor:charsmoothspacelux}
    Let $\varphi$ be an  Orlicz function and $w$ be a weight function. Then the space $\Lambda_{\varphi,w}$ is smooth if and only if
    \begin{enumerate}[\rm(i)]
        \item $\varphi$ satisfies the appropriate $\Delta_2$-condition.
        \item $\varphi$ is smooth.
        \item $w$ is constant.
\end{enumerate}
Consequently, the only smooth Orlicz-Lorentz spaces are smooth Orlicz spaces.
\end{Corollary}

\begin{proof}
    Suppose that (i), (ii), and (iii) hold. Then the Orlicz-Lorentz space $\Lambda_{\varphi,w}$ is an Orlicz space $L_{\varphi} = (L_{\varphi})_a$ by (i) and (iii). In particular, $\rho_{\varphi}(kf):=\rho_{\varphi,w}(kf)< \infty$ for every $k > 0$ by (i). So by  order-continuity, for every $f \in S_{L_{\varphi}}$ we have $\theta(f) < 1$. From the fact that $\varphi$ is smooth, $\varphi_+'(0) = 0$ and $\varphi(|f(t)|)$ is smooth a.e. on $\supp{f}$.
    Since $\theta(f) < 1$, $\text{Grad}(f) = \text{RGrad}(f)$ by Theorem \ref{th:onlyreg}. Moreover, $\varphi_+'(0) = 0$ and so for $h \in S_{L_{\varphi_*}^0}$ representing a regular support functional at $f$, we obtain $\supp{f} = \supp{h}$ in view of Remark \ref{rm:atzero} and Corollary \ref{cor:charregluxorlicz}. So $h$ is unique. Therefore, by Corollary \ref{cor:smoothpointOrlicz}, every point $f \in S_{L_{\varphi}}$ is a smooth point, i.e. the space $\Lambda_{\varphi,w} = L_{\varphi}$ is smooth.
    
    To show the converse, suppose that $\Lambda_{\varphi,w}$ is smooth. Then every $f \in S_{\Lambda_{\varphi,w}}$ is a smooth point. If condition (i) does not hold, then $\theta(f) = 1$ for some $f \in S_{\Lambda_{\varphi,w}}$, and so there exist two support functionals at $f$ constructed in the proof of Theorem \ref{th:charOLsmoothlux},  which leads to a contradiction. Now, suppose that (i) holds but not (ii). Then there exists $a \geq 0$ such that $\partial\varphi(a)$ is an interval of positive length. Pick $b > a$. Define $f = a\chi_A + b\chi_B$
    where $A, B$ are disjoint measurable subsets of $I$ such that 
    \[
    \rho_{\varphi,w}(f) = \varphi(b)W(0, mB) + \varphi(a)W(mB, mB+mA) = 1.
    \]
     by using the continuity of $W(t)$ and nonatomicity of the Lebesgue measure. Notice that $\|f\|_{\varphi,w} = 1$ and $f^* = b\chi_{[0, mB)} + a\chi_{[mB, mB + mA)}$.  Consider $x,y\in (\varphi_-'(a), \varphi_+'(a))$ such that $x\neq y$
    and $z \in \partial\varphi(b)$.
    Let us define 
   
    \begin{align*}
    g_1  &:= z\cdot w\chi_{[0, mB)} + x\cdot w\chi_{[mB, mB + mA)} \,\,\, \text{and}\\
    g_2 &:= z\cdot w \chi_{[0, mB)} + y\cdot w\chi_{[mB, mB + mA)}.    
    \end{align*}
    Since $\varphi_+'(t)$ is a nondecreasing function and $\varphi_+'(b) \geq \varphi_+'(a)$, we see that $x < z$ and $y < z$. 
    Hence $g_1 = g_1^*$ and $g_2 = g_2^*$. Moreover, from the fact that $(fw)^0 = fw$ for every decreasing measurable function $f$ \cite[Proposition 3.6]{Hal}, we obtain $g_1 = (g_1)^0$ and $g_2 = (g_2)^0$. Let us define $\tilde{g_1}: = g_1 \circ \tau$ and $\tilde{g_2}: = g_2 \circ \tau$ where $\tau:\supp{f} \rightarrow \supp{f^*}$ is a measure-preserving transformation such that $|f| = f^* \circ \tau$. By our construction, both $\tilde{g_1}$ and $\tilde{g_2}$ satisfy the necessary conditions in Corollary \ref{cor:charreglux}. So they represent two different regular support functionals at $f$. However, this is a contradiction because $\Lambda_{\varphi,w}$ is assumed to be smooth. Therefore, the condition (ii) must hold.

    Suppose that (i) and (ii) hold but not (iii). Denote $\gamma_1 = \sup\{t \in I: W(t)\,\,\,\text{is linear}\}$. Then there exists a measurable subset $A \subset I$ such that $\gamma_1 < mA < \gamma$ and $a > 0$ such that $\varphi(a)W(mA) = 1$. Define $f:= a\chi_A$. Then we have $\rho_{\varphi,w}(f) = \|f\|_{\varphi,w} = 1$. Hence, conditions (i) and (ii) in Theorem \ref{th:charOLsmoothlux} hold. However, by our construction, $f$ is constant on $[\gamma_1, mA)$, which is not in the constant part of $w$, so $f$ is not a smooth point in view of condition (iii) of Theorem \ref{th:charOLsmoothlux}, which is a contradiction to the assumption that $\Lambda_{\varphi,w}$ is smooth. Therefore, condition (iii) must hold.
\end{proof}

The proof also shows when the order-continuous subspace $(\Lambda_{\varphi,w})_a$ is smooth.

\begin{Corollary}\label{cor:charsmoothspaceluxorder}
    Let $\varphi$ be an  Orlicz function and $w$ be a weight function. Then the space $(\Lambda_{\varphi,w})_a$ is smooth if and only if
    \begin{enumerate}[\rm(i)]
        \item $\varphi$ is smooth.
        \item $w$ is constant.
    \end{enumerate} 
\end{Corollary}

\begin{proof}
    (Necessity) Suppose that $(\Lambda_{\varphi,w})_a$ is smooth. Then every $f \in S_{(\Lambda_{\varphi,w})_a}$ is a smooth point and $\theta(f) = 0$. Following the proof for necessary conditions in Corollary \ref{cor:charsmoothspacelux}, we can show that (i) and (ii) must hold in view of Theorem \ref{th:charOLsmoothlux}.

    (Sufficiency) Assume (i) and (ii) hold. Then $(\Lambda_{\varphi,w})_a = (L_{\varphi})_a$ and $\varphi_- = \varphi_+$. Let $f \in S_{(\Lambda_{\varphi,w})_a}$. Since $\theta(f) =0$,  condition (i) in Theorem \ref{th:charOLsmoothlux} holds immediately. Following the proof for sufficient conditions in Corollary \ref{cor:charsmoothspacelux}, we can show that $f \in S_{(\Lambda_{\varphi,w})_a}$ is a smooth point in view of Theorem \ref{th:charOLsmoothlux}. Therefore, the space $(\Lambda_{\varphi,w})_a$ is smooth. 
\end{proof}

As a consequence, we retrieve the fact about the non-rotundity of the space $\mathcal{M}
_{\varphi,w}^0$ proven in \cite{FLM} using the duality argument.

\begin{Corollary}\cite[Corollary 6.8]{FLM}
Let $\varphi$ be an Orlicz function and let $w$ be a non-constant weight function. Then the space $\mathcal{M}_{\varphi,w}^0$ is never rotund.    
\end{Corollary}

\begin{proof}
    Since $(\varphi_*)_* = \varphi$, assume to the contrary that $((\Lambda_{\varphi_*,w})_a)^*= \mathcal{M}_{\varphi,w}^0$ is rotund. Then the order-continuous subspace $(\Lambda_{\varphi_*,w})_a$ must be smooth. However, this is a contradiction in view of Corollary \ref{cor:charsmoothspaceluxorder}.
\end{proof}

In particular, we obtain the non-smoothness of the Lorentz space $\Lambda_{1,w}$ without further assumption on $w$. It is well-known that Marcinkiewicz space $M_W$ is not rotund in view of \cite[Corollary 2.3]{KP}.

\begin{Corollary}
Let $w$ be a weight function. Then the Lorentz space $\Lambda_{1,w}$ is never smooth. Consequently, the Marcinkiewicz space $M_{W}$ is never rotund.     
\end{Corollary}

\subsection{Orlicz-Lorentz spaces equipped with the Orlicz-Amemiya norm}

Now, we characterize a smooth point for $\Lambda_{\varphi,w}^0$. Let us consider the following lemma that will be useful to show our main result.  

\begin{Theorem}\label{th:diffsing}
    Let $\varphi$ be an $N$-function at infinity, $f \in \Lambda_{\varphi,w}$ and $\theta(f) > 0$. Then there exist two different singular functionals $S_1, S_2 \in (\Lambda_{\varphi,w})^*_s$ such that $S_1(f) = S_2(f) = \theta(f)$.
\end{Theorem}

\begin{proof}
    In view of Lemma \ref{lem:koutfromtheta}, without loss of generality, assume that $\theta(f) = 1$. For $f \in \Lambda_{\varphi,w}$ where $\theta(f) \neq 0$, we let $f_1, f_2 \in \Lambda_{\varphi,w}$ be the functions constructed in Lemma \ref{th:disjoint} such that $\supp{f_1} \cap \supp{f_2} = \emptyset$ and $\supp{f_1} \cup \supp{f_2} = \supp{f}$. From the proof of Lemma \ref{th:disjoint}, notice that $\theta(f_1) =\theta(f)$ and $\theta(f_2) =\theta(f)$. Then by the Hahn-Banach theorem, there exist different singular functionals $S_1$ and $S_2$ with $\|S_1\| = \|S_2\| = 1$ such that  
    \begin{align*}
        S_1(f_1) &= d(f_1, (\Lambda_{\varphi,w})_a) = \theta(f_1) = \theta(f),\\
        S_2(f_2) &= d(f_2, (\Lambda_{\varphi,w})_a) = \theta(f_2) = \theta(f).
    \end{align*}  

    From the fact that 
    \[
    \frac{S_1(f)}{\theta(f)} = \frac{S_1(f_1)}{\theta(f)} + \frac{S_1(f_2)}{\theta(f)} = 1 + \frac{S_1(f_2)}{\theta(f_2)},
    \]
    we have $1 = \|S_1\| \geq 1 + \frac{S_1(f_2)}{\theta(f_2)}$ by (\ref{eq:normS}), and so $S_1(f_2) = 0$. Moreover, we can see that $S_2(f_1) = 0$ by the same argument. Therefore, $S_1(f_1)  = \theta(f) = S_2(f_2)$. 
\end{proof}

Now, we are ready to present a characterization of smooth points in $\Lambda_{\varphi,w}^0$ when $\varphi$ is an $N$-function at infinity. Compared to Theorem \ref{th:charOLsmoothlux}, the Orlicz-Amemiya norm case does not require smoothness of $\varphi$ at $|f(t)|$. This phenomenon was also observed in Orlicz spaces (see \cite[Example 2.6]{CHK}).

\begin{Theorem}\label{th:smoothOrlicz}
     Let $\varphi$ be an $N$-function at infinity and $w$ be a nonconstant weight function. A function $f \in S_{\Lambda_{\varphi,w}^0}$ is a smooth point if and only if the following conditions are satisfied:
     \begin{enumerate}[\rm(i)]
         \item $Q_{\varphi_*,w}(\varphi_{-}'(kf^*)w) = 1$, or $\theta(kf) < 1 \,\,\, \text{and} \,\,\, Q_{\varphi_*,w}(\varphi_{+}'(kf^*)w) = 1$ for $k \in K(f)$.
        \item One of the following conditions is satisfied:
        \begin{enumerate}
            \item If $w$ contains a constant part, then for every $\lambda > 0$ any interval $(a_\lambda, b_\lambda)$, where $a_{\lambda} = m\{|f| > \lambda\}$ and $b_{\lambda} = m\{|f| \geq \lambda\}$, of positive length is contained in constant part of $w$. 
            \item If $w$ is strictly decreasing, then $(a_\lambda, b_\lambda) = \emptyset$ for every $\lambda > 0$. In other words, $m\{|f| = \lambda\}=0$ for every $\lambda > 0$.
        \end{enumerate}
     \end{enumerate}
In this case, we have a unique support functional $H$ on $f$ represented by the function $h$ of the following forms:
\begin{enumerate}[\rm(A)]
    \item If $k^* < k^{**}$, then $h = \sign{f} \cdot \varphi_+'(k^*|f|)\cdot (w \circ \tau)$, where $\varphi_+'(k^*|f|) = \varphi_-'(k|f|) = \varphi_+'(k|f|) = \varphi_-'(k^{**}|f|)$ for all $k \in (k^*, k^{**})$, where $\tau$ is the measure-preserving transformation from Corollary \ref{cor:charregOrlicz}.
    \item If $k^*=k^{**}$, then $h = \sign{f} \cdot \varphi_-'(k^*|f|)\cdot (w \circ \tau)$ if the first condition in {\rm{(i)}} holds, and $h = \sign{f} \cdot \varphi_+'(k^*|f|)\cdot (w \circ \tau)$ if the second condition in {\rm{(i)}} holds, where $\tau$ is the measure-preserving transformation from Corollary \ref{cor:charregOrlicz}. 
\end{enumerate}
\end{Theorem}

\begin{proof}
    (Necessity) Let $f \in S_{\Lambda_{\varphi,w}^0}$ be a smooth point and $k \in K(f)$. Suppose that (i) does not hold. Then we have $Q_{\varphi_*, w}(\varphi'_{-}(kf^*)w) < 1$ and at least one of the following conditions must hold:
    \begin{enumerate}
        \item $\theta(kf) \geq 1$
        \item $Q_{\varphi_*,w}(\varphi'_+(kf^*)w) \neq 1$. 
    \end{enumerate} First, let us assume (1). Then $\rho_{\varphi,w}(kf) = k\|f\|_{\varphi,w}^0 - 1 < \infty$, and so $\theta(kf) \leq 1$. Hence $\theta(kf) = 1$. Then by Theorem \ref{th:diffsing} there exist singular functionals $S_1, S_2 \in (\Lambda_{\varphi,w})^*_s$ such that $S_1 \neq S_2 $, $\|S_1\| = \|S_2\| = 1$, and $S_1(kf) = S_2(kf) =  \theta(kf) = 1$. Define $F_1 = H + (1- \alpha)S_1$ and $F_2 = H + (1- \alpha)S_2$  where $H$ is represented by $h = \varphi'_{-}(kf^*)w$ and $\alpha = Q_{\varphi_*,w}(h) < 1$. Notice that $F_1 \neq F_2$. However, we see that
    \[
    1 = \alpha\|S_i\| + (1 - \alpha)\|S_i\| = Q_{\varphi_*,w}(h) + (1 - \alpha)\|S_i\|
    \]
    for $i = 1, 2$. So in view of Theorem \ref{th:suppfunc}, $\|F_1\| = \|F_2\| = 1$ and both $F_1$ and $F_2$ support $f$, which is a contradiction to the fact that $f$ is smooth.

   Now, it remains to show the case when $\theta(kf) < 1$ and (2) are assumed. Then we have
   \[
   S(kf) \leq \theta(kf)\|S\| < \|S\|.
   \]
   Since $F = H + S$ attains the norm at $f$, we obtain that $S = 0$ in view of Theorem \ref{th:suppfunc}. In other words, $\text{Grad}\,(f) = \text{Rgrad}\,(f)$ and so there exists $h \in \mathcal{M}_{\varphi_*,w}$ such that $\supp{f} = \supp{h}$, $\frac{|h(t)|}{(w^{h^*}\circ\tau)(t)} \in \partial\varphi(k|f(t)|)$ a.e. on $\supp{f}$ and $Q_{\varphi_*,w}(h) = 1$ in view of Corollary \ref{cor:charregOrlicz}, Proposition \ref{prop:smoothsupport}.(i). Moreover, $h^* = (h^*)^0$ from Proposition \ref{prop:smoothsupport}.(ii) and so $w = w^{h^*}$. Then we have
   \begin{equation*}\label{eq:strictmod}
   Q_{\varphi_*,w}(\varphi_-'(kf^*)w) < 1 < Q_{\varphi_*,w}(\varphi_+'(kf^*)w).
    \end{equation*}
   Let $A: = \{s \in I: \varphi_-'(kf^*(s)) < \varphi_+'(kf^*(s))\}$. Since $\varphi$ is convex, there are at most countably many subdifferentials $\partial\varphi(u)$, $u > 0$, that are intervals of positive length \cite[Theorem 18]{RoyFitz}. Denote such $u$'s by $u_n$ where $n \in \mathbb{N}$. Then we see that $A = \cup_{n \in \mathbb{N}}\{f^* = u_n\}$. Let us pick an interval $[a_n, b_n): = \{f^* = u_n\}$ for some $n \in \mathbb{N}$. Take a subinterval $[a,b) \subset [a_n, b_n)$ where $\varphi_-'(kf^*(s)) < h^* < \varphi_+'(kf^*(s))$ for every $s \in (a,b)$ and choose $c \in (a,b)$ so that $A_1:=[a,c)$ and $A_2 = [c,b)$. Define a function $h_{\epsilon}:= h^* + \epsilon w\chi_{A_1}- M\epsilon w\chi_{A_2}$ where $M:= \frac{\int_{A_1}w}{\int_{A_2}w}$. Choose $\epsilon > 0$ small enough that $h^*(s)+ew(s) < \min\{h^*(a), \varphi_+'(kf^*(s))w(s)\}$ for every $s \in A_1$ and $h^*(s)+ew(s) < \max\{h^*(b), \varphi_-'(f^*(s))w(s)\}$ for every $s \in A_2$. From the fact that $h^* = (h^*)^0 = Dw$ for some decreasing function $D$, the function $\tilde{D}:=D + \epsilon\chi_{A_1} - M\epsilon\chi_{A_2}$ is a decreasing function, and so $h_{\epsilon} = \tilde{D}w = h_{\epsilon}^* = (h_{\epsilon}^*)^0$. Now, define our target function $h_1 = \sign{f} \cdot (h_\epsilon \circ \tau)$. Since $\varphi_*$ is affine on $[\varphi_-'(kf^*(s)), \varphi_+'(kf^*(s))]$ for every $s \in [a_n,b_n)$, we see that
   \begin{eqnarray*}
       \varphi_*\left(\frac{(h_1^*)^0(s)}{w}\right) &=& \varphi_*(D(s) + \epsilon\chi_{A_1}(s) - M\epsilon\chi_{A_2}(s))\\ 
       &=& ku_n(D(s) + \epsilon\chi_{A_1}(s) - M\epsilon\chi_{A_2}(s)) + \varphi(ku_n)\\
       &=& \varphi_*(D(s)) + \epsilon\chi_{A_1}(s) - M\epsilon\chi_{A_2}(s)
   \end{eqnarray*}
   for every $s \in [a_n, b_n)$. Hence, we see that
\begin{eqnarray*}
    Q_{\varphi_*,w}(h_1) = \int_I \varphi_*\left(\frac{(h_1^*)^0}{w}\right)w  &=& \int_I \varphi_*\left(\frac{(h^*)^0}{w}\right)w + \epsilon\int_{A_1}w - M\epsilon\int_{A_2}w\\
    &=& \int_I \varphi_*\left(\frac{(h^*)^0}{w}\right)w + \epsilon\int_{A_1}w - \epsilon\int_{A_1}w = Q_{\varphi_*,w}(h) = 1
\end{eqnarray*}
   From our construction, $h_1 \neq h$ and satisfies the conditions (ii).(a),(c), and (d) in Corollary \ref{cor:charregOrlicz}. So we have a regular support functional $H_1$ at $f$ different from $H$ represented by $h_{1}$, and this leads to a contradiction because $f$ is a smooth point. Therefore, (i) must hold.

Suppose that (i) holds. To show (ii).(a) and (b), let us denote $a_\lambda = m \{|f| > \lambda\}$ and $b_{\lambda} = m\{|f| \geq \lambda\} $ for $\lambda > 0$. Then $[a_{\lambda}, b_{\lambda}) = \{f^* = \lambda\}$. By condition (i), the support functional at $f$ must be regular by Corollary \ref{cor:onlyregular}, so every support functional at $f$ represented by $h \in \mathcal{M}_{\varphi_*,w}$ satisfies the conditions (ii).(a)-(d) in Corollary \ref{cor:charregOrlicz}. Then with Proposition \ref{prop:smoothsupport}.(ii), we can find a measure-preserving transformation $\tau:\supp{f} \rightarrow \supp{f^*}$ such that $|f(t)| = (f^* \circ \tau)(t)$, $|h(t)| = (h^* \circ \tau)(t)$, and $\frac{|h(t)|}{(w \circ \tau)(t)} = \frac{|h(t)|}{(w^{h^*} \circ \tau)(t)}\in \partial\varphi(k|f(t)|)$ for almost all $t \in \supp{f} = \supp{h}$. Hence, 
 \begin{equation}\label{eq:nonsmoothinequality}
 \varphi_-'(k|f(t)|) (w\circ \tau)(t) \leq |h(t)| \leq \varphi_+'(k|f(t)|) (w\circ \tau)(t)\,\,\, a.e.
 \end{equation}
 
 Furthermore, if the first condition in (i) holds, then $Q_{\varphi_*,w}(h) = 1 = Q_{\varphi_*,w}(\varphi'_-(kf^*)w)$. So $h(t) = \sign{f} \cdot \varphi_-'(k|f(t)|)(w\circ\tau)(t)$ because $\sign{f} = \sign{h}$ by Theorem \ref{th:necsuppBFS}. On the other hand, if the second condition holds, then $h(t) = \sign{f} \cdot \varphi_+'(k|f(t)|)(w\circ\tau)(t)$ by the same argument. 

    Now, suppose that the weight function $w$ has constant parts, but none of them contains the interval $(a_\lambda, b_{\lambda})$ of positive length. Let us consider a measure-preserving transformation $\sigma:I \rightarrow I$ such that $\sigma(t) = t$ for all $t \in I\setminus (a_\lambda, b_{\lambda})$ and neither $\sigma(t) \neq t$ nor $\sigma(t) = \tau(t)$ a.e. on $(a_{\lambda}, b_{\lambda})$. Define $\tilde{h}: = \sign{f} \cdot (h^* \circ\sigma \circ \tau)$ on $\supp{f}$. Notice that $\sigma \circ \tau:\supp{h} \rightarrow \supp{h^*}$ is a measure-preserving transformation.
    Hence, $h \neq \tilde{h}$ a.e. but $h^* = \tilde{h}^*$. This shows that $(h^*)^0 = (\tilde{h}^*)^0$ and so $\tilde{h}$ satisfies the conditions (ii).(a)-(d) in Corollary \ref{cor:charregOrlicz}. Hence, there exists a different regular support functional $\tilde{H}$ at $f$ represented by $\tilde{h}$, but this is a contradiction because $f$ is a smooth point. Thus, the interval $(a_\lambda, b_{\lambda})$ belongs to the constant parts of $w$, which shows (ii).(a). 
    
    To show (ii).(b), for strictly decreasing $w$, suppose that $(a_{\lambda}, b_\lambda)$ has positive length for some $\lambda > 0$. The same function $\tilde{h}$ as above defines a different regular support functional $\tilde{H}$ at $f$ from $H$. Hence, the interval $(a_{\lambda}, b_\lambda)$ must be in the constant parts of $w$. However, this is a contradiction because there is no constant part of $w$. Therefore, $(a_\lambda, b_\lambda) = \emptyset$ for every $\lambda > 0$, and this shows (ii).(b).
    
    (Sufficiency) To show the converse, suppose that (i) and (ii).(a) hold. Let $f \in \Lambda_{\varphi,w}^0$.
      From (i), we have $\text{Grad}\,(f) = \text{Rgrad}\,(f)$ by Theorem \ref{th:suppfunc} and Corollary \ref{cor:onlyregular}. Then each functional is represented by $h \in \mathcal{M}_{\varphi_*,w}$ such that $Q_{\varphi_*,w}(h) = 1$ and there exists $\tau: \supp{f} \rightarrow \supp{f^*}$ satisfying $|f(t)| = (f^* \circ \tau)(t)$ a.e. on $\supp{f}$ and $|h(t)| = (h^* \circ \tau)(t)$ a.e. on $\supp{h} = \supp{f}$ such that $\frac{|h(t)|}{(w\circ \tau)(t)} \in \partial\varphi(k|f(t)|)$ a.e. on $\supp{f}$ by Corollary \ref{cor:charregOrlicz}. Using (\ref{eq:nonsmoothinequality}) and condition (i), we can show that 
      \begin{equation}\label{eq:h}
      h(t) = \sign{f} \cdot \varphi_-'(k|f(t)|)(w\circ\tau)(t)\,\,\, \text{or}\,\,\, h(t) = \sign{f} \cdot \varphi_+'(k|f(t)|)(w\circ\tau)(t).   
      \end{equation}
     
      Now, we will show that $h$ is uniquely defined. Without loss of generality, we only consider $h(t) = \sign{f} \cdot \varphi_-'(k|f(t)|)(w\circ\tau)(t)$ because the proof is identical for the other case.  
    Now, for $\alpha \in (0, \infty)$, let us consider $I_\alpha:=\{w = \alpha\}$. The set $I_{\alpha}$ is either a singleton or a finite interval. In particular, there are only countably many pairwise disjoint $I_{\alpha}$'s where $mI_{\alpha}> 0$. Denote the set of such $\alpha$'s by $\Gamma$. Moreover, in view of (ii).(a), each $(a_\lambda, b_\lambda)$, where $m\{|f| > \lambda\} = a_{\lambda} <  b_{\lambda} = m\{|f| \geq \lambda\}$, is contained in $I_\alpha$ for some $\alpha \in \Gamma$, and so we label those $\lambda$'s with $\lambda_{\alpha}$ to indicate the precise containment of $(a_\lambda, b_\lambda)$ in $I_{\alpha}$. For almost all $t \in \tau^{-1}(\cup_{\alpha \in \Gamma}I_\alpha)$, notice that $(w \circ \tau)(t) = \alpha$ for some $\alpha \in \Gamma$. So for all $t \in \tau^{-1}(a_{\lambda_{\alpha}}, b_{\lambda_{\alpha}})$, we have $\frac{|h(t)|}{(w\circ\tau)(t)} = \frac{|h(t)|}{\alpha} =  \varphi_-'(k|f(t)|)$. This shows that $|h(t)| = \alpha \cdot \varphi_-'(k\lambda_{\alpha})$ if $t \in \tau^{-1
    }(a_{\lambda_{\alpha}}, b_{\lambda_{\alpha}})$ and $|h(t)| = \alpha \cdot \varphi_-'(k|f(t)|)$ if $t \in \tau^{-1}(I_\alpha \setminus (a_{\lambda_{\alpha}}, b_{\lambda_{\alpha}}))$. Moreover, in each interval $I_\alpha$, $(w \circ \tau)(t) = \alpha$ is constant, and so the corresponding value $h(t)$ are the same on each $I_\alpha$ where $\alpha \in \Gamma$. On the other hand, for all $\alpha \notin \Gamma$, we see that $I_{\alpha}$ is a singleton. Hence, $\tau:\supp{f} \rightarrow \supp{f^*}$ maps a singleton set $E_{\alpha}:=\tau^{-1}(I_{\alpha})$ to $I_{\lambda}$ uniquely because $w$ is strictly decreasing on $I \setminus \cup_{\alpha \in \Gamma}I_\alpha$. Therefore, $h$ is uniquely defined for almost all $t \in I$, and this shows that $f$ is a smooth point.
    
    If $f \in S_{\Lambda_{\varphi,w}^0}$ satisfies (i) and (ii).(b), then every $I_\alpha$ is a singleton. So $h$ is uniquely defined on $\supp{f}$ using the second part of the previous argument. Therefore, $f$ is also a smooth point in this case.

    To show the second part, first suppose $k^* < k^{**}$. Then we have $Q_{\varphi_*,w}(\varphi_+'(kf^*)w) = 1$ for every $k \in (k^*, k^{**})$. Moreover, for any $\tilde{k} \in (k^*, k^{**})$ such that $\tilde{k} < k$, we have $\varphi_+'(\tilde{k}f^*) \leq \varphi_-'(kf^*) \leq \varphi_+'(kf^*)$ a.e. Hence we obtain
    \[
    1 = Q_{\varphi_*,w}(\varphi_+'(\tilde{k}f^*)w) \leq Q_{\varphi_*,w}(\varphi_-'(kf^*)w) \leq Q_{\varphi_*,w}(\varphi_+'(kf^*)w) = 1, 
    \]
    and so $\varphi'_-(kf^*) = \varphi'_+(kf^*)$ a.e. for all $k \in (k^*, k^{**})$. Furthermore, since $\varphi_+'(k^*f^*) = \lim_{k\downarrow k^*}\varphi'_-(kf^*)$ and $\varphi_-'(k^{**}f^*) = \lim_{k\uparrow k^{**}}\varphi'_+(kf^*)$, we have
    \[
    \varphi_+'(k^*f^*) = \varphi'_-(kf^*) = \varphi'_+(kf^*) = \varphi_-'(k^{**}f^*)\,\,\, \text{a.e. for all}\,\,\, k \in (k^*, k^{**}).
    \]
    Therefore, the unique support functional $H$ at $f$ is represented by $h = \sign{f} \cdot \varphi_+'(k^*|f|)\cdot (w \circ \tau)$, which shows (A).

    Now assume that $k^* = k^{**}$. Then either $Q_{\varphi_*,w}(\varphi'_-(k^*f^*)w) = 1$, or $\theta(k^*f) < 1$ and $Q_{\varphi_*,w}(\varphi'_+(k^*f^*)w) = 1$. In the former case, the unique support functional at $f$ must be represented by $h = \sign{f} \cdot \varphi_-'(k^*|f|)\cdot (w \circ \tau)$ because $\varphi_-'(k^*|f|)\cdot (w \circ \tau) \leq |h|$ a.e. and $Q_{\varphi_*,w}(\varphi'_-(k^*f^*)w) = Q_{\varphi_*,w}(h)= 1$ by the first condition in (i) from Corollary \ref{cor:charregOrlicz}. On the other hand, if $\theta(k^*f) < 1$ and $Q_{\varphi_*,w}(\varphi'_+(k^*f^*)w) = 1$, then the unique support functional at $f$ must be represented by $h = \sign{f} \cdot \varphi_+'(k^*|f|)\cdot (w \circ \tau)$ because $|h|\leq \varphi_+'(k^*|f|)\cdot (w \circ \tau)$ a.e. and $Q_{\varphi_*,w}(\varphi'_+(k^*f^*)w) = Q_{\varphi_*,w}(h)= 1$ by the second condition in (i) from Corollary \ref{cor:charregOrlicz}. This shows (B).    
\end{proof}

\begin{Remark}\label{rm:smoothorlicz}
    Condition (ii) encompasses the results in Orlicz spaces. From this perspective, the characterization in \cite[Theorem 3.10]{WL} did not completely resolve the problem.
\end{Remark}

As a consequence, we obtain a characterization of smooth points for $L_{\varphi}^0$ when $\varphi$ is an $N$-function at infinity, which extends the result in \cite{CHK}.

\begin{Corollary}\label{cor:smoothpointOrliczAmemiya}
Let $\varphi$ be an $N$-function at infinity. A function $f \in S_{L_{\varphi}^0}$ is smooth if and only if for $k \in K(f)$, one of the following conditions is satisfied:
\begin{enumerate}[\rm(i)]
    \item $\rho_{\varphi}(\varphi_-'(k|f|)) = 1$.
    \item $\theta(k|f|) < 1$ and $\rho_{\varphi}(\varphi_+'(k|f|)) = 1$.
\end{enumerate}

In this case, we have a unique support functional $H$ on $f$ represented by the function $h$ of the following forms:
\begin{enumerate}[\rm(A)]
    \item If $k^* < k^{**}$, then $h = \sign{f} \cdot \varphi_+'(k^*|f|)$, where $\varphi_+'(k^*|f|) = \varphi_-'(k|f|) = \varphi_+'(k|f|) = \varphi_-'(k^{**}|f|)$ for all $k \in (k^*, k^{**})$.
    \item If $k^*=k^{**}$, then $h = \sign{f} \cdot \varphi_-'(k^*|f|)$ if {\rm{(i)}} holds, and $h = \sign{f} \cdot \varphi_+'(k^*|f|)$ if {\rm{(ii)}} holds. 
\end{enumerate}
\end{Corollary}

Therefore, the smoothness of certain $\Lambda_{\varphi,w}^0$ only occurs when the space is an Orlicz space.

\begin{Corollary}\label{cor:charsmoothspaceorlicz}
    Let $\varphi$ be an $N$-function at infinity and $w$ be a weight function. Then the space $\Lambda_{\varphi,w}^0$ is smooth if and only if
    \begin{enumerate} [\rm(i)]
       \item $\varphi$ satisfies the appropriate $\Delta_2$-condition.
        \item $\varphi$ is smooth.
        \item $w$ is constant.
    \end{enumerate}
\end{Corollary}
\begin{proof}
    Suppose that (i), (ii), and (iii) hold. Then the Orlicz-Lorentz space $\Lambda_{\varphi,w}^0$ is an Orlicz space $L_{\varphi}^0 = (L_{\varphi}^0)_a$. Let $f \in S_{L_{\varphi}^0}$. Then every support functional must be regular, and  $\theta(kf) = 0$ for every $k \in K(f)$. Moreover, $\varphi_+' = \varphi_-'$ and $\varphi_+'(0) = 0$ by the smoothness of $\varphi$, so if $h$ represents a regular support functional at $f$, we get $h(t)= \varphi'(k|f(t)|)$ for $k \in K(f)$ and $\rho_{\varphi_*}(h) =  1$ by Corollary \ref{cor:regsuppcharOrlicz}. Hence, the function $h$ satisfies conditions (i) and (ii) in Corollary \ref{cor:smoothpointOrliczAmemiya}, and so $f \in S_{L_{\varphi}^0}$ must be a smooth point. Therefore, from the fact that $f \in S_{\Lambda_{\varphi,w}^0}$ is chosen arbitrarily, the space $\Lambda_{\varphi,w}^0$ is smooth.
    
     To show the converse, suppose that $\Lambda_{\varphi,w}$ is smooth. Then every $f \in S_{\Lambda_{\varphi,w}}$ is a smooth point. If condition (i) does not hold, then $\theta(f) = 1$ for some $f \in S_{\Lambda_{\varphi,w}}$, and so there exist two support functionals at such $f$ constructed in the proof of Theorem \ref{th:charOLsmoothlux},  which leads to a contradiction. Now, suppose that (i) holds but not (ii). For a given $k \in K(f)$, there exists $a \geq 0$ such that $\partial\varphi(ka)$ is an interval of positive length. Let $x, y \in (\varphi_-'(ka), \varphi_+'(ka))$ such that $0 < x < y$ and $\delta \in \left(0,\min\left\{1,\frac{\varphi_*(x) + \varphi_*(y)}{2}\right\}\right)$. Then there exists $\epsilon \in \left(0,\min\left\{1, \frac{W(\gamma)}{2}\right\}\right)$ such that $\left(\frac{\varphi_*(x) + \varphi_*(y)}{2}\right)\epsilon = \delta$. Now, pick $b > a$ so that there exists $z \in \partial\varphi(kb)$ such that $\varphi_*(z) = \frac{1 - \delta}{\eta}$ for some $\eta \in (0,\epsilon)$. Then by nonatomicity of the Lebesgue measure and continuity of $W(t)$, there exists a measurable subset $A_1 \subset I$ with $W(mA_1) = \eta$. This shows that $\varphi_*(z)W(mA_1) = 1 - \delta$. Using continuity of $W(t)$, we can find an interval $[mA_1, s_0)$ such that $\epsilon = W(mA_1, s_0) < \min\{1,\frac{W(\gamma)}{2}\}< \infty$. Moreover, there exists $s_1 \in (mA_1, s_0)$ such that $W(mA_1, s_1) = W(s_1, s_0)$. Thus, we can find disjoint measurable subsets $A_2\subset I\setminus A_1$ and $A_3\subset I\setminus (A_1 \cup A_2)$ such that $mA_2 = s_1 - mA_1$ and $mA_3 = s_0 - s_1$. Since $\frac{1}{2}W(mA_1, mA_1 + mA_2+mA_3) =  W(mA_1, mA_1 + mA_2) = W(mA_1 + mA_2, mA_1 + mA_2+mA_3)$ from our construction and $\varphi_*$ is affine on $[\varphi_-'(ka), \varphi_+'(ka)]$, we obtain
     \small
     \begin{equation}\label{eq:normoneh}
     \varphi_*(z)W(mA_1) + \varphi_*(y)W(mA_1,mA_1 +mA_2)+ \varphi_*(x)W(mA_1 +mA_2, mA_1 +mA_2 + mA_3)= 1.
     \end{equation}
    \normalsize
    and
    \begin{equation}\label{eq:normonehtwo}
     \varphi_*(z)W(mA_1) + \frac{\varphi_*(y) + \varphi_*(x)}{2}W(mA_1, mA_1 +mA_2 + mA_3)= 1.
     \end{equation}
     Let us define
     \begin{align*}
     h_1&:=z\cdot w\chi_{[0, mA_1)} + y\cdot w \chi_{[mA_1, mA_1+mA_2)} + x\cdot w\chi_{\chi_{[mA_1+mA_2, mA_1+mA_2+mA_3)}} \\
     h_2&:=z\cdot w\chi_{[0, mA_1)} + \frac{y+x}{2}\cdot w \chi_{[mA_1, mA_1+mA_2+mA_3)}.
     \end{align*}
     Since $0< x< y< z$, we have $h_1 = h_1^* = (h_1^*)^0$ and $h_2 = h_2^*= (h_2^*)^0$. Moreover,  
     \small
     \begin{multline*}
     Q_{\varphi_*,w}(h_1) = \int_I \varphi_*\left(\frac{(h_1^*)^0}{w}\right)w = \varphi_*(z)W(mA_1) + \\\varphi_*(y)W(mA_1, mA_1+ mA_2) + \varphi_*(x) W(mA_1+ mA_2, mA_1+ mA_2 +  mA_3)
     \overset{(\ref{eq:normoneh})}{=}1.    
     \end{multline*}
     \normalsize
     and
     \small
     \[
     Q_{\varphi_*,w}(h_2) = \int_I \varphi_*\left(\frac{(h_2^*)^0}{w}\right)w
     = \varphi_*(z)W(mA_1) + \varphi_*\left(\frac{y+x}{2}\right)W(mA_1, mA_1+ mA_2 + mA_3) \overset{(\ref{eq:normonehtwo})}{=}1.
     \]
     \normalsize
     Thus, $\|h_i\|_{\mathcal{M}_{\varphi_*,w}} = 1$, $i = 1,2$ (see \cite[Proposition 4.3]{KT}).
     
     Now, let us define $f = a\chi_{A_2 \cup A_3} + b\chi_{A_1}$. Then $f^* = b\chi_{[0, mA_1)} + a\chi_{[mA_1, mA_1 + mA_2 + A_3)}$ and $\tau:\supp{f} \rightarrow \supp{f^*}$ be a measure-preserving transformation such that $f^* \circ \tau = |f|$ by the Ryff's theorem. Then we can finally define our target functions $\tilde{h}_1:= h_1 \circ \tau$ and $\tilde{h}_2:= h_2 \circ \tau$. Since $h_i$ is equimeasurable to $\tilde{h}_i$, we have $\|h_i\|_{\mathcal{M}_{\varphi_*,w}} = \|\tilde{h}_i\|_{\mathcal{M}_{\varphi_*,w}}$ for $i=1,2$. Moreover,
     \begin{equation}\label{eq:fh1}
     f^*h_1 = bz \chi_{[0,mA_1)} + ay\chi_{[mA_1, mA_1 + mA_2)} + ax\chi_{[mA_1 + mA_2, mA_1 + mA_2 + mA_3)} 
     \end{equation}    
     and
     \begin{equation}\label{eq:fh2}
     f^*h_2 = bz \chi_{[0,mA_1)} + a\left(\frac{y + x}{2}\right)\chi_{[mA_1, mA_1 + mA_2+mA_3)}. 
     \end{equation}

     From the fact that $x, y \in \partial\varphi(ka)$ and $z \in \partial\varphi(kb)$, for each $i = 1,2$, by Young's equality, we obtain
     \begin{eqnarray*}
     \|f\|_{\varphi,w}^0 \geq \frac{1}{k}\int_Ikf\tilde{h}_i = \frac{1}{k}\int_I kf^*h_i &\overset{(\ref{eq:fh1}), (\ref{eq:fh2})}{=}& \frac{1}{k}\left(\int_I \varphi(kf^*)w + \int_I \varphi_*\left(\frac{(h_i)^0}{w}\right)w\right)\\
     &=& \frac{1}{k}(\rho_{\varphi,w}(kf) + Q_{\varphi_*,w}(h_i))\\
     &=& \frac{1}{k}(\rho_{\varphi,w}(kf) + 1) \geq \|f\|_{\varphi,w}^0.   
     \end{eqnarray*}
     Thus, $1 = \|\tilde{h}_i\|_{\mathcal{M}_{\varphi,w}} = \int_I\tilde{h}_i\frac{f}{\|f\|_{\varphi,w}^0}$ for $i = 1,2$. So there exist two different regular support functionals $H_i$ represented by $\tilde{h}_i$, $i=1,2$, at $\frac{f}{\|f\|_{\varphi,w}^0}$. However, this is a contradiction because $\Lambda_{\varphi,w}^0$ is smooth. Therefore, (ii) must hold.   
    
    Suppose that (i) and (ii) hold but not (iii). Denote $\gamma_1 = \sup\{t \in I: W(t) \,\,\,\text{is linear}\}$. Choose a measurable subset $A \subset I$ such that $\gamma_1 < mA < \gamma$. Then there exists $a > 0$ such that $\varphi_*(a)W(mA) = 1$. Moreover, since $\varphi$ is smooth, we can find $k > 0$ and $b > 0$ such that $\varphi'(kb) = a$. Let us define $h = a \chi_A$ and $f := b \chi_A$. Notice that $\|h\|_{\mathcal{M}_{\varphi_*,w}} = 1$. We have
    \begin{eqnarray*}
    \|f\|_{\varphi,w}^0 \leq \frac{1}{k}(1 + \rho_{\varphi,w}(kf)) &=& \frac{1}{k}\left(\int_0^{mA}\varphi_*(\varphi'(kb))w + \int_0^{mA}\varphi(kb)w\right)\\
    &=& \frac{1}{k} \int_0^{mA}kb\varphi'(kb) = \int_0^{mA} f^*h^* = \int |fh| \leq \|f\|_{\varphi,w}^0,    
    \end{eqnarray*}
    and so $k \in K(f)$. Thus, the function $h$ satisfies condition (i) in Theorem \ref{th:smoothOrlicz}.(i). and supports $\frac{f}{\|f\|_{\varphi,w}^0}$. However, from the fact that $\gamma_1 < mA = \supp{h^*} = \supp{f^*}$, the interval $[\gamma, mA)$ is not contained in the constant part of $w$. Therefore, by Theorem \ref{th:smoothOrlicz}.(ii), $\frac{f}{\|f\|_{\varphi,w}^0}$ is not a smooth point, which is a contradiction because $\Lambda_{\varphi,w}^0$ is assumed to be smooth.  
\end{proof}

The proof also shows when the order-continuous subspace $(\Lambda_{\varphi,w}^0)_a$ is smooth. 
\begin{Corollary}\label{cor:charsmoothspaceorliczorder}
    Let $\varphi$ be an $N$-function at infinity and $w$ be a weight function. Then the space $(\Lambda_{\varphi,w}^0)_a$ is smooth if and only if
    \begin{enumerate}[\rm(i)]
        \item $\varphi$ is smooth.
        \item $w$ is constant.
    \end{enumerate} 
\end{Corollary}

\begin{proof}
    (Necessity) Suppose that $(\Lambda_{\varphi,w}^0)_a$ is smooth. Then every element $f \in S_{(\Lambda_{\varphi,w}^0)_a}$ is a smooth point and $\theta(kf) =0$ for every $k \in K(f)$. Hence, following the proof for necessary conditions in Corollary \ref{cor:charsmoothspaceorlicz}, we can show that (i) and (ii) must hold in view of Theorem \ref{th:smoothOrlicz}.

    (Sufficiency) Assume (i) and (ii) hold. Then $(\Lambda_{\varphi,w}^0)_a = (L_{\varphi}^0)_a$ and $\varphi_- = \varphi_+$. Let $f \in S_{(\Lambda_{\varphi,w}^0)_a}$. Notice that $\theta(kf) =0$ for every $k \in K(f)$. Hence condition (i) in \ref{th:smoothOrlicz} holds immediately. Following the proof for sufficient conditions in Corollary \ref{cor:charsmoothspaceorlicz}, we can show that $f \in S_{(\Lambda_{\varphi,w}^0)_a}$ is a smooth point in view of Theorem \ref{th:smoothOrlicz}. Since $f \in S_{(\Lambda_{\varphi,w}^0)_a}$ is chosen arbitrarily, the space $(\Lambda_{\varphi,w}^0)_a$ is smooth. 
\end{proof}

As a consequence, we retrieve the fact about non-rotundity of the space $\mathcal{M}
_{\varphi,w}$ proven in \cite{FLM} using the duality argument. 

\begin{Corollary}\cite[Corollary 6.8]{FLM}
Let $\varphi$ be an $N$-function at infinity and $w$ be a nonconstant weight function. Then the space $\mathcal{M}_{\varphi_*,w}$ is never rotund.    
\end{Corollary}

\begin{proof}
    Since $(\varphi_*)_* = \varphi$, assume to the contrary that $((\Lambda_{\varphi_*,w}^0)_a)^*= \mathcal{M}_{\varphi,w}$ is rotund. Then the order-continuous subspace $(\Lambda_{\varphi_*,w}^0)_a$ must be smooth. However, this is a contradiction in view of Corollary \ref{cor:charsmoothspaceorliczorder}.
\end{proof}

\section*{Declarations}

\subsection*{Conflict of Interests}
On behalf of all authors, the corresponding author states that there is no conflict of interest.

\subsection*{Data Availability}
On behalf of all authors, the corresponding author states that there is no associated data.

\subsection*{Funding statement}
On behalf of all authors, the corresponding author states that no funding was received.


\begin{thebibliography}{99}
	\bibitem{BS}
	C. Bennett and R. Sharpley, \emph{Interpolation of Operators}, Academic Press, 1988.

    \bibitem{CHL}
    N. L. Carothers, R. Haydon, and P. K. Lin, \emph{On the isometries of the Lorentz function spaces}, Israel J. Math, \textbf{84}~(1993), 265--287. 
    
	\bibitem{Chen}
	S. Chen, \emph{Geometry of Orlicz Spaces}, Diss. Math., Warszawa, 1996.

        \bibitem{CHK}
        S. Chen, H. Hudzik, and A. Kami\'nska, \emph{Support functionals and smooth points in Orlicz function spaces equipped with the Orlicz norm}, Math. Japonica, \textbf{39}~(1994), no. 2, 271--279. 

    \bibitem{Denn}
    D. Denneburg, \emph{Non-additive Measure and Integration}, \textbf{27}, Springer Science \& Business Media, 1994.

    \bibitem{DHP}
    P. G. Dodds, C. B. Huijsmans, and B. de Pagter, \emph{Characterization of conditional expectation-type operators}, Pacific J. Math, \textbf{141}~(1990), no. 1, 55--77. DOI: \url{https://doi.org/10.2140/pjm.1990.141.55}.
        
	\bibitem{FLM}
	P. Foralewski,  K. Le\'snik and L. Maligranda, \emph{Some remarks on level functions and their applications}, Comment. Math., \textbf{56}~(2016), no. 1, 55--86. DOI: \url{https://doi.org/10.14708/cm.V56I1.1142}.

        \bibitem{FK}
        P. Foralewski and J. Ko\'nczak, \emph{Orlicz-Lorentz function spaces equipped with the Orlicz norm}, Rev. Real. Acad. Cienc. Exactas F\'is. Nat. Ser. A-Mat. (RACSAM), \textbf{117}~(2023), Article no. 120. DOI: \url{https://doi.org/10.1007/s13398-023-01449-z}  

    \bibitem{GH}
        R. Grza\'slewicz and H. Hudzik, \emph{Smooth points of Orlicz spaces equipped with Luxemburg norm}, Math. Nachr.,\textbf{115}~(1992), 31--45. DOI: \url{https://doi.org/10.1002/mana.19921550104}

	\bibitem{Hal}
	I. Halperin, \emph{Function spaces}, Canad. J. Math, \textbf{5}, 1953, 273--288. DOI: \url{https://doi.org/10.4153/cjm-1953-031-3}.

    \bibitem{HMM}
    P. Harmard, D. Werner and W. Werner, {\emph M-ideals in Banach Spaces and Banach Algebras}, Lecture Notes in Mathematics 1547, Springer-Verlag, 1993.

    \bibitem{HLP}
    G. H. Hardy, J. E. Littlewood, and G. P\'olya, \emph{Inequalities}, 2nd ed., Cambridge University Press, 1988.

    \bibitem{James}
    R. C. James, \emph{Orthogonality and linear functionals in normed linear spaces}, Tran. Amer. Math. Soc. \textbf{61}~(1947), 265--292. DOI: \url{https://doi.org/10.1090/S0002-9947-1947-0021241-4}.
    
   	\bibitem{K}
	A. Kami\'nska, \emph{Some remarks on Orlicz-Lorentz spaces}, Math. Nachr. \textbf{147}~(1990), 29--38. DOI: \url{https://doi.org/10.1002/mana.19901470104}.
	
		\bibitem{KLT2}
	A. Kami\'nska, H. J. Lee, and H. Tag, \emph{M-ideal properties in Orlicz-Lorentz spaces}, Houston J. of Math. \textbf{45}~(2019), no. 1, 213--232.
	
	\bibitem{KLT3}
	A. Kami\'nska, H. J. Lee, and H. Tag, \emph{Daugavet and diameter two properties in Orlicz-Lorentz spaces}, J. Math. Anal. and Appl., \textbf{529}~(2024), issue 2, 127289. DOI: \url{https://doi.org/10.1016/j.jmaa.2023.127289}.
	
	\bibitem{KLT4}
	A. Kami\'nska, H. J. Lee, and H. Tag, \emph{Diameter two properties and Radon-Nikod\'ym property in Orlicz spaces}, Indag. Math. (N.S.), \textbf{31}~(2020), issue 5, 848--862. DOI: \url{https://doi.org/10.1016/j.indag.2020.05.002}

    \bibitem{KLR}
	A. Kami\'nska, K. Le\'snik and Y. Raynaud, \emph{Dual spaces to Orlicz-Lorentz spaces}, Studia Math., \textbf{222}~(2014), no. 3, 229--261. DOI: \url{https://doi.org/10.4064/sm222-3-3}.
    
    \bibitem{KP}
    A. Kami\'nska and A. Parrish, \emph{Note on extreme points in Marcinkiewicz function spaces}, Banach. J. Math. Anal \textbf{4}~(2010), no. 1, 1--12. DOI: \url{https://doi.org/10.15352/BJMA%2F1272374667}.
    
	\bibitem{KR}
	A. Kami\'nska and Y. Raynaud, \emph{New formulas for decreasing rearrangements and a class of Orlicz-Lorentz spaces},  Rev. Mat. Complut.  \textbf{27}~(2014), no. 2, 587--621. DOI: \url{https://doi.org/10.1007/s13163-013-0119-1}. 
	
	\bibitem{KR2}
	A. Kami\'nska and Y. Raynaud, \emph{Abstract Lorentz spaces and K\"othe duality}, Indag. Math. (N.S.), \textbf{30}~(2019), issue 4, 553-595. DOI: \url{https://doi.org/10.1016/j.indag.2019.02.002}.

    \bibitem{KT}
    A. Kami\'nska and H. Tag, \emph{On K\"othe duals of Orlicz-Lorentz spaces}, Pure Appl. Funct. Anal., \textbf{10}~(2025), issue 5, 1255--1286.

    \bibitem{KKT}
    T. Kiwerski, P. Kolwicz, and J. Tomaszewski, \emph{Quotients, $\ell_\infty$ and abstract Ces\'aro spaces},  Rev. Real. Acad. Cienc. Exactas F\'is. Nat. Ser. A-Mat. (RACSAM), \textbf{116}~(2022), Article no. 131. DOI: \url{https://doi.org/10.1007/s13398-022-01245-1}. 
    
	\bibitem{Kra}
	M.\,A. Krasnoselskii and Ya.\,B. Rutickii, \emph{Convex Functions and Orlicz Spaces}, Groningen 1961.
	
	\bibitem{KPS}
	S. G. Krein, Ju. I. Petunin and E. M. Semenov, \emph{Interpolation of Linear Operators}, AMS Translations of Math. Monog. \textbf{54}, Providence, 1982.

    \bibitem{LC2}
        F. E. Levis and H. H. Cuenya, \emph{Gateaux Differentiability in Orlicz-Lorentz Spaces and Applications}, Math. Nachr. \textbf{280}~(2007), no. 11, pp. 1282--1296. DOI: \url{https://doi.org/10.1002/mana.200410553}.
	
	\bibitem{RR}
	M. Rao and Z. Ren, \emph{Theory of Orlicz spaces}, Decker Inc., New York, 1991. 

    \bibitem{RoyFitz}
    H. Royden and P. Fitzpatrick, \emph{Real Analysis}, 4th edition, Prentice Hall, 2010.
    
    \bibitem{Ryff}
    J. Ryff, \emph{Measure preserving transformations and rearrangements}, J. Math. Anal. Appl, \textbf{31}~(1970), 449--458. DOI: \url{https://doi.org/10.1016/0022-247X%2870%2990038-7}.
    
    \bibitem{Singer}
    I. Singer, \emph{Best Approximation in Normed Linear Spaces by Elements of Linear Subspaces}, Springer-Verlag, 1970.
    
	\bibitem{Sinn1}
	G. Sinnamon, \emph{Spaces defined by the level function and their duals}, Studia Math. \textbf{111}~(1994), no. 1,  19--52. DOI: \url{https://doi.org/10.4064/sm-111-1-19-52}.
	
	\bibitem{Sinn2}
	G. Sinnamon, \emph{The level function in rearrangement invariant spaces}, Publ. Math. \textbf{45}~(2001), no. 1, 175--198. DOI: \url{https://doi.org/10.5565/publmat_45101_08}.

    \bibitem{Rand1}
    B. Randrianantoanina, \emph{Norm one projections in Banach spaces}, Taiwan. J. Math. \textbf{5}~(2001), 35--95. DOI: \url{https://doi.org/10.11650/TJM.5.2001.1216}.

    \bibitem{Rand2}
    B. Randrianantoanina, \emph{Injective isometries in Orlicz spaces}, in Function spaces (Edwardsville, IL, 1998), Contemp. Math. \textbf{232}~1999, 269--287. DOI: \url{https://doi.org/10.1090/conm%2F232%2F03404}.
 
    \bibitem{WL}
    D. Wang and Y. Li, \emph{Smoothness in Orlicz-Lorentz spaces}, Banach J. Math. Anal, \textbf{19}~(2025), article no. 35. DOI: \url{https://doi.org/10.1007/s43037-025-00418-5}.
    
    \bibitem{WC}
    J. Wang and Y. Chen, \emph{Rotundity and uniform rotundity of Orlicz-Lorentz spaces with the Orlicz norm}, Houston J. Math., \textbf{38}~(2012), no. 1, 131--151.
	
    \bibitem{WN}
    J. Wang and Z. Ning, \emph{Rotundity and uniform rotundity of Orlicz-Lorentz sequence spaces equipped with the Orlicz norm}, Math. Nachr., \textbf{284}~(2011), 2297--2311. DOI: \url{https://doi.org/10.1002/mana.200910171}.
	
	\bibitem{Z}
	A.\,C. Zaanen, \emph{Integration}, North-Holland Publishing Co., Amsterdam, 1967.
	
\end{thebibliography}
\end{document}